\documentclass[11pt,reqno,a4paper]{amsart}
\usepackage[margin=20mm]{geometry}
\usepackage{amsmath,amssymb,amsthm}
\usepackage{lmodern}
\usepackage{tikz}
\usepackage{graphicx}
\usepackage{xcolor}
\usepackage{hyperref}

\hypersetup{
  colorlinks=true,
  linkcolor=blue!60!black,
  citecolor=blue!60!black,
  urlcolor=blue!60!black
}

\AtBeginDocument{%
  \setlength{\abovedisplayskip}{10pt plus 2pt minus 2pt}%
  \setlength{\belowdisplayskip}{10pt plus 2pt minus 2pt}%
  \setlength{\abovedisplayshortskip}{6pt plus 2pt minus 2pt}%
  \setlength{\belowdisplayshortskip}{6pt plus 2pt minus 2pt}%
}
\allowdisplaybreaks
\numberwithin{equation}{section}

\newtheorem{theorem}{Theorem}[section]

\newtheorem{lemma}[theorem]{Lemma}

\newtheorem{theoremA}{Theorem}

\newcommand{\D}{\mathbb{D}}
\newcommand{\T}{\mathbb{T}}
\newcommand{\R}{\mathbb{R}}
\newcommand{\C}{\mathbb{C}}
\newcommand{\Z}{\mathbb{Z}}
\newcommand{\Dp}{\mathcal{D}^p}
\newcommand{\one}{\mathbf{1}}
\newcommand{\sgn}{\operatorname{sgn}}
\newcommand{\dist}{\operatorname{dist}}
\newcommand{\RePart}{\operatorname{Re}}
\newcommand{\ImPart}{\operatorname{Im}}

\begin{document}

\title[Tent Embeddings, Integration Operators, and Multipliers]{Tent Embeddings, Integration Operators, and Multipliers on $F(p, p\alpha - 2, s)$ Spaces}

\author{Wujun Cao, Songxiao Li, Mengmeng Zhou and Xiangling Zhu}
	
 \address{Wujun Cao: Department of Mathematics, Shantou University, 515063, Shantou, Guangdong, P.R. China.}
\email{24wjcao@stu.edu.cn}

\address{Songxiao Li\\   Department of Mathematics, Shantou University, Shantou 515063, Guangdong, P.R. China.  }
\email{jyulsx@163.com}

 \thanks{Corresponding author: Songxiao Li.}

\address{Mengmeng Zhou\\   Department of Mathematics, Shantou University, Shantou 515063, Guangdong, P.R. China.  }
\email{25mmzhou@stu.edu.cn}

\address{Xiangling Zhu\\  University of Electronic Science and Technology of China, Zhongshan Institute, Zhongshan 528402, Guangdong, P.~R.~China}
\email{jyuzxl@163.com}

\begin{abstract}
For $\alpha>1$, $s>0$, $p>0$, and $p\alpha+s>1$, put $d=s+p(\alpha-1)$.
We prove that the embeddings
$F(p,p\alpha-2,s)\hookrightarrow T^\infty_{p,s}(\mu)$ and
$\Dp_{p-2+d}\hookrightarrow L^p(\mu)$ are bounded or compact simultaneously.
We give integral criteria in the remaining cases and determine when the
$d$-Carleson condition suffices. We also characterize integration operators
and multipliers, thus answering questions of Pau--Zhao and Hu--Zhou.

\end{abstract}
\maketitle

\section{Introduction}

Let $\D = \{z \in \C : |z| < 1\}$ be the open unit disc, let $\T = \{z \in \C : |z| = 1\}$ be the unit circle, and let $H(\D)$ be the space of all analytic functions on $\D$. Denote by $dA(z) = \pi^{-1} r \, dr \, d\theta$ the normalized area measure on $\D$. For each $a \in \D$, let
\[
\varphi_a(z) = \frac{a - z}{1 - \bar{a} z}
\]
be the M\"obius automorphism of $\D$ that exchanges $0$ and $a$. Fix $0 < p < \infty$, $\alpha > 0$, and $s > 0$, and set
\[
d = s + p(\alpha - 1).
\]
The space $F(p, p\alpha - 2, s)$ consists of all $f \in H(\D)$ such that
\[
\|f\|_{F(p, p\alpha - 2, s)}^p
= |f(0)|^p + \sup_{a \in \D} \int_{\D} |f'(z)|^p (1 - |z|^2)^{p\alpha - 2} (1 - |\varphi_a(z)|^2)^s \, dA(z) < \infty.
\]
This space contains nonconstant functions exactly when $p\alpha+s>1$. We will use the identity
\[
p\alpha-2+s=p-2+d.
\] For $\gamma > -1$, the weighted Dirichlet space  $\Dp_\gamma$ consists of all $f \in H(\D)$ such that
\[
\|f\|_{\Dp_\gamma}^p
= |f(0)|^p + \int_{\D} |f'(z)|^p (1 - |z|^2)^\gamma \, dA(z) < \infty.
\]
For $s=0$ and $p\alpha>1$, we use the convention $F(p,p\alpha-2,0)=\Dp_{p\alpha-2}$. For general background on these spaces, we refer the reader to \cite{Zhu2007}.

We identify $\T$ with $\R / \Z$ via $x \mapsto e^{2\pi i x}$. For a half-open arc $I \subset \T$ of length $|I| \in (0, 1]$, we define the Carleson box
\[
Q(I) = \{ r e^{2\pi i y} : y \in I, \, 1 - |I| \le r < 1 \},
\]
with $Q(\T) = \D$. Arcs include the initial endpoint in the positive direction and exclude the other endpoint. Suprema over arcs include $\T$. Let $\mu$ be a positive Borel measure on $\D$. The tent space $T^\infty_{p,s}(\mu)$ consists of all $\mu$-measurable functions $f$ on $\D$ such that
\[
\|f\|_{T^\infty_{p,s}(\mu)}^p
= \sup_{I \subset \T} \frac{1}{|I|^s} \int_{Q(I)} |f(z)|^p \, d\mu(z) < \infty.
\]
If $F(p, p\alpha - 2, s) \hookrightarrow T^\infty_{p,s}(\mu)$ is bounded, then taking $f \equiv 1$ gives $\mu(\D) < \infty$.  For $d > 0$, a measure $\mu$ is called a $d$-Carleson measure if
\[
\sup_{I \subset \T} \frac{\mu(Q(I))}{|I|^d} < \infty.
\]

The study of Carleson measures for analytic function spaces has a long history.
For the classical Dirichlet space $\mathcal D^2_0$, Stegenga
\cite{Stegenga1980} gave a capacity condition in 1980.
In 1996, Zhao \cite{Zhao1996} introduced the spaces $F(p,q,s)$,
which include many classical spaces such as the Bloch space, BMOA and
the $\mathcal Q_s$ spaces. In 2002, Arcozzi, Rochberg and Sawyer
\cite{ARS2002} gave continuous and tree conditions for Carleson measures
of analytic Besov spaces. Their results apply to
$\Dp_{p-2+d}$ when $p>1$ and $0\le d<1$.

In 2014, Pau and Zhao \cite{PZ2014} studied embeddings of
$F(p,p\alpha-2,s)$ into tent spaces and used them to study integration
and multiplication operators. For $\alpha>1$, $s>0$ and $p\alpha+s>1$,
they proved in \cite[Theorems~4.3 and~4.4]{PZ2014} that, for $p>1$,
\[
\Dp_{p-2+d}\hookrightarrow L^p(\mu)
\quad\Longrightarrow\quad
F(p,p\alpha-2,s)\hookrightarrow T^\infty_{p,s}(\mu).
\]
They also showed that the $d$-Carleson condition is necessary and
sufficient for the tent embedding in the following ranges:
\[
0<p\le1,\qquad\text{or}\qquad d>1,\qquad\text{or}\qquad
d=1\ \text{and}\ 1<p\le2.
\]
The converse implication was left open in \cite[Section~7]{PZ2014}
in the two ranges
\[
p>1,\quad 0<d<1,
\qquad\text{and}\qquad
p>2,\quad d=1.
\]
The corresponding operator problems were also left open. For completeness, we recall their results as follows.

\begin{theoremA}[{\cite[Theorems~3.1 and~4.2]{PZ2014}}]\label{thm:other-tents}
Let $0 < p < \infty$, $\alpha > 0$, and $s > 0$, and let $\mu$ be a finite nonnegative Borel measure on $\D$.
\begin{enumerate}
\item[(i)] If $p\alpha + s \le 1$, or if $0 < \alpha < 1$, then $F(p, p\alpha - 2, s) \hookrightarrow T^\infty_{p,s}(\mu)$ is bounded (respectively, compact) if and only if
\[
\sup_{I \subset \T} \frac{\mu(Q(I))}{|I|^s} < \infty.
\]
\item[(ii)] If $\alpha = 1$ and $p + s > 1$, then $F(p, p\alpha - 2, s) \hookrightarrow T^\infty_{p,s}(\mu)$ is bounded if and only if
\[
\sup_{I \subset \T} \frac{(\log(e/|I|))^p \mu(Q(I))}{|I|^s} < \infty,
\]
and it is compact if and only if
\[
\lim_{|I| \to 0} \frac{(\log(e/|I|))^p \mu(Q(I))}{|I|^s} = 0.
\]
\end{enumerate}
\end{theoremA}

In 2025, Hu and Zhou \cite[Theorem~1.6]{HZ2025} considered the
same problem.
For $p>1$, $\alpha>1$ and $0<\widetilde{s}<s$, they proved that
\[
F(p,p\alpha-2,\widetilde{s})
\hookrightarrow T^\infty_{p,s}(\mu)
\quad\Longleftrightarrow\quad
\mu\text{ is a }d\text{-Carleson measure},
\]
where $d=s+p(\alpha-1)$ and the embedding is understood to be bounded.
In \cite[Question~1.5]{HZ2025} they asked for the boundedness and
compactness criteria in the cases left open by Pau and Zhao.
For $p>2$ and $0<s<1$, they also asked in
\cite[Question~1.8]{HZ2025} for all values of $\widetilde{s}>0$
for which the above equivalence holds.
In \cite[Conjecture~5.2]{HZ2025} they conjectured that the equivalence
holds at $\widetilde{s}=s$ for all $p>1$, $\alpha>1$ and $0<s<1$.

Hu and Zhou \cite[Theorem~1.2]{HZ2026} characterized the
Dirichlet embedding $\Dp_{p-1}\hookrightarrow L^p(\mu)$ for $p>2$.
The critical Dirichlet embedding itself is therefore not claimed
as an entirely new characterization problem. Our contribution
on this line is to derive the continuous box-mass and half-box
difference estimates \eqref{eq:M2-bound} and \eqref{eq:M3-narrow}
directly from the tent embedding, establish the converse
implication to the Dirichlet embedding, and give the Poisson
and Bergman potential formulation in Theorem~\ref{thm:main},
including the compactness criterion. We do not treat $\alpha = 1$ in \cite[Conjectures~1.1 and~5.1]{HZ2025}; for this case, see \cite{HXZ2026}.

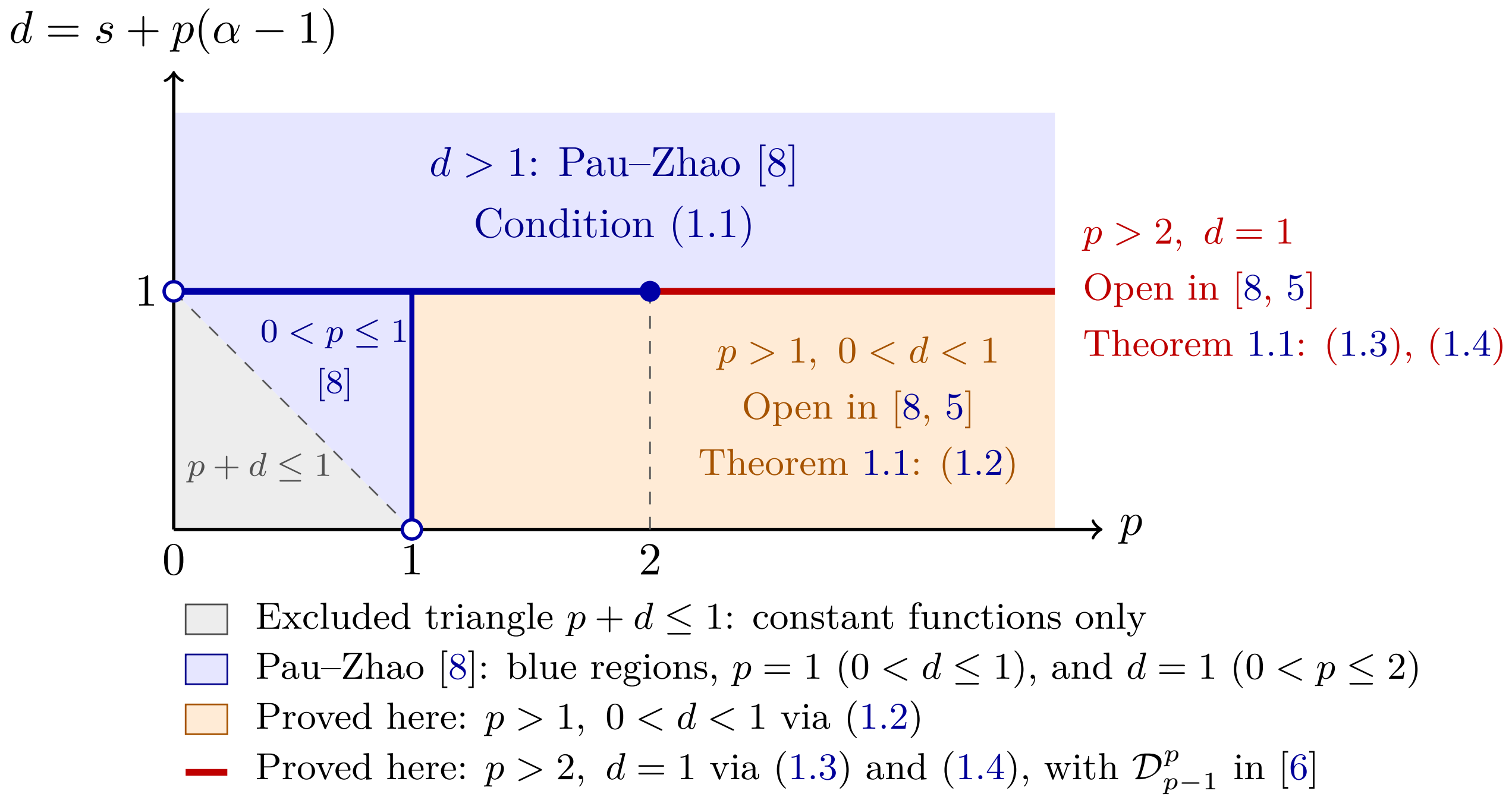
\begin{figure}[ht]
\centering
\resizebox{\linewidth}{!}{%
\begin{tikzpicture}[scale=1.0]
  \fill[gray!14] (0,0) -- (2.0,0) -- (0,2.0) -- cycle;
  \fill[blue!10] (0,2.0) -- (2.0,0) -- (2.0,2.0) -- (7.4,2.0) -- (7.4,3.5) -- (0,3.5) -- cycle;
  \fill[orange!16] (2.0,0) rectangle (7.4,2.0);

  \draw[->,thick] (0,0) -- (7.8,0) node[right] {$p$};
  \draw[->,thick] (0,0) -- (0,3.85) node[above] {$d = s + p(\alpha - 1)$};

  \draw[dashed,gray!70!black] (0,2.0) -- (2.0,0);
  \draw[very thick,blue!65!black] (2.0,0) -- (2.0,2.0);
  \draw[dashed,gray!70!black] (4.0,0) -- (4.0,2.0);

  \draw[ultra thick,blue!65!black] (0,2.0) -- (4.0,2.0);
  \draw[ultra thick,red!75!black] (4.0,2.0) -- (7.4,2.0);

  \fill[white] (0,2.0) circle (2.3pt);
  \draw[thick,blue!65!black] (0,2.0) circle (2.3pt);
  \fill[white] (2.0,0) circle (2.3pt);
  \draw[thick,blue!65!black] (2.0,0) circle (2.3pt);
  \fill[blue!65!black] (4.0,2.0) circle (2.5pt);

  \node[below] at (0,0) {$0$};
  \node[below] at (2.0,0) {$1$};
  \node[below] at (4.0,0) {$2$};
  \node[left] at (0,2.0) {$1$};

  \node[align=center,font=\scriptsize,gray!65!black] at (0.72,0.52) {$p+d \le 1$};
  \node[align=center,font=\scriptsize,blue!55!black] at (1.35,1.42) {$0 < p \le 1$\\\cite{PZ2014}};
  \node[align=center,font=\small,blue!55!black] at (3.70,2.80) {$d > 1$: Pau--Zhao \cite{PZ2014}\\Condition \eqref{eq:super-cond}};
  \node[align=center,font=\footnotesize,orange!65!black] at (5.75,1.0) {$p > 1,\ 0 < d < 1$\\Open in \cite{PZ2014,HZ2025}\\Theorem~\ref{thm:main}: \eqref{eq:sub-cond}};
  \node[right,align=left,font=\footnotesize,red!75!black] at (7.50,2.0) {$p > 2,\ d = 1$\\Open in \cite{PZ2014,HZ2025}\\Theorem~\ref{thm:main}: \eqref{eq:crit-2}, \eqref{eq:crit-3}};

  \fill[gray!14,draw=gray!60!black] (0.1,-0.88) rectangle (0.45,-0.63);
  \node[right,font=\footnotesize] at (0.55,-0.755) {Excluded triangle $p + d \le 1$: constant functions only};
  \fill[blue!10,draw=blue!55!black] (0.1,-1.30) rectangle (0.45,-1.05);
  \node[right,font=\footnotesize] at (0.55,-1.175) {Pau--Zhao \cite{PZ2014}: blue regions, $p=1$ ($0<d\le 1$), and $d = 1$ ($0 < p \le 2$)};
  \fill[orange!16,draw=orange!65!black] (0.1,-1.72) rectangle (0.45,-1.47);
  \node[right,font=\footnotesize] at (0.55,-1.595) {Proved here: $p > 1,\ 0 < d < 1$ via \eqref{eq:sub-cond}};
  \draw[ultra thick,red!75!black] (0.1,-2.04) -- (0.45,-2.04);
  \node[right,font=\footnotesize] at (0.55,-2.04) {Proved here: $p > 2,\ d = 1$ via \eqref{eq:crit-2} and \eqref{eq:crit-3}, with $\Dp_{p-1}$ in \cite{HZ2026}};
\end{tikzpicture}%
}
\caption{The $(p, d)$-parameter plane for $\alpha > 1$ and $s > 0$, where $d = s + p(\alpha - 1)$ and $p + d = p\alpha + s$. The gray triangle $p + d \le 1$ gives only constant functions. Blue shows the ranges proved by Pau and Zhao \cite{PZ2014}, including the solid boundary segments $p = 1$ ($0 < d \le 1$) and $d = 1$ ($0 < p \le 2$). Orange ($p > 1$, $0 < d < 1$) and red ($p > 2$, $d = 1$) show the ranges left open in \cite{PZ2014,HZ2025} and settled in Theorem~\ref{thm:main}.}
\label{fig:parameter-plane}
\end{figure}

Figure~\ref{fig:parameter-plane} shows the known and remaining ranges
for $\alpha>1$.

Our main result proves the converse of the Pau--Zhao implication in both remaining ranges. More precisely, Theorem~\ref{thm:main} shows that
\[
F(p,p\alpha-2,s)\hookrightarrow T^\infty_{p,s}(\mu)
\quad\Longleftrightarrow\quad
\Dp_{p-2+d}\hookrightarrow L^p(\mu),
\]
both for boundedness and for compactness, and gives integral criteria for them. Given a finite positive Borel measure $\mu$ on $\D$, its Poisson potential is
\[
(\mathcal{P}\mu)(z) = \int_{\D} \frac{1 - |z|^2}{|1 - \bar{z} w|^2} \, d\mu(w), \qquad z \in \D.
\]
Set $\mu_u = \one_{\{1 - |z| \le u\}} \mu$ for $0 < u \le 1$, and $p' = p / (p - 1)$ for $p > 1$.

In any supremum below with $\mu(B)$ in the denominator, the supremum runs only over boxes $B$ with $\mu(B) > 0$, and an empty supremum is $0$. When $\mu = 0$, every supremum with $(\mathcal{P}\mu)(a)$ in the denominator is also set to $0$. The same rule is used for $\mu_u$ and all other measures below.

\begin{theorem}\label{thm:main}
Suppose $\alpha > 1$, $s > 0$, $0 < p < \infty$, and $p\alpha + s > 1$. Put $d = s + p(\alpha - 1)$ and let $\mu$ be a finite positive Borel measure on $\D$. The following are equivalent:
\begin{enumerate}
\item[(i)] The embedding $\mathrm{id}\colon F(p, p\alpha - 2, s) \hookrightarrow T^\infty_{p,s}(\mu)$ is bounded.
\item[(ii)] The embedding $\mathrm{id}\colon \Dp_{p-2+d} \hookrightarrow L^p(\mu)$ is bounded.
\item[(iii)] The corresponding condition below holds.
\begin{itemize}
\item If $0 < p \le 1$, or $d > 1$, or ($d = 1$ and $p \le 2$), then
\begin{equation}\label{eq:super-cond}
\sup_{a \in \D} \int_{\D} \frac{(1 - |a|^2)^d}{|1 - \bar{a} w|^{2d}} \, d\mu(w) < \infty.
\end{equation}
\item If $p > 1$ and $0 < d < 1$, then  
\begin{equation}\label{eq:sub-cond}
\sup_{a \in \D} \frac{1}{(\mathcal{P}\mu)(a)} \int_{\D} \frac{1 - |a|^2}{|1 - \bar{a} z|^2} \bigl(\mathcal{P}\mu(z)\bigr)^{\frac{p}{p - 1}} (1 - |z|^2)^{\frac{2 - p - d}{p - 1}} \, dA(z) < \infty.
\end{equation}
\item If $p > 2$ and $d = 1$, then  
\begin{gather}
\sup_{a \in \D} \frac{1}{(\mathcal{P}\mu)(a)} \int_{\D} \frac{1 - |a|^2}{|1 - \bar{a} z|^2} \bigl(\mathcal{P}\mu(z)\bigr)^{\frac{p}{p - 2}} \frac{dA(z)}{1 - |z|^2} < \infty, \label{eq:crit-2} \\
\sup_{I \subset \T} \frac{1}{\mu(Q(I))} \int_{\D} \left| \int_{Q(I)} \frac{d\mu(z)}{(1 - w \bar{z})^2} \right|^{\frac{p}{p - 1}} (1 - |w|^2)^{\frac{1}{p - 1}} \, dA(w) < \infty. \label{eq:crit-3}
\end{gather}
\end{itemize}
\end{enumerate}
Moreover, the two embeddings in (i) and (ii) are compact simultaneously, and their compactness is equivalent to the corresponding condition below.
\begin{itemize}
\item $\lim_{|a| \to 1} \int_{\D} (1 - |a|^2)^d |1 - \bar{a} w|^{-2d} \, d\mu(w) = 0$ when $0 < p \le 1$, $d > 1$, or ($d = 1$ and $p \le 2$);
\item boundedness together with
\begin{equation}\label{eq:sub-comp}
\lim_{u \to 0} \sup_{a \in \D} \frac{1}{(\mathcal{P}\mu)(a)} \int_{\{1 - |z| \le u\}} \frac{1 - |a|^2}{|1 - \bar{a} z|^2} \bigl(\mathcal{P}\mu(z)\bigr)^{\frac{p}{p - 1}} (1 - |z|^2)^{\frac{2 - p - d}{p - 1}} \, dA(z) = 0
\end{equation}
when $p > 1$ and $0 < d < 1$;
\item boundedness together with the vanishing of both suprema in \eqref{eq:crit-2} and \eqref{eq:crit-3} when $\mu$ is replaced by $\mu_u$ as $u \to 0$, when $p > 2$ and $d = 1$.
\end{itemize}
\end{theorem}

In Theorem~\ref{thm:range}, we determine exactly when the $d$-Carleson
condition alone is sufficient. We construct counterexamples in the other
cases. This answers Question~1.8 and disproves Conjecture~5.2 of
\cite{HZ2025} in the remaining ranges.  

\begin{theorem}\label{thm:range}
For $\alpha > 1$, $s > 0$, $0 < p < \infty$, and $p\alpha + s > 1$, the first case of Theorem~\ref{thm:main} ($0 < p \le 1$, or $d > 1$, or $d = 1$ with $p \le 2$) is the exact range in which being a $d$-Carleson measure alone implies $F(p, p\alpha - 2, s) \hookrightarrow T^\infty_{p,s}(\mu)$ for all positive Borel measures $\mu$. Furthermore, for $p > 2$, $0 < s < 1$, $\alpha > 1$, and $\widetilde{s} > 0$, the equivalence
\[
F(p, p\alpha - 2, \widetilde{s}) \hookrightarrow T^\infty_{p,s}(\mu)
\iff
\mu \text{ is a } d\text{-Carleson measure} \quad \text{for all } \mu
\]
holds if and only if
\[
0 < \widetilde{s} < s, \qquad \text{or} \qquad \widetilde{s} = s \text{ and } s + p(\alpha - 1) > 1.
\]
\end{theorem}

The main idea is to use narrow boxes in logarithmic coordinates.
We first obtain estimates for the masses of these boxes.
Since $d>s$, a splitting argument allows us to pass from the tent
embedding to the Dirichlet embedding. We then use the Poisson potential
and, on the line $d=1$, a weighted Bergman projection estimate.

Finally, we apply Theorem~\ref{thm:main} to the Volterra integration operator $J_g$ and the multiplication operator $M_g$ on $F(p, p\alpha - 2, s)$, defined for $g \in H(\D)$ by
\[
J_g f(z) = \int_{0}^{z} f(w) g'(w) \, dw, \qquad M_g f(z) = g(z) f(z).
\]
Set
\[
d\mu_g(z) = |g'(z)|^p (1 - |z|^2)^{p\alpha + s - 2} \, dA(z), \qquad
\mu_{g, u} = \one_{\{1 - |z| \le u\}} \mu_g \quad (0 < u \le 1).
\]
Since $p\alpha + s - 2 = p - 2 + d$, we have $\mu_g(\D) < \infty$ if and only if $g \in \Dp_{p - 2 + d}$.
Pau and Zhao \cite{PZ2014} proved the characterizations below when $0 < p \le 1$, $d > 1$, or ($d = 1$ and $p \le 2$), and left the remaining cases open in \cite[Section 7]{PZ2014}. Theorem~\ref{cor:volterra} covers all cases with $\alpha > 1$.

\begin{theorem}\label{cor:volterra}
Let $\alpha > 1$, $s > 0$, $0 < p < \infty$, and $p\alpha + s > 1$, and put $d = s + p(\alpha - 1)$. Let $g \in H(\D)$ be nonconstant.
\begin{enumerate}
\item[(i)] The operator $J_g$ is bounded on $F(p, p\alpha - 2, s)$ if and only if the corresponding condition below holds.
\begin{itemize}
\item if $0 < p \le 1$, or $d > 1$, or ($d = 1$ and $p \le 2$), then
\[
\sup_{a \in \D} \int_{\D} \frac{(1 - |a|^2)^d}{|1 - \bar{a} w|^{2d}} \, d\mu_g(w) < \infty;
\]
\item if $p > 1$ and $0 < d < 1$, then $g \in \Dp_{p - 2 + d}$ and
\[
\sup_{a \in \D} \frac{1}{(\mathcal{P}\mu_g)(a)} \int_{\D} \frac{1 - |a|^2}{|1 - \bar{a} z|^2} \bigl(\mathcal{P}\mu_g(z)\bigr)^{\frac{p}{p - 1}} (1 - |z|^2)^{\frac{2 - p - d}{p - 1}} \, dA(z) < \infty;
\]
\item if $p > 2$ and $d = 1$, then $g \in \Dp_{p - 1}$ and
\begin{gather*}
\sup_{a \in \D} \frac{1}{(\mathcal{P}\mu_g)(a)} \int_{\D} \frac{1 - |a|^2}{|1 - \bar{a} z|^2} \bigl(\mathcal{P}\mu_g(z)\bigr)^{\frac{p}{p - 2}} \frac{dA(z)}{1 - |z|^2} < \infty, \\
\sup_{I \subset \T} \frac{1}{\mu_g(Q(I))} \int_{\D} \left| \int_{Q(I)} \frac{d\mu_g(z)}{(1 - w \bar{z})^2} \right|^{\frac{p}{p - 1}} (1 - |w|^2)^{\frac{1}{p - 1}} \, dA(w) < \infty.
\end{gather*}
\end{itemize}
\item[(ii)] The operator $J_g$ is compact on $F(p, p\alpha - 2, s)$ if and only if the corresponding condition below holds.
\begin{itemize}
\item when $0 < p \le 1$, $d > 1$, or ($d = 1$ and $p \le 2$),
\[
\lim_{|a| \to 1} \int_{\D} \frac{(1 - |a|^2)^d}{|1 - \bar{a} w|^{2d}} \, d\mu_g(w) = 0;
\]
\item when $p > 1$ and $0 < d < 1$, $J_g$ is bounded and
\[
\lim_{u \to 0} \sup_{a \in \D} \frac{1}{(\mathcal{P}\mu_g)(a)} \int_{\{1 - |z| \le u\}} \frac{1 - |a|^2}{|1 - \bar{a} z|^2} \bigl(\mathcal{P}\mu_g(z)\bigr)^{\frac{p}{p - 1}} (1 - |z|^2)^{\frac{2 - p - d}{p - 1}} \, dA(z) = 0;
\]
\item when $p > 2$ and $d = 1$, $J_g$ is bounded and both suprema in (i) vanish when $\mu_g$ is replaced by $\mu_{g, u}$ as $u \to 0$.
\end{itemize}
\item[(iii)] The multiplication operator $M_g$ is bounded on $F(p, p\alpha - 2, s)$ if and only if $g \in H^\infty$ and $g$ satisfies the corresponding condition in (i).
\end{enumerate}
\end{theorem}

Section~2 contains the basic estimates and a local-to-box lemma.
In Section~3 we compare box masses with the Poisson potential and
establish estimates for the case $d=1$.
Section~4 contains the proofs of Theorems~\ref{thm:main}
and~\ref{thm:range}. In Section~5 we prove Theorem~\ref{cor:volterra}.

 Throughout this paper, $A \lesssim B$ means $A \le C B$ for a positive constant $C$, and $A \asymp B$ means $A \lesssim B$ and $B \lesssim A$.  
 
\section{Preliminaries}

We recall some standard estimates and norm equivalences from \cite{PZ2014, Zhu2007}. For $z = |z| e^{2\pi i y}$ and $w = |w| e^{2\pi i x}$ in $\D$, let $|y - x| \in [0, 1/2]$ denote the circular distance on $\T = \R / \Z$. We take $y-x$ in $[-1/2,1/2)$. The logarithmic depth of $z\ne0$ is $-\log|z|$.  The arc $cI$ is concentric with $I$ and has length $\min(c|I|,1)$. For $d\in\R$, $s\ge0$ and $0 < p < \infty$, define for any measurable function $v$ on $\T \times (0, 1]$,
\begin{equation}\label{eq:Xds}
\|v\|_{p, d, s}^p = \sup_{J \subset \T} \frac{1}{|J|^s} \int_{J \times (0, |J|]} |v(x, h)|^p h^{d - 2} \, dx \, dh,
\end{equation}
and for $f \in H(\D)$ and $h > 0$, write $f_h(x) = f(e^{-h} e^{2\pi i x})$.

\begin{lemma}[{\cite[Lemma~2.2 and Proposition~2.3]{PZ2014}}]\label{lem:basic-prelim}
Let $0 < p < \infty$, $\alpha > 0$, and $s \ge 0$ with $p\alpha + s > 1$, and put $d = s + p(\alpha - 1)$. Let $\mu$ be a positive Borel measure on $\D$.
\begin{enumerate}
\item[(i)] For all $z = |z| e^{2\pi i y}$ and $w = |w| e^{2\pi i x}$ in $\D$,
\begin{equation}\label{eq:dist-equiv}
|1 - \bar{w} z| \asymp (1 - |w|) + (1 - |z|) + |y - x|.
\end{equation}
\item[(ii)] For every $d > 0$,
\begin{equation}\label{eq:berezin-box}
\sup_{a \in \D} \int_{\D} \frac{(1 - |a|^2)^d}{|1 - \bar{a} w|^{2d}} \, d\mu(w)
\asymp \sup_{I \subset \T} \frac{\mu(Q(I))}{|I|^d}.
\end{equation}
\item[(iii)] For every $f \in H(\D)$,
\begin{align}
\|f\|_{F(p, p\alpha - 2, s)}^p
&\asymp |f(0)|^p + \sup_{I \subset \T} \frac{1}{|I|^s} \int_{Q(I)} |f'(z)|^p (1 - |z|^2)^{p - 2 + d} \, dA(z) \nonumber \\
&\asymp |f(0)|^p + \sup_{J \subset \T} \frac{1}{|J|^s} \int_{J \times (0, |J|]} \bigl(h |f'(e^{-h} e^{2\pi i x})|\bigr)^p h^{d - 2} \, dx \, dh. \label{eq:Fs-equiv}
\end{align}
\item[(iv)] Every $f \in F(p, p\alpha - 2, s)$ satisfies the pointwise derivative bound
\begin{equation}\label{eq:growth}
|f'(z)| \lesssim \|f\|_{F(p, p\alpha - 2, s)} (1 - |z|)^{-\alpha}, \qquad z \in \D.
\end{equation}
\end{enumerate}
\end{lemma}

We introduce the test functions needed for the necessary conditions.

\begin{lemma}\label{lem:test-fn}
Let $0 < p < \infty$, $s \ge 0$, and $p\alpha + s > 1$. Let $I \subset \T$ be an arc of length $H = |I|$ with midpoint $x_I$, and set $a_I = (1 - H) e^{2\pi i x_I}$.
\begin{enumerate}
\item[(i)] Let $\alpha > 1$ and $k > \alpha - 1 + s/p + 1$. Then $f_I(z) = H^{k - (\alpha - 1)} (1 - \bar{a}_I z)^{-k}$ satisfies $\|f_I\|_{F(p, p\alpha - 2, s)} \lesssim 1$ and $|f_I(z)| \gtrsim H^{-(\alpha - 1)}$ on $Q(I)$.
\item[(ii)] Let $\alpha = 1$ and $s>0$. Then $f_I(z) = \log(4 / (1 - \bar{a}_I z))$ satisfies $\|f_I\|_{F(p, p - 2, s)} \lesssim 1$ and $|f_I(z)| \gtrsim \log(e/H)$ on $Q(I)$.
\end{enumerate}
\end{lemma}

\begin{proof}
To prove (i), set $\beta = \alpha - 1 > 0$. Then
\[
d=s+p\beta,\qquad
p-2+d=p\alpha+s-2>-1.
\] For $z \in Q(I)$, we have $1 - |a_I| = H$, $1 - |z| \le H$, and $|y - x_I| \le H / 2$. By \eqref{eq:dist-equiv}, $|1 - \bar{a}_I z| \lesssim H$, so
\[
|f_I(z)| = \frac{H^{k - \beta}}{|1 - \bar{a}_I z|^k} \gtrsim \frac{H^{k - \beta}}{H^k} = H^{-\beta}, \qquad z \in Q(I).
\]
Since $k > \beta$, we have $|f_I(0)| = H^{k - \beta} \le 1$. Moreover, $|1 - \bar{a}_I z| \ge 1 - |a_I| |z| \ge H$ for all $z \in \D$, and
\[
\begin{aligned}
|f_I'(z)| &= \frac{k |\bar{a}_I| H^{k - \beta}}{|1 - \bar{a}_I z|^{k + 1}}  \le \frac{k H^{k - \beta}}{|1 - \bar{a}_I z|^{k + 1}}.
\end{aligned}
\]
Let $J \subset \T$ be an arc of length $R = |J|$. Since $p - 2 + d > -1$, integrating in polar coordinates gives
\[
\int_{Q(J)} (1 - |z|^2)^{p - 2 + d} \, dA(z)
\asymp |J| \int_{1 - R}^{1} (1 - r)^{p - 2 + d} \, dr
= \frac{R^{p + d}}{p - 1 + d}
\asymp R^{p + d}.
\]
If $R \le H$, then using $|1 - \bar{a}_I z| \ge H$ we obtain
\begin{align*}
\frac{1}{R^s} \int_{Q(J)} |f_I'(z)|^p (1 - |z|^2)^{p - 2 + d} \, dA(z)
&\lesssim R^{-s} H^{p(k - \beta)} H^{-p(k + 1)} \int_{Q(J)} (1 - |z|^2)^{p - 2 + d} \, dA(z) \\
&\asymp R^{-s} H^{-p(\beta + 1)} R^{p + d}
= H^{-p\alpha} R^{p\alpha}
\le 1,
\end{align*}
since $p+d-s=p\alpha$ and $R\le H$.
If $R > H$, we enlarge $Q(J)$ to $\D$. Fix $v > 0$. By \eqref{eq:dist-equiv}, there exists constant $C_0 \ge 1$ such that for every $z = r e^{2\pi i y} \in \D$,
\[
|1 - \bar{a}_I z| \ge \frac{1}{C_0} \bigl(H + (1 - r) + |y - x_I|\bigr).
\]
Thus $|1 - \bar{a}_I z| < v$ implies
\[
1 - r < C_0 v \qquad \text{and} \qquad |y - x_I| < C_0 v.
\]
Let $I_v \subset \T$ be the arc with center $x_I$ and length $|I_v| = \min(2 C_0 v, 1)$, taking $I_v = \T$ when $2 C_0 v \ge 1$. For any $z = r e^{2\pi i y}$ with $|1 - \bar{a}_I z| < v$, we have $y \in I_v$ and $r \ge 1 - |I_v|$. Therefore,
\[
\{z \in \D : |1 - \bar{a}_I z| < v\} \subset Q(I_v), \qquad |I_v| \le 2 C_0 \min(v, 1).
\]
Integrating $(1 - |z|^2)^{p - 2 + d} \, dA(z)$ over $Q(I_v)$ therefore gives
\begin{equation}\label{eq:layer-area}
\int_{\{|1 - \bar{a}_I z| < v\}} (1 - |z|^2)^{p - 2 + d} \, dA(z)
\le \int_{Q(I_v)} (1 - |z|^2)^{p - 2 + d} \, dA(z)
\asymp |I_v|^{p + d}
\lesssim \min(v, 1)^{p + d}
\le v^{p + d}.
\end{equation}

Since $|1 - \bar{a}_I z| \ge H$ on $\D$, the set $\{z \in \D : |1 - \bar{a}_I z| < v\}$ is empty for $v \le H$. Writing
\[
|1 - \bar{a}_I z|^{-p(k + 1)} = p(k + 1) \int_{|1 - \bar{a}_I z|}^{\infty} v^{-p(k + 1) - 1} \, dv
\]
and applying Fubini's theorem together with \eqref{eq:layer-area}, we get
\begin{align*}
\int_{\D} |f_I'(z)|^p (1 - |z|^2)^{p - 2 + d} \, dA(z)
&\lesssim H^{p(k - \beta)} \int_{H}^{\infty} v^{-p(k + 1) - 1} \left( \int_{\{|1 - \bar{a}_I z| < v\}} (1 - |z|^2)^{p - 2 + d} \, dA(z) \right) dv \\
&\lesssim H^{p(k - \beta)} \int_{H}^{\infty} v^{p + d - p(k + 1) - 1} \, dv \\
&= H^{p(k - \beta)} \int_{H}^{\infty} v^{s + p\beta - p k - 1} \, dv \\
&= \frac{H^{p(k - \beta)} H^{s + p\beta - p k}}{p k - s - p\beta}
\asymp H^s \le R^s,
\end{align*}
where the integral converges because $p k > s + p\beta$.  Since $R > H$ and $s \ge 0$, then we obtain $H^s \le R^s$.  Dividing by $R^s$ and applying \eqref{eq:Fs-equiv} proves (i).

To prove (ii), suppose $\alpha = 1$, so $d = s$ and $p + s > 1$. Since $\RePart(1 - \bar{a}_I z) > 0$ and $|1 - \bar{a}_I z| \le 2$ on $\D$, the function $f_I(z) = \log(4 / (1 - \bar{a}_I z))$ is analytic  on $\D$  with  $|f_I(0)| = \log 4$ and $|f_I'(z)| = |\bar{a}_I| / |1 - \bar{a}_I z| \le |1 - \bar{a}_I z|^{-1}$. On $Q(I)$, we have $|1 - \bar{a}_I z| \lesssim H$ and $|1 - \bar{a}_I z| \le 2$, so
\[
|f_I(z)| \ge \RePart f_I(z) = \log \frac{4}{|1 - \bar{a}_I z|} \gtrsim \log \frac{e}{H} \qquad (z \in Q(I)).
\]
Let $J \subset \T$ be an arc of length $R = |J|$, and split $Q(J) = E_1 \cup E_2$, where
\[
E_1 = \{z \in Q(J) : |1 - \bar{a}_I z| \ge R\}, \qquad
E_2 = \{z \in Q(J) : |1 - \bar{a}_I z| < R\}.
\]
On $E_1$, we have $|f_I'(z)|^p \le R^{-p}$, so
\[
\int_{E_1} |f_I'(z)|^p (1 - |z|^2)^{p - 2 + s} \, dA(z)
\le R^{-p} \int_{Q(J)} (1 - |z|^2)^{p - 2 + s} \, dA(z)
\asymp R^{-p} R^{p + s} = R^s.
\]
On $E_2$, we write
\[
|1 - \bar{a}_I z|^{-p} = R^{-p} + p \int_{|1 - \bar{a}_I z|}^{R} v^{-p - 1} \, dv.
\]
The $R^{-p}$ term integrates over $E_2 \subset Q(J)$ to at most $C R^s$ as above. For the integral over $E_2$, Fubini's theorem and \eqref{eq:layer-area} with $d = s$ give
\begin{align*}
p \int_{E_2} \left( \int_{|1 - \bar{a}_I z|}^{R} v^{-p - 1} \, dv \right) (1 - |z|^2)^{p - 2 + s} \, dA(z)
&\le p \int_{0}^{R} v^{-p - 1} \left( \int_{\{|1 - \bar{a}_I z| < v\}} (1 - |z|^2)^{p - 2 + s} \, dA(z) \right) dv \\
&\lesssim \int_{0}^{R} v^{-p - 1} v^{p + s} \, dv \\
&= \int_{0}^{R} v^{s - 1} \, dv
= \frac{R^s}{s},
\end{align*}
because $s > 0$. Putting the bounds on $E_1$ and $E_2$ together, dividing by $R^s$, and using \eqref{eq:Fs-equiv}, we obtain (ii).
\end{proof}

\begin{lemma}[{\cite[Theorem~4.3]{PZ2014}}]\label{lem:localization}
Suppose $p > 1$, $\alpha > 1$, and $s > 0$. If $\mu$ satisfies
\[
\int_{\D} |g(z)|^p \, d\mu(z) \le M \|g\|_{\Dp_{p - 2 + d}}^p \qquad (g \in \Dp_{p - 2 + d}),
\]
then $\|f\|_{T^\infty_{p,s}(\mu)}^p \lesssim M \|f\|_{F(p, p\alpha - 2, s)}^p$ for all $f \in F(p, p\alpha - 2, s)$.
\end{lemma}

We now record the radial local supremum estimates. For $f \in H(\D)$ and $0<h\le1$, define
\[
U_f^*(x, h) = \sup \bigl\{ r |f'(e^{-r} e^{2\pi i y})| : |y - x| \le 2h, \, h/2 \le r \le \min(2h, 1) \bigr\}.
\]

\begin{lemma}\label{lem:radial}
Let $0 < p < \infty$, $\alpha > 0$, and $s \ge 0$ with $p\alpha + s > 1$, and put $d = s + p(\alpha - 1)$. For every $f \in H(\D)$,
\begin{equation}\label{eq:Ustar}
\|U_f^*\|_{p, d, s} \lesssim \|f\|_{F(p, p\alpha - 2, s)}.
\end{equation}
If $0 < p \le 1$, then for $0 < t \le H \le 1/2$ and $y \in \T$,
\begin{equation}\label{eq:small-p-rad}
|f_t(y) - f_H(y)|^p \lesssim \int_{t/2}^{\min(2H, 1)} U_f^*(y, h)^p \, \frac{dh}{h}.
\end{equation}
Let $\mu$ be finite and  $W,W_1\ge0$ Borel on $\T\times(0,\infty)$. If   $W(y, h) \le \inf_{|x - y| < \kappa h} W_1(x, h)$  for fixed $\kappa \in (0, 1]$, then for any arc $I \subset \T$ of length $H$ and fixed constants $c \ge 1$ and $c' = 1 + 2 c \kappa$,
\begin{equation}\label{eq:tonelli-avg}
\int_{\{y \in I, \, t \le c H\}} \int_{t/c}^{c H} W(y, h) \, \frac{dh}{h} \, d\mu(z)
\lesssim \int_{\{x \in c' I, \, h \le c H\}} W_1(x, h) \, \mu\bigl(\{z : |y - x| < \kappa h, \, t \le c h\}\bigr) \, \frac{dx \, dh}{h^2}.
\end{equation}
\end{lemma}

\begin{proof}
We first prove \eqref{eq:Ustar}. Fix $0 < h \le 1/4$ and $x \in \T$. For any $(y_0, r_0)$ with $|y_0 - x| \le 2h$ and $h/2 \le r_0 \le 2h \le 1/2$, set $z_0 = e^{-r_0} e^{2\pi i y_0}$. Choosing a small constant $c_0 > 0$, the disc $D(z_0, c_0 r_0)$ is contained in $\{e^{-r} e^{2\pi i y} : |y - x| < 4h, \, h/4 \le r \le 4h\}$, where $dA(z) \asymp dy \, dr$ and $r \asymp r_0 \asymp h$. Applying the submean value property gives
\[
U_f^*(x, h)^p
\lesssim \int_{|y - x| < 4h} \int_{h/4}^{\min(4h, 1)} \bigl(r |f'(e^{-r} e^{2\pi i y})|\bigr)^p \, \frac{dr \, dy}{r^2}.
\]
Let $J \subset \T$ be any arc of length $|J| \in (0, 1]$. On $J \times (0, \min(|J|, 1/4)]$, substituting this bound and applying Fubini's theorem gives
\begin{align*}
&\int_{J \times (0, \min(|J|, 1/4)]} U_f^*(x, h)^p h^{d - 2} \, dx \, dh \\
&\qquad \lesssim \int_{\{y \in 9J, \, r \le \min(4|J|, 1)\}} \bigl(r |f'(e^{-r} e^{2\pi i y})|\bigr)^p r^{d - 2}
\left( \int_{r/4}^{4r} \int_{|x - y| < 4h} \frac{dx \, dh}{h^2} \right) dy \, dr,
\end{align*}
since $h \asymp r$ implies $h^{d - 2} / r^2 \asymp r^{d - 2} / h^2$, and $x \in J$, $|y - x| < 4h \le 4|J|$ imply $y \in 9J$. Since
\[
\int_{r/4}^{4r} \int_{|x - y| < 4h} \frac{dx \, dh}{h^2}
\le \int_{r/4}^{4r} (8h) \, \frac{dh}{h^2}
= 8 \int_{r/4}^{4r} \frac{dh}{h}
= 8 \log 16,
\]
covering $9J \times (0, \min(4|J|, 1)]$ by a fixed number of boxes of the form $J_m \times (0, |J_m|]$ with $|J_m| \asymp |J|$ and using \eqref{eq:Fs-equiv} gives
\[
\frac{1}{|J|^s} \int_{J \times (0, \min(|J|, 1/4)]} U_f^*(x, h)^p h^{d - 2} \, dx \, dh
\lesssim \|f\|_{F(p, p\alpha - 2, s)}^p.
\]
If $|J| > 1/4$, then for $1/4 < h \le |J|$ we have $r \ge h/2 > 1/8$ in the definition of $U_f^*(x, h)$, so \eqref{eq:growth} gives $U_f^*(x, h) \lesssim \|f\|_{F(p, p\alpha - 2, s)}$. Integrating over $J \times (1/4, |J|]$ yields
\[
\frac{1}{|J|^s} \int_{J \times (1/4, |J|]} U_f^*(x, h)^p h^{d - 2} \, dx \, dh
\lesssim \|f\|_{F(p, p\alpha - 2, s)}^p \int_{1/4}^{1} h^{d - 2} \, dh
\lesssim \|f\|_{F(p, p\alpha - 2, s)}^p.
\]
Combining the two parts and taking the supremum over $J \subset \T$ proves \eqref{eq:Ustar}.

Next, suppose $0 < p \le 1$ and $0 < t \le H \le 1/2$. If $t = H$, then \eqref{eq:small-p-rad} is trivial. Assume $t < H$, let $N \ge 1$ be the smallest integer with $2^N t \ge H$, and set $t_j = 2^j t$ for $0 \le j \le N - 1$ and $t_N = H$. Then $t_j < t_{j + 1} \le 2 t_j \le 2 H \le 1$ for every $0 \le j \le N - 1$. Fix $j$ and any $h \in [t_j, 2 t_j]$. For every $r \in [t_j, t_{j + 1}]$, we have $h/2 \le t_j \le r \le 2 t_j \le \min(2h, 1)$, so $r |f'(e^{-r} e^{2\pi i y})| \le U_f^*(y, h)$. Since $\frac{\partial}{\partial r} f(e^{-r} e^{2\pi i y}) = -e^{-r} e^{2\pi i y} f'(e^{-r} e^{2\pi i y})$, integrating along the radius gives
\[
|f_{t_j}(y) - f_{t_{j + 1}}(y)|
\le \int_{t_j}^{t_{j + 1}} |f'(e^{-r} e^{2\pi i y})| \, dr
\le U_f^*(y, h) \int_{t_j}^{2 t_j} \frac{dr}{r}
= (\log 2) U_f^*(y, h).
\]
Raising to the $p$-th power and averaging over $h \in [t_j, 2 t_j]$ with respect to $dh/h$, we obtain
\[
|f_{t_j}(y) - f_{t_{j + 1}}(y)|^p
\le (\log 2)^{p - 1} \int_{t_j}^{2 t_j} U_f^*(y, h)^p \, \frac{dh}{h}.
\]
Here $0 < p \le 1$. Use the inequality $(a + b)^p \le a^p + b^p$ for $a, b \ge 0$, and note that the intervals $[t_j, 2 t_j)$ do not overlap and satisfy $2 t_{N - 1} < 2 H \le 1$. We get
\begin{align*}
|f_t(y) - f_H(y)|^p
&\le \sum_{j = 0}^{N - 1} |f_{t_j}(y) - f_{t_{j + 1}}(y)|^p \\
&\le (\log 2)^{p - 1} \sum_{j = 0}^{N - 1} \int_{t_j}^{2 t_j} U_f^*(y, h)^p \, \frac{dh}{h} \\
&= (\log 2)^{p - 1} \int_{t}^{2 t_{N - 1}} U_f^*(y, h)^p \, \frac{dh}{h} \\
&\le (\log 2)^{p - 1} \int_{t/2}^{\min(2H, 1)} U_f^*(y, h)^p \, \frac{dh}{h}.
\end{align*}
So \eqref{eq:small-p-rad} holds.

For \eqref{eq:tonelli-avg}, fix $y \in I$ and $0 < h \le c H \le c$. The arc $\{x \in \T : |x - y| < \kappa h\}$ has length $\min(2\kappa h, 1) \asymp h$. Since $W(y, h) \le W_1(x, h)$ on this arc, averaging over $x$ gives
\[
W(y, h) \le \frac{1}{\min(2\kappa h, 1)} \int_{|x - y| < \kappa h} W_1(x, h) \, dx
\lesssim \frac{1}{h} \int_{|x - y| < \kappa h} W_1(x, h) \, dx.
\]
Whenever $y \in I$, $t/c \le h \le c H$, and $|x - y| < \kappa h$, we have $t \le c h$ and $|x - y| < c \kappa H$, so $x \in c' I$ with $c' = 1 + 2 c \kappa$. Substituting the average bound into the left-hand side of \eqref{eq:tonelli-avg} and applying Fubini's theorem gives
\begin{align*}
\int_{\{y \in I, \, t \le c H\}} \int_{t/c}^{c H} W(y, h) \, \frac{dh}{h} \, d\mu(z)
&\lesssim \int_{\{y \in I, \, t \le c H\}} \int_{t/c}^{c H} \left( \int_{|x - y| < \kappa h} W_1(x, h) \, dx \right) \frac{dh}{h^2} \, d\mu(z) \\
&\le \int_{\{x \in c' I, \, h \le c H\}} W_1(x, h) \, \mu\bigl(\{z : |y - x| < \kappa h, \, t \le c h\}\bigr) \, \frac{dx \, dh}{h^2},
\end{align*}
which proves \eqref{eq:tonelli-avg}.
\end{proof}

We next introduce narrow Carleson boxes. For a half-open arc $I\subset\T$ with $0<|I|\le1/16$, set
\[
 S(I)=\{r e^{2\pi i y}: y\in I,\ e^{-16|I|}\le r<1\}.
\]
For $0 < |I| \le 1/16$, we have $|I| \le 1 - e^{-16|I|} \le 16|I|$, so
\[
 Q(I) \subset S(I) \subset Q(J),
\]
where $J$ is concentric with $I$ and $|J| = 16|I|$. Put $h = 16|I|$ and $\kappa = 1/16$, and let $x$ be the midpoint of $I$. Then
\[
 I_{(x,h)} = [x - \kappa h/2, \, x + \kappa h/2), \qquad
 S_{(x,h)} = S(I_{(x,h)}) = \{e^{-t} e^{2\pi i y} : y \in I_{(x,h)}, \, 0 < t \le h\}.
\]
For $0 < h < 1$, the angular width matches \cite[(1.3)]{CLZ}, and the radial depth is $1 - e^{-h}$ instead of $h$. The choice $\kappa = 1/16$ keeps the real part of the squared kernel positive in Lemma~\ref{lem:square}.

Divide $S_{(x,h)}$ into its left and right halves $S_{(x,h)}^-$ and $S_{(x,h)}^+$ over $[x - \kappa h/2, x)$ and $[x, x + \kappa h/2)$, each with inner radius $e^{-h}$. The narrow boxes over these half-arcs have depth $h/2$.

In Sections~2--4, $B = S_{(x_B, h_B)}$ denotes a narrow box with $0 < h_B \le 1$. For a bounded measurable function $v$ that vanishes near $h = 0$, set
\[
T_+ v(z) = \int_{z \in S_{(x, h)}} v(x, h) \, \frac{dx \, dh}{h^2}, \qquad
T_- v(z) = \int_0^1 \int_\T \bigl(\one_{S_{(x,h)}^+}(z) - \one_{S_{(x,h)}^-}(z)\bigr) v(x,h) \, \frac{dx \, dh}{h^2}.
\]
Both vanish when $|z| < e^{-1}$. For $v \ge 0$, we extend $T_+ v$ by monotone convergence. At $z = e^{-t} e^{2\pi i y}$, the kernel of $T_-$ is $\one_{S_{(x,h)}}(z) \sgn(y - x)$ for almost every $x$ at fixed $h$. We keep the half-open arcs above when integrating in $z$ against $\mu$. Since $h \ge t$ on the kernel support, $T_- v(z)$ is also well defined whenever $v$ is integrable on $\T \times [\eta, 1]$ for every $\eta > 0$.

\begin{lemma}\label{lem:Tplus}
Let $1 < p < \infty$, $0 \le s \le d < 1$, and $\alpha = 1 + (d - s)/p$. For bounded $v$ vanishing near $h = 0$, put
\[
C v(z) = \int_{0}^{1} \int_{\T} \frac{h v(x, h)}{1 - e^{-h} e^{-2\pi i x} z} \, \frac{dx \, dh}{h^2}.
\]
Then $\|C v\|_{F(p, p\alpha - 2, s)} \lesssim \|v\|_{p, d, s}$, and $T_+ v(z) \lesssim \RePart C v(z)$ on $\D$ whenever $v \ge 0$. Moreover, every $f \in F(p, p\alpha - 2, s)$ satisfies
\begin{equation}\label{eq:Tplus-rec}
|f(z)| \lesssim \|f\|_{F(p, p\alpha - 2, s)} + T_+ U_f^*(z), \qquad z \in \D.
\end{equation}
\end{lemma}

\begin{proof}
We first prove $T_+ v(z) \lesssim \RePart C v(z)$ when $v \ge 0$. For $z \in \D$ and $(x, h) \in \T \times (0, 1]$, set $w = e^{-h} e^{-2\pi i x} z$. Since $|w| < 1$, we have
\[
\RePart \frac{1}{1 - w} = \frac{1 - \RePart w}{|1 - w|^2} \ge \frac{1 - |w|}{|1 - w|^2} > 0.
\]
Hence $\RePart C v(z) \ge 0$ on $\D$, which gives $T_+ v(z) = 0 \le \RePart C v(z)$ for $|z| < e^{-1}$. For $z = e^{-t} e^{2\pi i y}$ with $0 < t \le 1$, we have $w = e^{-(t + h)} e^{2\pi i (y - x)}$. Whenever $z \in S_{(x, h)}$, we have $0 < t \le h \le 1$ and $|y - x| \le \kappa h / 2$, so $1 - |w| = 1 - e^{-(t + h)} \asymp h$ and $|1 - w| \asymp h + t + |y - x| \asymp h$ by \eqref{eq:dist-equiv}. Thus
\[
h \RePart \frac{1}{1 - w} \ge h \frac{1 - |w|}{|1 - w|^2} \gtrsim 1 \qquad (z \in S_{(x, h)}).
\]
Since $v \ge 0$ and $\RePart (1 - e^{-h} e^{-2\pi i x} z)^{-1} > 0$ on $\T \times (0, 1]$, we obtain
\begin{align*}
\RePart C v(z)
&= \int_{0}^{1} \int_{\T} v(x, h) \, h \RePart \frac{1}{1 - e^{-h} e^{-2\pi i x} z} \, \frac{dx \, dh}{h^2} \\
&\ge \int_{z \in S_{(x, h)}} v(x, h) \, h \RePart \frac{1}{1 - e^{-h} e^{-2\pi i x} z} \, \frac{dx \, dh}{h^2} \\
&\gtrsim \int_{z \in S_{(x, h)}} v(x, h) \, \frac{dx \, dh}{h^2}
= T_+ v(z),
\end{align*}
which gives $T_+ v(z) \lesssim \RePart C v(z)$ on $\D$.

Next, we prove \eqref{eq:Tplus-rec}. On $\{|z| \le e^{-1}\}$,  $|f(z)| \le |f(0)| + \int_{0}^{|z|} |f'(r e^{i\theta})| \, dr \lesssim \|f\|_{F(p, p\alpha - 2, s)}$. For $z = e^{-t} e^{2\pi i y}$ with $0 < t \le 1$, we have
\[
|f(e^{-t} e^{2\pi i y}) - f(e^{-1} e^{2\pi i y})|
\le \int_{t}^{1} |f'(e^{-h} e^{2\pi i y})| \, dh
= \int_{t}^{1} h |f'(e^{-h} e^{2\pi i y})| \, \frac{dh}{h}.
\]
For every $h \in [t, 1]$ and every $x \in \T$ such that $y \in I_{(x, h)}$, we have $|y - x| \le \kappa h / 2 < 2h$ and $h \in [h/2, \min(2h, 1)]$, so $h |f'(e^{-h} e^{2\pi i y})| \le U_f^*(x, h)$. Since the set $\{x \in \T : y \in I_{(x, h)}\}$ has length $\kappa h \le 1/16$, 
\[
h |f'(e^{-h} e^{2\pi i y})|
\le \frac{1}{\kappa h} \int_{x : y \in I_{(x, h)}} U_f^*(x, h) \, dx.
\]
Integrating over $h \in [t, 1]$ against $dh/h$ yields
\[
|f(e^{-t} e^{2\pi i y}) - f(e^{-1} e^{2\pi i y})|
\le \frac{1}{\kappa} \int_{t}^{1} \int_{x : y \in I_{(x, h)}} U_f^*(x, h) \, \frac{dx \, dh}{h^2}
= \frac{1}{\kappa} T_+ U_f^*(z),
\]
which combines with the bound for $|f(e^{-1} e^{2\pi i y})|$ to prove \eqref{eq:Tplus-rec}.

We prove $\|C v\|_{F(p, p\alpha - 2, s)} \lesssim \|v\|_{p, d, s}$. Differentiating gives
\[
(C v)'(z) = \int_{0}^{1} \int_{\T} \frac{e^{-h} e^{-2\pi i x} v(x, h)}{(1 - e^{-h} e^{-2\pi i x} z)^2} \, dx \, \frac{dh}{h}.
\]
Take $z = e^{-t} e^{2\pi i y}$ with $0 < t \le 1$. By \eqref{eq:dist-equiv},
\[
|1 - e^{-h} e^{-2\pi i x} z| \asymp t + h + |x - y|.
\]
Therefore,
\[
t |(C v)'(e^{-t} e^{2\pi i y})|
\lesssim \int_{0}^{1} \int_{\T} \frac{t}{(t + h + |x - y|)^2} |v(x, h)| \, dx \, \frac{dh}{h}.
\]

Set $K_{t, h}(u) = t / (t + h + |u|)^2$ and $V(x, h) = |v(x, h)| h^{(d - 1)/p}$ for $t, h > 0$. Direct integration gives
\[
\int_{\T} K_{t, h}(u) \, du
\le 2 \int_{0}^{\infty} \frac{t}{(t + h + u)^2} \, du
= \frac{2 t}{t + h},
\qquad
\|v\|_{p, d, 0}^p
= \int_{0}^{1} \|V(\cdot, h)\|_{L^p(\T)}^p \, \frac{dh}{h}.
\]
Multiplying the estimate for $t|(Cv)'|$ by $t^{(d - 1)/p}$ yields
\[
t^{(d - 1)/p} \cdot t |(C v)'(e^{-t} e^{2\pi i y})|
\lesssim \int_{0}^{1} \left(\frac{t}{h}\right)^{(d - 1)/p} \left( \int_{\T} K_{t, h}(x - y) V(x, h) \, dx \right) \frac{dh}{h}.
\]
Taking the $L^p(\T)$ norm in $y$ and applying Minkowski's and Young's inequalities on $\T$ gives
\[
\bigl\| t^{(d - 1)/p} \cdot t |(C v)'(e^{-t} e^{2\pi i \cdot})| \bigr\|_{L^p(\T)}
\lesssim \int_{0}^{1} \left(\frac{t}{h}\right)^{(d - 1)/p} \frac{t}{t + h} \|V(\cdot, h)\|_{L^p(\T)} \, \frac{dh}{h}.
\]
Set $K(u) = u^{(d - 1)/p} \frac{u}{1 + u}$ for $u > 0$. Since $-1 < (d - 1)/p < 0$, we have
\[
A := \int_{0}^{\infty} K(u) \, \frac{du}{u}
= \int_{0}^{\infty} \frac{u^{(d - 1)/p}}{1 + u} \, du < \infty.
\]
For every $t, h > 0$, substituting $u = t/h$ gives
\[
\int_{0}^{\infty} K\!\left(\frac{t}{h}\right) \frac{dh}{h}
= \int_{0}^{\infty} K\!\left(\frac{t}{h}\right) \frac{dt}{t}
= A.
\]
By H\"older's inequality,
\begin{align*}
\left(\int_{0}^{1} K\!\left(\frac{t}{h}\right) \|V(\cdot, h)\|_{L^p(\T)} \, \frac{dh}{h}\right)^p
&\le \left(\int_{0}^{\infty} K\!\left(\frac{t}{h}\right) \frac{dh}{h}\right)^{p - 1}
\int_{0}^{1} K\!\left(\frac{t}{h}\right) \|V(\cdot, h)\|_{L^p(\T)}^p \, \frac{dh}{h} \\
&= A^{p - 1} \int_{0}^{1} K\!\left(\frac{t}{h}\right) \|V(\cdot, h)\|_{L^p(\T)}^p \, \frac{dh}{h}.
\end{align*}
By Fubini's theorem, we obtain
\begin{align*}
\|t (C v)'\|_{p, d, 0}^p
&= \int_{0}^{1} \bigl\| t^{(d - 1)/p} \cdot t |(C v)'(e^{-t} e^{2\pi i \cdot})| \bigr\|_{L^p(\T)}^p \, \frac{dt}{t} \\
&\lesssim A^{p - 1} \int_{0}^{1} \|V(\cdot, h)\|_{L^p(\T)}^p
\left(\int_{0}^{\infty} K\!\left(\frac{t}{h}\right) \frac{dt}{t}\right) \frac{dh}{h} \\
&= A^p \int_{0}^{1} \|V(\cdot, h)\|_{L^p(\T)}^p \, \frac{dh}{h}
= A^p \|v\|_{p, d, 0}^p,
\end{align*}
so $\|t (C v)'\|_{p, d, 0} \lesssim \|v\|_{p, d, 0}$.

Let $I \subset \T$ be an arc with $H = |I| \in (0, 1]$, and put $v = v_1 + v_2$, where
\[
v_1 = v \one_{4 I \times (0, \min(4 H, 1)]}, \qquad v_2 = v - v_1.
\]

Cover $4 I \times (0, \min(4 H, 1)]$ by a fixed number of boxes of size $\asymp H$. By the global estimate above,
\[
\int_{0}^{H} \int_{I} \bigl(t |(C v_1)'(e^{-t} e^{2\pi i y})|\bigr)^p t^{d - 2} \, dy \, dt
\le \|t (C v_1)'\|_{p, d, 0}^p
\lesssim \|v_1\|_{p, d, 0}^p
\lesssim H^s \|v\|_{p, d, s}^p.
\]
For $v_2$, we first show that for any $R \in (0, 1]$ and $y \in \T$,
\begin{equation}\label{eq:far-holder}
\int_{|x - y| \le R} \int_{0}^{R} |v(x, h)| \, \frac{dh \, dx}{h}
\lesssim R^{1 - (d - s)/p} \|v\|_{p, d, s}.
\end{equation}
Applying H\"older's inequality with  $p$ and $p' = p / (p - 1)$ gives
\begin{align*}
&\int_{|x - y| \le R} \int_{0}^{R} |v(x, h)| \, \frac{dh \, dx}{h} \\
&\qquad \le \left( \int_{|x - y| \le R} \int_{0}^{R} |v(x, h)|^p h^{d - 2} \, dh \, dx \right)^{1/p}
\left( \int_{|x - y| \le R} \int_{0}^{R} h^{-1 + (1 - d)/(p - 1)} \, dh \, dx \right)^{1/p'},
\end{align*}
since $\bigl(-1 - (d - 2)/p\bigr) p' = (2 - p - d)/(p - 1) = -1 + (1 - d)/(p - 1)$. Because $d < 1$ and $p > 1$, we have $(1 - d)/(p - 1) > 0$, so the second factor is comparable to
\[
\bigl(R \cdot R^{(1 - d)/(p - 1)}\bigr)^{(p - 1)/p}
= R^{(p - d)/p}
= R^{1 - d/p},
\]
For the first factor, the set $\{x \in \T : |x - y| \le R\}$ is covered up to endpoints by two arcs $J_1, J_2 \subset \T$ of length $R$. By \eqref{eq:Xds}, we have
\begin{align*}
\int_{|x - y| \le R} \int_{0}^{R} |v(x, h)|^p h^{d - 2} \, dh \, dx
&\le \sum_{m = 1}^{2} \int_{J_m \times (0, R]} |v(x, h)|^p h^{d - 2} \, dx \, dh \\
&\le 2 R^s \|v\|_{p, d, s}^p,
\end{align*}
and hence
\[
\left( \int_{|x - y| \le R} \int_{0}^{R} |v(x, h)|^p h^{d - 2} \, dh \, dx \right)^{1/p}
\lesssim R^{s/p} \|v\|_{p, d, s}.
\]
Multiplying the two bounds yields
\[
\int_{|x - y| \le R} \int_{0}^{R} |v(x, h)| \, \frac{dh \, dx}{h}
\lesssim R^{s/p} \|v\|_{p, d, s} \cdot R^{1 - d/p}
= R^{1 - (d - s)/p} \|v\|_{p, d, s},
\]
which proves \eqref{eq:far-holder}.

Let $(y, t) \in I \times (0, H]$. If $4 H \ge 1$, then $v_2 \equiv 0$. Otherwise, wherever $v_2(x,h)\ne0$ we have either $x \notin 4 I$  or $h > 4 H$, and hence $h + |x - y| \ge H$. Decomposing $\operatorname{supp}(v_2)$ into dyadic sets $2^j H \le h + |x - y| < 2^{j + 1} H$ ($j \ge 0$) and applying \eqref{eq:far-holder} with $R = \min(2^{j + 1} H, 1)$  gives
\begin{align*}
t |(C v_2)'(e^{-t} e^{2\pi i y})|
&\lesssim \sum_{j = 0}^{\infty} \frac{t}{(2^j H)^2} \int_{|x - y| \le \min(2^{j + 1} H, 1)} \int_{0}^{\min(2^{j + 1} H, 1)} |v(x, h)| \, \frac{dh \, dx}{h} \\
&\lesssim \sum_{j = 0}^{\infty} \frac{t}{(2^j H)^2} (2^{j + 1} H)^{1 - (d - s)/p} \|v\|_{p, d, s} \\
&= 2^{1 - (d - s)/p} t H^{-1 - (d - s)/p} \|v\|_{p, d, s} \sum_{j = 0}^{\infty} 2^{-j(1 + (d - s)/p)} \\
&\lesssim t H^{-1 - (d - s)/p} \|v\|_{p, d, s},
\end{align*}
because $1 + (d - s)/p \ge 1 > 0$. This yields
\begin{align*}
\int_{0}^{H} \int_{I} \bigl(t |(C v_2)'(e^{-t} e^{2\pi i y})|\bigr)^p t^{d - 2} \, dy \, dt
&\lesssim H^{-p - d + s} \|v\|_{p, d, s}^p \cdot H \int_{0}^{H} t^{p + d - 2} \, dt \\
&\asymp H^{-p - d + s} \cdot H \cdot H^{p + d - 1} \|v\|_{p, d, s}^p
= H^s \|v\|_{p, d, s}^p,
\end{align*}
since $p + d - 2 > -1$. Also, by \eqref{eq:far-holder} with $R = 1$,
\[
|C v(0)| \le \int_{\T} \int_{0}^{1} |v(x, h)| \, \frac{dh \, dx}{h} \lesssim \|v\|_{p, d, s}.
\]
Add the bounds for $v_1$ and $v_2$ and use \eqref{eq:Fs-equiv}. This finishes the proof.
\end{proof}

If $d = 1$, the second factor in the proof of \eqref{eq:far-holder} has $\int_0^R dh/h$, which blows up. Next we subtract the two half-boxes to get cancellation.

\begin{lemma}\label{lem:Tminus}
Let $1 < p < \infty$, $0 \le s \le 1$, $d = 1$, and $\alpha = 1 + (1 - s)/p$. Put $A = \sup_{I \subset \T} |I|^{-1} \mu(Q(I))<\infty$. For every real-valued bounded $v$ supported away from $h = 0$, there exists a bounded analytic function $G$ on $\D$ such that
\begin{align}
\|G\|_{F(p, p\alpha - 2, s)} &\lesssim \|v\|_{p, 1, s}, \label{eq:G-norm} \\
\int_{\D} |T_- v(z) - \RePart G(z)|^p \, d\mu(z) &\lesssim A \|v\|_{p, 1, 0}^p. \label{eq:G-err}
\end{align}
Conversely, for any $f \in \Dp_{p - 1}$, set $v(x, h) = -h \partial_h f_h(x)$. There is a nonzero constant $c_0$ depending only on $\kappa$ such that
\begin{equation}\label{eq:rec-L1}
\int_{\D} |f(z) - f(0) - c_0 T_- v(z)|^p \, d\mu(z) \lesssim A \|f\|_{\Dp_{p - 1}}^p.
\end{equation}
\end{lemma}

\begin{proof}
Let $P_t(y) = (1 - e^{-2t}) / |1 - e^{-t} e^{2\pi i y}|^2$ be the Poisson kernel, set $\psi_h(y) = h^{-1} \sgn(y) \one_{\{|y| < \kappa h/2\}}$ for $0 < h \le 1$, and write $v_h(x) = v(x, h)$. Here $\sgn(0)=0$ and $*$ denotes convolution on $\T$. For $h>1$ we set $v_h$ and integrands containing it equal to zero. Put
\[
U_t(y) = \int_{0}^{1} (P_t * \psi_h * v_h)(y) \, \frac{dh}{h}.
\]
The function $U_t$ is harmonic on $\D$, so there is $G \in H(\D)$ such that $\RePart G(e^{-t} e^{2\pi i y}) = U_t(y)$ and $\ImPart G(0) = 0$. As $\psi_h$ is odd, $\int_{\T} \psi_h = 0$, so $\int_{\T} U_t = 0$. Thus $G(0) = 0$.

We now show $G \in H^\infty(\D)$. Choose $\eta > 0$ so that $v_h = 0$ whenever $0 < h < \eta$, and define
\[
g(y) = \int_{\eta}^{1} (\psi_h * v_h)(y) \, \frac{dh}{h}, \qquad U_t = P_t * g.
\]
Note that $\psi_h$ only takes values $0$ and $\pm h^{-1}$ and has three jumps, so for all $u \in \T$,
\begin{equation}\label{eq:psi-shift}
\|\psi_h(\cdot - u) - \psi_h\|_{L^1(\T)} \lesssim \min\!\left(1, \frac{|u|}{h}\right).
\end{equation}
Hence, for every $y, u \in \T$,
\[
|g(y - u) - g(y)|
\le \int_{\eta}^{1} \|\psi_h(\cdot - u) - \psi_h\|_{L^1(\T)} \|v_h\|_\infty \, \frac{dh}{h}
\lesssim \|v\|_\infty |u| \int_{\eta}^{1} \frac{dh}{h^2}
\lesssim \eta^{-1} \|v\|_\infty |u|.
\]
Thus $g$ is Lipschitz on $\T$. By the conjugate Poisson formula, both $U$ and its harmonic conjugate are bounded on $\D$, and so $G$ is bounded on $\D$.

Next, we establish kernel estimates for
\[
K_{t, h} = t \nabla_{t, y} P_t * \psi_h, \qquad
E_{t, h} = P_t * \psi_h - \one_{\{t \le h\}} \psi_h.
\]
For $0<t\le1$ and $|y|\le1/2$, direct differentiation gives
\[
|P_t(y)| + |t \nabla_{t, y} P_t(y)| \lesssim \frac{t}{(t + |y|)^2}, \qquad
|\partial_y P_t(y)| + |t \partial_y \nabla_{t, y} P_t(y)| \lesssim \frac{t}{(t + |y|)^3}.
\]
We claim that both $W = K$ and $W = E$ satisfy, for all $0 < t, h \le 1$,
\begin{align}
\|W_{t, h}\|_{L^1(\T)} &\lesssim \min\!\left(\frac{t}{h}, \frac{h}{t}\right)^{1/2}, \label{eq:W-L1} \\
|W_{t, h}(y)| &\lesssim \begin{cases}
h^{-1} (1 + |y|/h)^{-2}, & t \le h, \\
(h/t) \, t^{-1} (1 + |y|/t)^{-2}, & h < t,
\end{cases} \label{eq:W-pt}
\end{align}
and, whenever $|y| > 2(t + h)$,
\begin{equation}\label{eq:W-far}
|W_{t, h}(y)| \lesssim \frac{t h}{|y|^3}.
\end{equation}

When $h < t$, we have $W_{t, h} = Q_t * \psi_h$, where $Q_t$ denotes either $t \nabla_{t, y} P_t$ or $P_t$. Since $\int_{\T} \psi_h(u) \, du = 0$ and $\operatorname{supp}(\psi_h) \subset \{|u| \le \kappa h/2\}$ with $\kappa h/2 < t/2$, we have $t + |y - w| \asymp t + |y|$ for all $|w| \le \kappa h/2$. By the mean value theorem,
\begin{align*}
|W_{t, h}(y)|
&= \left| \int_{|u| < \kappa h/2} \bigl(Q_t(y - u) - Q_t(y)\bigr) \psi_h(u) \, du \right| \\
&\le \int_{|u| < \kappa h/2} |u| \sup_{|w| \le \kappa h/2} |\partial_y Q_t(y - w)| \, |\psi_h(u)| \, du \\
&\lesssim h \cdot \frac{t}{(t + |y|)^3} \|\psi_h\|_{L^1(\T)}
\lesssim \frac{t h}{(t + |y|)^3}.
\end{align*}
This gives \eqref{eq:W-far}, the second line of \eqref{eq:W-pt}, and, after integrating over $y \in \T$,
\[
\|W_{t, h}\|_{L^1(\T)} \lesssim \frac{h}{t} \le \left(\frac{h}{t}\right)^{1/2}.
\]

When $t \le h$, since $\int_{\T} t \nabla_{t, y} P_t(u) \, du = (0, 0)$ and $\int_{\T} P_t(u) \, du = 1$, we can write in both cases
\[
W_{t, h}(y) = \int_{\T} Q_t(u) \bigl(\psi_h(y - u) - \psi_h(y)\bigr) \, du.
\]
By Minkowski's inequality and \eqref{eq:psi-shift},
\begin{align*}
\|W_{t, h}\|_{L^1(\T)}
&\le \int_{\T} |Q_t(u)| \|\psi_h(\cdot - u) - \psi_h\|_{L^1(\T)} \, du \\
&\lesssim \int_{|u| \le h} \frac{t}{(t + |u|)^2} \frac{|u|}{h} \, du
+ \int_{h < |u| \le 1/2} \frac{t}{|u|^2} \, du \\
&\lesssim \frac{t}{h} \log\!\left(1 + \frac{h}{t}\right) + \frac{t}{h}
\lesssim \left(\frac{t}{h}\right)^{1/2},
\end{align*}
which gives \eqref{eq:W-L1}. For $|y| \le 2h$, since $\|Q_t\|_{L^1(\T)} \lesssim 1$ and $\|\psi_h\|_\infty = h^{-1}$, we have
\[
|W_{t, h}(y)|
\le \bigl(\|Q_t\|_{L^1(\T)} + 1\bigr) \|\psi_h\|_\infty
\lesssim h^{-1}
\asymp h^{-1} (1 + |y|/h)^{-2}.
\]
For $|y| > 2h$, we have $\psi_h(y) = 0$ and $|y - w| \asymp |y|$ for $|w| \le \kappa h/2$. Since $\int_{\T} \psi_h = 0$, the mean value theorem gives
\[
|W_{t, h}(y)|
\lesssim \frac{t h}{(t + |y|)^3}
\le \frac{h^2}{|y|^3}
\lesssim h^{-1} (1 + |y|/h)^{-2}.
\]
This proves \eqref{eq:W-L1}--\eqref{eq:W-far}.

We next prove \eqref{eq:G-norm}. Because $t \nabla_{t, y} U_t(y) = \int_{0}^{1} (K_{t, h} * v_h)(y) \, dh / h$, Minkowski's and Young's inequalities on $\T$ give
\[
\|t \nabla_{t, y} U_t\|_{L^p(\T)}
\le \int_{0}^{1} \|K_{t, h}\|_{L^1(\T)} \|v_h\|_{L^p(\T)} \, \frac{dh}{h}
\lesssim \int_{0}^{1} \min\!\left(\frac{t}{h}, \frac{h}{t}\right)^{1/2} \|v_h\|_{L^p(\T)} \, \frac{dh}{h}.
\]
Since $\int_{0}^{\infty} \min(r, r^{-1})^{1/2} \, dr / r = 4$, Young's inequality on $((0, \infty), dh / h)$ yields
\[
\|t \nabla U\|_{p, 1, 0} \lesssim \|v\|_{p, 1, 0}.
\]
If $|I| = H > 1/2$, then this directly gives
\[
\int_{0}^{H} \int_{I} |t \nabla_{t, y} U_t(y)|^p \, \frac{dy \, dt}{t}
\lesssim \|v\|_{p, 1, 0}^p
\le \|v\|_{p, 1, s}^p
\asymp H^s \|v\|_{p, 1, s}^p.
\]
Now fix an arc $I \subset \T$ of length $H \in (0, 1/2]$. Split $v = v_1 + v_2$ with $v_1 = v \one_{32 I \times (0, 4H]}$ and $v_2 = v - v_1$, and write $U = U^{(1)} + U^{(2)}$ accordingly. Covering $32 I$ by at most eight arcs of length $\min(4H,1)$ and applying the global bound to $v_1$ yields
\[
\int_{0}^{H} \int_{I} |t \nabla_{t, y} U^{(1)}_t(y)|^p \, \frac{dy \, dt}{t}
\lesssim \|v_1\|_{p, 1, 0}^p
= \int_{0}^{4H} \int_{32 I} |v_h(x)|^p \, \frac{dx \, dh}{h}
\lesssim H^s \|v\|_{p, 1, s}^p.
\]
For $v_2$ and $(y, t) \in I \times (0, H]$, split $\{v_2\ne0\}$ into two regions.
\[
\Omega_1 = \{(x, h) \in \{v_2\ne0\} : |x - y| > 2(t + h)\}, \qquad
\Omega_2 = \{(x, h) \in \{v_2\ne0\} : |x - y| \le 2(t + h)\}.
\]

On $\Omega_1$, we have $|x - y| > H$, $h < |x - y|/2$, and $|K_{t, h}(y - x)| \lesssim t h |x - y|^{-3}$ by \eqref{eq:W-far}. For any $R \in (0, 1]$, H\"older's inequality with respect to $dx \, dh / h$ gives
\begin{align*}
\int_{|x - y| \le R} \int_{0}^{R} |v_h(x)| \, dh \, dx
&\le \left( \int_{|x - y| \le R} \int_{0}^{R} |v_h(x)|^p \, \frac{dh \, dx}{h} \right)^{1/p}
\left( \int_{|x - y| \le R} \int_{0}^{R} h^{p' - 1} \, dh \, dx \right)^{1/p'} \\
&\lesssim R^{s/p} \|v\|_{p, 1, s} \cdot R^{1 + 1/p'}
= R^{2 - (1 - s)/p} \|v\|_{p, 1, s}.
\end{align*}
Summing over dyadic sets $2^j H \le |x - y| < 2^{j + 1} H$ ($j \ge 0$) bounds the $\Omega_1$ integral by
\begin{align*}
\iint_{\Omega_1} |K_{t, h}(y - x)| |v_h(x)| \, \frac{dx \, dh}{h}
&\lesssim \sum_{j = 0}^{\infty} \frac{t}{(2^j H)^3} \int_{|x - y| \le \min(2^{j + 1} H, 1)} \int_{0}^{\min(2^{j + 1} H, 1)} |v_h(x)| \, dh \, dx \\
&\lesssim \sum_{j = 0}^{\infty} \frac{t}{(2^j H)^3} (2^{j + 1} H)^{2 - (1 - s)/p} \|v\|_{p, 1, s} \\
&\lesssim t H^{-1 - (1 - s)/p} \|v\|_{p, 1, s},
\end{align*}
since $1 + (1 - s)/p \ge 1 > 0$.

On $\Omega_2$, we must have $h > 4H$ . Since $t \le H < h/4$, we also have $|x - y| \le 2(t + h) < 3h$. Interpolating between \eqref{eq:W-L1} and $\|K_{t, h}\|_\infty \lesssim h^{-1}$ (from \eqref{eq:W-pt}) gives
\[
\|K_{t, h}\|_{L^{p'}(\T)}
\le \|K_{t, h}\|_{L^1(\T)}^{1/p'} \|K_{t, h}\|_\infty^{1/p}
\lesssim \left(\frac{t}{h}\right)^{1/(2p')} h^{-1/p}.
\]
Applying H\"older's inequality yields
\begin{align*}
&\iint_{\Omega_2} |K_{t, h}(y - x)| |v_h(x)| \, \frac{dx \, dh}{h} \\
&\qquad \le \sum_{2^j \ge 4} \int_{2^j H}^{2^{j + 1} H} \|K_{t, h}\|_{L^{p'}(\T)}
\left( \int_{|x - y| \le 6 \cdot 2^j H} |v_h(x)|^p \, dx \right)^{1/p} \frac{dh}{h} \\
&\qquad \lesssim \sum_{2^j \ge 4} \left(\frac{t}{2^j H}\right)^{1/(2p')} (2^j H)^{-1/p}
\left( \int_{2^j H}^{2^{j + 1} H} \int_{|x - y| \le 6 \cdot 2^j H} |v_h(x)|^p \, \frac{dx \, dh}{h} \right)^{1/p} \\
&\qquad \lesssim \sum_{2^j \ge 4} \left(\frac{t}{2^j H}\right)^{1/(2p')} (2^j H)^{-(1 - s)/p} \|v\|_{p, 1, s} \\
&\qquad \lesssim \left(\frac{t}{H}\right)^{1/(2p')} H^{-(1 - s)/p} \|v\|_{p, 1, s},
\end{align*}
since $1/(2p') + (1 - s)/p > 0$.

Raising the estimates on $\Omega_1$ and $\Omega_2$ gives
\begin{align*}
\int_{0}^{H} \int_{I} |t \nabla_{t, y} U^{(2)}_t(y)|^p \, \frac{dy \, dt}{t}
&\lesssim \|v\|_{p, 1, s}^p \int_{0}^{H} \int_{I} \left( t^p H^{-p - (1 - s)} + \left(\frac{t}{H}\right)^{p/(2p')} H^{-(1 - s)} \right) \frac{dy \, dt}{t} \\
&\lesssim H \cdot H^{-(1 - s)} \|v\|_{p, 1, s}^p
= H^s \|v\|_{p, 1, s}^p.
\end{align*}
The Cauchy--Riemann equations give
\[
 |G'(e^{-t}e^{2\pi i y})|
 =e^t\left(|\partial_t U_t(y)|^2+(2\pi)^{-2}|\partial_y U_t(y)|^2\right)^{1/2}.
\]
Since $0<t\le1$ in \eqref{eq:Fs-equiv}, combining the estimates for $U^{(1)}$ and $U^{(2)}$ and using $G(0)=0$ proves \eqref{eq:G-norm}.

We next prove \eqref{eq:G-err}. For $z = e^{-t} e^{2\pi i y}$ with $0 < t \le 1$, we have
\[
U_t(y) - T_- v(e^{-t} e^{2\pi i y}) = \int_{0}^{1} (E_{t, h} * v_h)(y) \, \frac{dh}{h}.
\]
Set $P_h^*(y) = h^{-1} (1 + |y|/h)^{-2}$ and $\gamma = (p - 1)/4 > 0$. By H\"older's inequality in $x$ together with \eqref{eq:W-L1} and \eqref{eq:W-pt}, we obtain
\[
|(E_{t, h} * v_h)(y)|
\le \|E_{t, h}\|_{L^1(\T)}^{1/p'} \left( \int_{\T} |E_{t, h}(y - x)| |v_h(x)|^p \, dx \right)^{1/p}
\lesssim \left(\frac{t}{h}\right)^{1/(2p')} (P_h^* * |v_h|^p)(y)^{1/p}
\]
for $t \le h$, and similarly
\[
|(E_{t, h} * v_h)(y)|
\lesssim \left(\frac{h}{t}\right)^{1/(2p')} (P_t^* * |v_h|^p)(y)^{1/p}
\]
for $0 < h < t$. Writing $(t/h)^{1/(2p')} = (t/h)^{1/(4p')} (t/h)^{1/(4p')}$ and applying H\"older's inequality gives
\begin{align*}
\left( \int_{t}^{1} |(E_{t, h} * v_h)(y)| \, \frac{dh}{h} \right)^p
&\lesssim \left( \int_{t}^{1} \left(\frac{t}{h}\right)^{1/4} \frac{dh}{h} \right)^{p - 1}
\int_{t}^{1} \left(\frac{t}{h}\right)^{\gamma} (P_h^* * |v_h|^p)(y) \, \frac{dh}{h} \\
&\lesssim \int_{t}^{1} \left(\frac{t}{h}\right)^{\gamma} (P_h^* * |v_h|^p)(y) \, \frac{dh}{h}.
\end{align*}
Applying the same argument on $(0, t)$ yields
\begin{equation}\label{eq:err-pt}
|U_t(y) - T_- v(e^{-t} e^{2\pi i y})|^p
\lesssim \int_{t}^{1} \left(\frac{t}{h}\right)^{\gamma} (P_h^* * |v_h|^p)(y) \, \frac{dh}{h}
+ \int_{0}^{t} \left(\frac{h}{t}\right)^{\gamma} (P_t^* * |v_h|^p)(y) \, \frac{dh}{h}.
\end{equation}

For fixed $(x, h)$, splitting $\{z = e^{-t} e^{2\pi i y} : t \le h\}$ into $|y - x| < h$ and the sets $2^j h \le |y - x| < 2^{j + 1} h$ ($j \ge 0$), and using $\mu(Q(J)) \le A |J|$, gives
\begin{align}
\int_{\{t \le h\}} P_h^*(y - x) \, d\mu(z)
&\lesssim h^{-1} \mu\bigl(\{t \le h, \, |y - x| < h\}\bigr) \nonumber \\
&\quad + \sum_{j = 0}^{\infty} h^{-1} 2^{-2j} \mu\bigl(\{t \le h, \, |y - x| < 2^{j + 1} h\}\bigr) \nonumber \\
&\lesssim A + A \sum_{j = 0}^{\infty} 2^{-j}
\lesssim A. \label{eq:Ph-mu}
\end{align}
For $h < t \le 1$, restricting the integral in $r$ below to $r \in [t, 2t] \subset [h, 2]$ gives
\[
\left(\frac{h}{t}\right)^{\gamma} P_t^*(y - x)
\lesssim \int_{h}^{2} \left(\frac{h}{r}\right)^{\gamma} \one_{\{t \le r\}} P_r^*(y - x) \, \frac{dr}{r}.
\]
Applying Fubini's theorem and \eqref{eq:Ph-mu} at  $r$ yields
\[
\int_{\{h < t \le 1\}} \left(\frac{h}{t}\right)^{\gamma} P_t^*(y - x) \, d\mu(z)
\lesssim \int_{h}^{2} \left(\frac{h}{r}\right)^{\gamma} \left( \int_{\{t \le r\}} P_r^*(y - x) \, d\mu(z) \right) \frac{dr}{r}
\lesssim A \int_{h}^{2} \left(\frac{h}{r}\right)^{\gamma} \frac{dr}{r}
\lesssim A.
\]
Integrating \eqref{eq:err-pt} over $\{e^{-1} \le |z| < 1\}$ via Fubini's theorem gives
\[
\int_{\{e^{-1} \le |z| < 1\}} |T_- v(z) - \RePart G(z)|^p \, d\mu(z)
\lesssim A \|v\|_{p, 1, 0}^p.
\]
On $\{|z| < e^{-1}\}$, we have $T_- v(z) = 0$, $\mu(\D) \le A$, and $\|\partial_y P_t\|_\infty\lesssim e^{-t}$. Because $\int_\T\psi_h=0$, subtracting $P_t(y)$ inside the convolution gives $|(P_t * \psi_h)(y)| \lesssim h$ for $t > 1 \ge h$, and H\"older's inequality then gives
\[
|U_t(y)|
\lesssim \int_{0}^{1} h \|v_h\|_{L^p(\T)} \, \frac{dh}{h}
\lesssim \|v\|_{p, 1, 0}.
\]
Together with the boundary estimate, this proves \eqref{eq:G-err}.

We now verify \eqref{eq:rec-L1}. Let $\psi(u) = \sgn(u) \one_{\{|u| < \kappa/2\}}$ on $\R$, and extend $\psi_h$ to all $h > 0$ by setting $\psi_h(y) = \sum_{k \in \Z} h^{-1} \psi((y + k)/h)$. For each monomial $f(z) = z^n$ ($n \ge 1$), we have $f_r(x) = e^{-n r} e^{2\pi i n x}$ and $-\partial_r f_r(x) = n e^{-n r} e^{2\pi i n x}$. Since $\psi$ is real and odd, the $n$-th Fourier coefficient of $\psi_h$ is
\[
\widehat{\psi_h}(n)
= \int_{-\infty}^{\infty} \psi(u) e^{-2\pi i n h u} \, du
= -2i \int_{0}^{\infty} \psi(u) \sin(2\pi n h u) \, du.
\]
Integrating in $h \in (0, \infty)$ gives
\begin{align*}
\int_{0}^{\infty} \bigl(\psi_h * (-\partial_r f_r)|_{r = t + h}\bigr)(y) \, dh
&= f_t(y) \cdot (-2i) \int_{0}^{\infty} \psi(u) \left( \int_{0}^{\infty} n e^{-n h} \sin(2\pi n h u) \, dh \right) du \\
&= f_t(y) \cdot (-2i) \int_{0}^{\infty} \psi(u) \frac{2\pi u}{1 + 4\pi^2 u^2} \, du
= c_0^{-1} f_t(y),
\end{align*}
where
\[
c_0^{-1} = -4\pi i \int_{0}^{\kappa/2} \frac{u}{1 + 4\pi^2 u^2} \, du = -\frac{i}{2\pi}\log(1+\pi^2\kappa^2) \neq 0.
\]
For $f(z)=\sum_{n\ge0}a_nz^n\in\Dp_{p-1}$ and fixed $t>0$, we may sum these identities. Indeed, $\|\psi_h\|_1\le\kappa$ and the absolute integrals are bounded in sum by $\kappa\sum_{n\ge1}|a_n|e^{-nt}\int_0^\infty n e^{-nh}\,dh<\infty$. Thus
\[
f_t(y) - f(0) = c_0 \int_{0}^{\infty} \bigl(\psi_h * (-\partial_r f_r)|_{r = t + h}\bigr)(y) \, dh.
\]

Comparing this identity with $T_- v(e^{-t} e^{2\pi i y}) = \int_{t}^{1} (\psi_h * (-\partial_h f_h))(y) \, dh$ ($0 < t \le 1$) splits the error into three integrals:
\begin{align*}
|f_t(y) - f(0) - c_0 T_- v(e^{-t} e^{2\pi i y})|
&\lesssim \int_{1}^{\infty} |\psi_h * \partial_r f_r|_{r = t + h}(y)| \, dh
+ \int_{0}^{t} |\psi_h * \partial_r f_r|_{r = t + h}(y)| \, dh \\
&\quad + \int_{t}^{1} \bigl|\psi_h * \bigl(\partial_r f_r|_{r = t + h} - \partial_h f_h\bigr)(y)\bigr| \, dh.
\end{align*}
When $h > 1$, we have $r = t + h > 1$, so interior derivative estimates give $|\partial_r f_r|_{r = t + h}(x)| \lesssim e^{-h} \|f\|_{\Dp_{p - 1}}$. Since $\|\psi_h\|_{L^1(\T)} \le \|\psi\|_{L^1(\R)} = \kappa$, the integral over $(1, \infty)$ is at most
\[
\int_{1}^{\infty} |\psi_h * \partial_r f_r|_{r = t + h}(y)| \, dh
\lesssim \int_{1}^{\infty} e^{-h} \|f\|_{\Dp_{p - 1}} \, dh
\lesssim \|f\|_{\Dp_{p - 1}}.
\]

For $t \ge 1/8$, the interior derivative bound gives
\[
|f_t(y) - f(0) - c_0 T_- v(e^{-t} e^{2\pi i y})| \lesssim \|f\|_{\Dp_{p - 1}}.
\]
Note that for $t > 1$, we have $T_- v = 0$.

Now take $0 < t < 1/8$. For $0 < h < t$ and $|x - y| < \kappa h / 2 < 2t$, we have
\[
r = t + h \in (t, 2t) \subset [t/2, \min(2t, 1)], \qquad |\partial_r f_r|_{r = t + h}(x)| \le t^{-1} U_f^*(y, t).
\]
Therefore,
\[
\int_{0}^{t} |\psi_h * \partial_r f_r|_{r = t + h}(y)| \, dh
\lesssim \int_{0}^{t} t^{-1} U_f^*(y, t) \, dh
= U_f^*(y, t).
\]

For the third integral, the part $1/8 \le h \le 1$ is bounded by $C \|f\|_{\Dp_{p - 1}}$ by interior derivative estimates. For $0<h\le1$, define
\[
\widetilde{U}_f(y, h)
= \sup \bigl\{ \rho |f'(e^{-\rho} e^{2\pi i \xi})| : |\xi - y| \le 4h, \, h/4 \le \rho \le \min(4h, 1) \bigr\}.
\]
For $t\le h<1/8$, let $|x - y| < \kappa h / 2$ and $r \in [h, t + h] \subset [h, 2h]$, and put $w = e^{-r} e^{2\pi i x}$. Since $f_r(x) = f(w)$, we have $\partial_r f_r(x) = -w f'(w)$ and
\[
\partial_r^2 f_r(x) = w f'(w) + w^2 f''(w).
\]
Every point $\zeta = e^{-\rho} e^{2\pi i \xi}$ in the disc $D(w, h/4)$ satisfies $|\xi - y| \le 4h$ and $h/4 \le \rho \le 4h < 1$, so
\[
|f'(\zeta)| \le \rho^{-1} \widetilde{U}_f(y, h) \lesssim h^{-1} \widetilde{U}_f(y, h) \qquad \bigl(\zeta \in D(w, h/4)\bigr).
\]
By Cauchy's estimate on $D(w, h/4)$, we obtain
\[
|f''(w)|
\le \frac{4}{h} \sup_{\zeta \in D(w, h/4)} |f'(\zeta)|
\lesssim h^{-2} \widetilde{U}_f(y, h),
\]
and hence
\[
|\partial_r^2 f_r(x)|
\le |f'(w)| + |f''(w)|
\lesssim h^{-1} \widetilde{U}_f(y, h) + h^{-2} \widetilde{U}_f(y, h)
\lesssim h^{-2} \widetilde{U}_f(y, h).
\]
Therefore, the fundamental theorem of calculus yields
\[
\bigl|\partial_r f_r|_{r = t + h}(x) - \partial_h f_h(x)\bigr|
\le t \sup_{r \in [h, t + h]} |\partial_r^2 f_r(x)|
\lesssim \frac{t}{h^2} \widetilde{U}_f(y, h).
\]

Since $\|\psi_h\|_{L^1(\T)} = \kappa$, integrating in $h$ yields
\[
\int_{t}^{1} \bigl|\psi_h * \bigl(\partial_r f_r|_{r = t + h} - \partial_h f_h\bigr)(y)\bigr| \, dh
\lesssim \|f\|_{\Dp_{p - 1}} + \int_{t}^{1} \frac{t}{h} \widetilde{U}_f(y, h) \, \frac{dh}{h}.
\]
By H\"older's inequality with respect to $(t/h) \, dh / h$, we have
\[
\left( \int_{t}^{1} \frac{t}{h} \widetilde{U}_f(y, h) \, \frac{dh}{h} \right)^p
\le \left( \int_{t}^{1} \frac{t}{h} \, \frac{dh}{h} \right)^{p - 1}
\int_{t}^{1} \frac{t}{h} \widetilde{U}_f(y, h)^p \, \frac{dh}{h}
\le \int_{t}^{1} \frac{t}{h} \widetilde{U}_f(y, h)^p \, \frac{dh}{h}.
\]
We now integrate these two local supremum terms over $\{0 < t < 1/8\}$. Define
\[
\widehat{U}_f(x, h) = \sup \bigl\{ \rho |f'(e^{-\rho} e^{2\pi i \xi})| : |\xi - x| \le 5h, \, h/4 \le \rho \le \min(4h, 1) \bigr\}.
\]
For $h \in [t, 2t]$ and $|x - y| < \kappa h$, we have $U_f^*(y, t) \le \widetilde{U}_f(x, h)$, and for $|x - y| < \kappa h$ we have $\widetilde{U}_f(y, h) \le \widehat{U}_f(x, h)$. Averaging $U_f^*(y, t)^p$ over $h \in [t, 2t]$ and $|x - y| < \kappa h$, applying Fubini's theorem, and using $\mu(\{t \le h, \, |y - x| < \kappa h\}) \le A h$ gives
\begin{align*}
\int_{\{t < 1/8\}} U_f^*(y, t)^p \, d\mu(z)
&\lesssim \int_{0}^{1/4} \int_{\T} \widetilde{U}_f(x, h)^p \, \frac{\mu\bigl(\{t \le h, \, |y - x| < \kappa h\}\bigr)}{h} \, \frac{dx \, dh}{h} \\
&\lesssim A \|\widetilde{U}_f\|_{p, 1, 0}^p.
\end{align*}
For the second term, since $t / h \le 1$, applying \eqref{eq:tonelli-avg} of Lemma~\ref{lem:radial}  and $\mu(\{t \le h, \, |y - x| < \kappa h\}) \le A h$ yields
\begin{align*}
\int_{\{t < 1/8\}} \int_{t}^{1} \frac{t}{h} \widetilde{U}_f(y, h)^p \, \frac{dh}{h} \, d\mu(z)
&\lesssim \int_{0}^{1} \int_{\T} \widehat{U}_f(x, h)^p \, \frac{\mu\bigl(\{t \le h, \, |y - x| < \kappa h\}\bigr)}{h} \, \frac{dx \, dh}{h} \\
&\lesssim A \|\widehat{U}_f\|_{p, 1, 0}^p.
\end{align*}
As in \eqref{eq:Ustar}, both $\|\widetilde{U}_f\|_{p, 1, 0}^p$ and $\|\widehat{U}_f\|_{p, 1, 0}^p$ are $O(\|f\|_{\Dp_{p - 1}}^p)$, and $\mu(\D) \le A$. Combining the bounds on $\{t \ge 1/8\}$ and $\{0 < t < 1/8\}$ gives
\[
\int_{\D} |f(z) - f(0) - c_0 T_- v(z)|^p \, d\mu(z)
\lesssim A \|f\|_{\Dp_{p - 1}}^p + A \|\widetilde{U}_f\|_{p, 1, 0}^p + A \|\widehat{U}_f\|_{p, 1, 0}^p
\lesssim A \|f\|_{\Dp_{p - 1}}^p,
\]
which proves \eqref{eq:rec-L1}.

\end{proof}

Observe that the proof of Lemma~\ref{lem:Tminus} depends only on the scaling of the box width $\kappa h$ and also applies when $s=0$ to the boxes of width $h$ and logarithmic depth $h$,
\[
Q_{(x, h)} = \{ e^{-t} e^{2\pi i y} : y\in [x-h/2,x+h/2), \, 0 < t \le h \} \qquad (0 < h \le 1/2),
\]
split into right and left halves $Q_{(x, h)}^+ = \{e^{-t} e^{2\pi i y} \in Q_{(x, h)} : y - x \in [0, h/2)\}$ and $Q_{(x, h)}^- = \{e^{-t} e^{2\pi i y} \in Q_{(x, h)} : y - x \in [-h/2, 0)\}$, with the corresponding signed operator
\[
T_-^{(1)} v(z) = \int_{0}^{1/2} \int_{\T} v(x, h) \bigl(\one_{Q_{(x, h)}^+}(z) - \one_{Q_{(x, h)}^-}(z)\bigr) \frac{dx \, dh}{h^2}.
\]
In this case take $\kappa=1$ in $\psi_h$ and in the formula for $c_0$. For the first two estimates extend $v$ by zero above $1/2$. For \eqref{eq:rec-L1} the omitted part $1/2<h\le1$ is bounded by $C\|f\|_{\Dp_{p-1}}$ by the interior derivative estimate. In the average in that proof, we can keep $|x - y| < h/16$ for any width of the kernel.
We next prove the square function estimate on $d = 1$ for $p > 2$.

\begin{lemma}\label{lem:square}
Let $p > 2$, $0 < s < 1$, $d = 1$, and $\alpha = 1 + (1 - s)/p$. Suppose there is a constant $N > 0$ such that $\|f\|_{T^\infty_{p,s}(\mu)} \le N \|f\|_{F(p, p\alpha - 2, s)}$ for all $f \in F(p, p\alpha - 2, s)$. Then for every narrow box $B = S_{(x_B, h_B)}$ and every measurable $v$ on $\T \times (0, 1]$,
\begin{equation}\label{eq:square-est}
\int_{B} \left( \int_{z \in S_{(x, h)}} |v(x, h)|^2 \, \frac{dx \, dh}{h^2} \right)^{p/2} d\mu(z)
\lesssim N^p h_B^s \|v\|_{p, 1, s}^p.
\end{equation}
\end{lemma}

\begin{proof}
Consider $v_n(x, h) = \min(|v(x, h)|, n)\,\one_{\{h \ge 1/n\}}$. By monotone convergence, it is enough to prove the estimate when $v$ is bounded and supported on $\T \times [\eta, 1]$ for some $0<\eta\le1/2$. Pick an integer $K \ge 1$ such that $\eta_0 = 2^{-K}$ satisfies $\eta/2 < \eta_0 \le \eta$, and set $v = 0$ on $\T \times [\eta_0, \eta)$. Up to a set of measure zero, $\T \times [\eta_0, 1]$ splits into the $K$ sets
\[
\T \times [2^{-j - 1}, 2^{-j}], \qquad j = 0, 1, \dots, K - 1,
\]
each having radial width $2^{-j} - 2^{-j - 1} = 2^{-j - 1}$.

In the $j$-th band, we subdivide $[2^{-j - 1}, 2^{-j}]$ into $4096$ equal radial intervals and divide $\T$ into $4096 \cdot 2^{j + 1}$ equal arcs. This produces finitely many half-open sets $C$, each of radial height and angular width
\[
\Delta h = \Delta x = \frac{2^{-j - 1}}{4096}.
\]
For every point $(x, h) \in C$ in the $j$-th band, we have $2^{-j - 1} \le h \le 2^{-j}$. In particular,
\[
\Delta x = \Delta h = \frac{2^{-j - 1}}{4096} \le \frac{h}{4096} < \frac{h}{1000},
\]
and the hyperbolic measure of $C$ satisfies
\[
\frac{1}{4 \cdot 4096^2}
= \frac{\Delta x \, \Delta h}{(2^{-j})^2}
\le \int_{C} \frac{dx \, dh}{h^2}
\le \frac{\Delta x \, \Delta h}{(2^{-j - 1})^2}
= \frac{1}{4096^2}.
\]

On each set $C$, define
\[
w_C = \left( \int_{C} |v(x, h)|^2 \, \frac{dx \, dh}{h^2} \right)^{1/2},
\]
and set $w(x,h)=w_C$ on $C$ and $w=0$ for $h<\eta_0$. Since $p > 2$ and $\int_{C} dx \, dh / h^2 \asymp 1$, H\"older's inequality gives
\[
w_C^p
\le \left( \int_{C} |v(x, h)|^p \, \frac{dx \, dh}{h^2} \right) \left( \int_{C} \frac{dx \, dh}{h^2} \right)^{(p - 2)/2}
\lesssim \int_{C} |v(x, h)|^p \, \frac{dx \, dh}{h^2}.
\]
Let $h_C$ be the midpoint of the depth interval of $C$. Since $h\asymp h_C$ on $C$, we have
\[
\int_{C} w(x, h)^p \, \frac{dx \, dh}{h}
\asymp h_C w_C^p
\lesssim \int_{C} |v(x, h)|^p \, \frac{dx \, dh}{h}.
\]
For any arc $J \subset \T$, every set $C$ meeting $J \times (0, |J|]$ lies inside $2 J \times (0, \min(2|J|, 1)]$. Summing the preceding bound over all such sets gives
\[
\|w\|_{p, 1, s} \lesssim \|v\|_{p, 1, s}.
\]

Assign distinct positive integers $n_C$ to all the sets $C$, set $n(x,h)=n_C$ on $C$ and $n=0$ elsewhere, and define for each $\theta \in \T$ the analytic function
\[
F_\theta(z) = \int_{0}^{1} \int_{\T} e^{2\pi i n(x, h) \theta} w(x, h) \frac{h^2}{(1 - e^{-h} e^{-2\pi i x} z)^2} \, \frac{dx \, dh}{h^2}.
\]
Differentiating under the integral sign gives
\[
F_\theta'(z) = \int_{0}^{1} \int_{\T} \frac{2 e^{-h} e^{-2\pi i x} e^{2\pi i n(x, h) \theta} w(x, h)}{(1 - e^{-h} e^{-2\pi i x} z)^3} \, dx \, dh.
\]
Take $z = e^{-t} e^{2\pi i y}$ with $0 < t \le 1$. By \eqref{eq:dist-equiv},
\[
|1 - e^{-h} e^{-2\pi i x} z| \asymp t + h + |x - y|.
\]
Hence
\[
t |F_\theta'(e^{-t} e^{2\pi i y})|
\lesssim \int_{0}^{1} \int_{\T} \frac{t h}{(t + h + |x - y|)^3} w(x, h) \, dx \, \frac{dh}{h}.
\]
Note that
\[
\int_{\T} \frac{t h}{(t + h + |u|)^3} \, du
\le 2 \int_{0}^{\infty} \frac{t h}{(t + h + u)^3} \, du
= \frac{t h}{(t + h)^2},
\]
and
\[
\int_{0}^{\infty} \frac{u}{(1 + u)^2} \, \frac{du}{u} = 1.
\]
By Minkowski's and Young's inequalities, $\|t |F_\theta'|\|_{p, 1, 0} \lesssim \|w\|_{p, 1, 0}$. For any arc $I \subset \T$ of length $H$, split
$w=w_1+w_2$ with $w_1=w\one_{4I\times(0,\min(4H,1)]}$.
The global bound applies to $w_1$. If $4H \ge 1$, then $w_2 = 0$. Otherwise, for $(y, t) \in I \times (0, H]$ and $(x, h) \in \operatorname{supp}(w_2)$, we have $h + |x - y| \ge H$. For $0 < R \le 1$, covering $\{x : |x - y| \le R\}$ by at most two arcs of length $R$ and using H\"older's inequality with respect to $dx \, dh / h$, we get
\begin{align*}
\int_{\{|x - y| \le R, \, 0 < h \le R\}} |w(x, h)| \, dx \, dh
&\le \left(\int_{\{|x - y| \le R, \, 0 < h \le R\}} |w(x, h)|^p \, \frac{dx \, dh}{h}\right)^{1/p}
     \left(\int_{\{|x - y| \le R\}} \int_{0}^{R} h^{p'} \, \frac{dh \, dx}{h}\right)^{1/p'} \\
&\lesssim R^{s/p} \|w\|_{p, 1, s} \cdot R^{1 + 1/p'}
 = R^{2 - (1 - s)/p} \|w\|_{p, 1, s}.
\end{align*}
Decomposing the support of $w_2$ into the shells
$2^jH\le h+|x-y|<2^{j+1}H$ and using this bound with
$R=\min(2^{j+1}H,1)$ yields
\begin{align*}
t |F_{\theta, 2}'(e^{-t} e^{2\pi i y})|
&\lesssim \sum_{j = 0}^{\infty} \frac{t}{(2^j H)^3} (2^{j + 1} H)^{2 - (1 - s)/p} \|w\|_{p, 1, s}
\lesssim t H^{-1 - (1 - s)/p} \|w\|_{p, 1, s}, \\
\int_{0}^{H} \int_{I} \bigl(t |F_\theta'(e^{-t} e^{2\pi i y})|\bigr)^p \, \frac{dy \, dt}{t}
&\lesssim \|w_1\|_{p, 1, 0}^p + H^{-p - (1 - s)} \|w\|_{p, 1, s}^p \cdot H \int_{0}^{H} t^{p - 1} \, dt
\lesssim H^s \|w\|_{p, 1, s}^p.
\end{align*}
Moreover, $|F_\theta(0)| \le \int_{0}^{1} \int_{\T} w(x, h) \, dx \, dh \lesssim \|w\|_{p, 1, s}$, so \eqref{eq:Fs-equiv} gives
\[
\|F_\theta\|_{F(p, p\alpha - 2, s)} \lesssim \|w\|_{p, 1, s} \lesssim \|v\|_{p, 1, s}
\]
uniformly in $\theta \in \T$.

Fix $z = e^{-t} e^{2\pi i y}$ with $0 < t \le 1$, and suppose $z \in S_{(x, h)}$ for some $(x, h) \in C$. Then $|y - x| \le h/32$ and $0 < t \le h$. For every $(x', h') \in C$, we have $|x' - x| \le h/1000$ and $|h' - h| \le h/1000$, which implies $h \le (1 + 1/500) h'$,
\[
|y - x'| \le |y - x| + |x - x'| \le \left(\frac{1}{32} + \frac{1}{500}\right) h',
\qquad
0 < t \le \left(1 + \frac{1}{500}\right) h'.
\]
Write $1 - e^{-(t + h')} e^{2\pi i (y - x')} = a + i b$. Since $1 - e^{-u} \ge (1 - e^{-1}) u$ on $[0, 1]$, we have $a \ge 1 - e^{-h'} > 0.63 h'$, while $|b| \le 2\pi |y - x'| < 0.21 h' < a/2$ and $a \lesssim h'$. Therefore,
\[
\RePart \frac{(h')^2}{(1 - e^{-h'} e^{-2\pi i x'} z)^2}
= \frac{(h')^2 (a^2 - b^2)}{(a^2 + b^2)^2}
\ge \frac{3 (h')^2 a^2}{4 (a^2 + b^2)^2}
\gtrsim 1
\]
uniformly on $C$. Since $\int_{C} dx' \, dh' / (h')^2 \asymp 1$, integrating over $C$ gives
\[
\left| \int_{C} \frac{(h')^2}{(1 - e^{-h'} e^{-2\pi i x'} z)^2} \, \frac{dx' \, dh'}{(h')^2} \right|
\ge \int_{C} \RePart \frac{(h')^2}{(1 - e^{-h'} e^{-2\pi i x'} z)^2} \, \frac{dx' \, dh'}{(h')^2}
\gtrsim 1.
\]

By orthogonality of $\{e^{2\pi i n_C \theta}\}$ in $L^2(\T)$, Parseval's identity gives
\begin{align*}
\int_{\T} |F_\theta(z)|^2 \, d\theta
&= \sum_{C} w_C^2 \left| \int_{C} \frac{(h')^2}{(1 - e^{-h'} e^{-2\pi i x'} z)^2} \, \frac{dx' \, dh'}{(h')^2} \right|^2 \\
&\gtrsim \sum_{C : \exists (x, h) \in C, \, z \in S_{(x, h)}} w_C^2
\ge \int_{z \in S_{(x, h)}} |v(x, h)|^2 \, \frac{dx \, dh}{h^2}.
\end{align*}
Since $p/2 > 1$, Jensen's inequality on $(\T, d\theta)$ yields
\[
\left( \int_{z \in S_{(x, h)}} |v(x, h)|^2 \, \frac{dx \, dh}{h^2} \right)^{p/2}
\lesssim \left( \int_{\T} |F_\theta(z)|^2 \, d\theta \right)^{p/2}
\le \int_{\T} |F_\theta(z)|^p \, d\theta.
\]
Let $J_B \subset \T$ be the half-open arc with center $x_B$ and length $|J_B| = h_B$. If $z = e^{-t} e^{2\pi i y} \in B = S_{(x_B, h_B)}$, then
\[
|y - x_B| \le \frac{\kappa h_B}{2} < \frac{h_B}{2}, \qquad
1 - |z| = 1 - e^{-t} \le t \le h_B = |J_B|.
\]
Thus $B \subset Q(J_B)$. For each $\theta \in \T$, the inequality $\|F_\theta\|_{T^\infty_{p, s}(\mu)} \le N \|F_\theta\|_{F(p, p\alpha - 2, s)}$ gives
\begin{align*}
\int_{B} |F_\theta(z)|^p \, d\mu(z)
&\le \int_{Q(J_B)} |F_\theta(z)|^p \, d\mu(z) \\
&\le |J_B|^s \|F_\theta\|_{T^\infty_{p, s}(\mu)}^p
\le N^p h_B^s \|F_\theta\|_{F(p, p\alpha - 2, s)}^p.
\end{align*}
Integrate the earlier pointwise bound over $z \in B$, use Fubini's theorem, and use $\|F_\theta\|_{F(p, p\alpha - 2, s)} \lesssim \|v\|_{p, 1, s}$ with $\int_{\T} d\theta = 1$. We get
\begin{align*}
\int_{B} \left( \int_{z \in S_{(x, h)}} |v(x, h)|^2 \, \frac{dx \, dh}{h^2} \right)^{p/2} d\mu(z)
&\lesssim \int_{B} \int_{\T} |F_\theta(z)|^p \, d\theta \, d\mu(z) \\
&= \int_{\T} \int_{B} |F_\theta(z)|^p \, d\mu(z) \, d\theta \\
&\le N^p h_B^s \int_{\T} \|F_\theta\|_{F(p, p\alpha - 2, s)}^p \, d\theta \\
&\lesssim N^p h_B^s \|v\|_{p, 1, s}^p.
\end{align*}
This gives \eqref{eq:square-est}.

\end{proof}

The final lemma of this section converts a local tent estimate with factor $h_B^s$ into a narrow-box supremum normalized by $\mu(B)$, using the strict inequality $d > s$.

\begin{lemma}\label{lem:local-to-box}
Let $0 \le s < d \le 1$, $r > 1$, and $k = r / (r - 1)$. Let $\mu$ be a finite positive Borel measure on $\D$ and $v$ a measurable function on $\T\times(0,1]$. Assume that $\mu(S_{(x, h)}) \le h^d$ for all $(x, h) \in \T \times (0, 1]$ and $|v(x, h)| \le \mu(S_{(x, h)})$. Suppose there exists $C_0 > 0$ such that for every narrow box $B = S_{(x_B, h_B)}$ and every bounded nonnegative measurable function $w$ supported on $\{(x, h) : S_{(x, h)} \subset B, \, h \ge \eta_w\}$ for some $\eta_w > 0$,
\begin{equation}\label{eq:local-hyp}
\int_{S_{(x, h)} \subset B} w(x, h) |v(x, h)| \, \frac{dx \, dh}{h^2}
\le C_0 h_B^{s/k} \mu(B)^{1/r} \|w\|_{k, d, s}.
\end{equation}
Then
\[
\sup_{\mu(B) > 0} \frac{1}{\mu(B)} \int_{S_{(x, h)} \subset B} \left(\frac{|v(x, h)|}{h^d}\right)^r h^{d - 2} \, dx \, dh \lesssim 1 + C_0^r.
\]
\end{lemma}

\begin{proof}
Fix  $\eta \in (0, 1/4)$ and put
\[
e(x, h) = \one_{\{h \ge \eta\}} |v(x, h)|^r h^{-d(r - 1)}, \qquad
E(B) = \int_{S_{(x, h)} \subset B} e(x, h) \, \frac{dx \, dh}{h^2}, \qquad
G = \sup_{\mu(B) > 0} \frac{E(B)}{\mu(B)}.
\]
We take an empty supremum to be zero. If all narrow boxes have zero mass, the result is immediate. If $h_B<\eta$, then $E(B)=0$. For the following estimate suppose $h_B\ge\eta$.
Note that for $h \ge \eta$,
\[
\left(\frac{|v(x, h)|}{h^d}\right)^r h^{d - 2}
= |v(x, h)|^r h^{-d r + d - 2}
= e(x, h) h^{-2}.
\]
Since $|v(x, h)| \le \mu(S_{(x, h)}) \le h^d$, we have
\[
e(x, h)
= \one_{\{h \ge \eta\}} |v(x, h)| \left(\frac{|v(x, h)|}{h^d}\right)^{r - 1}
\le \one_{\{h \ge \eta\}} \mu(S_{(x, h)}).
\]
For any fixed $h \in (0, h_B]$, Fubini's theorem gives
\[
\int_{\{x : S_{(x, h)} \subset B\}} \mu(S_{(x, h)}) \, dx
= \int_{B} \left(\int_{\{x : S_{(x, h)} \subset B, \, z \in S_{(x, h)}\}} dx\right) d\mu(z)
\le \kappa h \mu(B),
\]
because for each $z \in B$, the arc $\{x \in \T : z \in S_{(x, h)}\}$ has length at most $\kappa h$. Since $h_B \le 1$, integrating over $h \in [\eta, h_B]$ gives
\[
E(B)
\le \int_{\eta}^{h_B} \kappa h \mu(B) \, \frac{dh}{h^2}
= \kappa \mu(B) \log\!\left(\frac{h_B}{\eta}\right)
\le \kappa \log\!\left(\frac{1}{\eta}\right) \mu(B).
\]
Thus $G \le \kappa \log(1/\eta) < \infty$. Now we look for a bound on $G$ that does not depend on $\eta$.

Let $B$ be a narrow box and write $H = h_B$, $\rho_B = \mu(B) / H^d$, and $D_B = \mu(B) / H^s = \rho_B H^{d - s}$. Take a number $b_0$ such that $0 < b_0 < \min(r - 1, 1)$ and $d b_0 < 1$. Put
\[
P(B) = \int_{B} \left( \sup_{\substack{K \subset B \\ z \in K}} \frac{\mu(K)}{h_K^s H^{d - s}} \right)^{b_0} d\mu(z),
\]
where the supremum is over narrow subboxes $K \subset B$ with $z \in K$. Choosing $K = B$ gives $\rho_B$. On the other hand, $\mu(K) \le h_K^d$, $h_K \le H$, and $d > s$ imply
\[
\frac{\mu(K)}{h_K^s H^{d - s}} \le \left(\frac{h_K}{H}\right)^{d - s} \le 1,
\qquad
\rho_B^{b_0} \mu(B) \le P(B) \le \mu(B).
\]
If we approximate any $K \subset B$ from the outside by a countable family $\mathcal{K}_B$ of subboxes $K_n \subset B$ with dense endpoints and $h_{K_n} \to h_K$, we get $\liminf_{n \to \infty} \mu(K_n)/h_{K_n}^s \ge \mu(K)/h_K^s$. So we can take the supremum in $P(B)$ over $\mathcal{K}_B$, and the integrand is Borel measurable. By the same reason, the sets $W_{\mathrm{high}}$ and $\Gamma_{\mathrm{high}}$ below are Borel.

Next we show that there is a constant $C_1 \ge 1$ such that we can cut the base of $B$ in its middle third to get two disjoint narrow subboxes $B_1, B_2 \subset B$ with $h_{B_1}, h_{B_2} \in [H/3, 2H/3]$ and $\theta = (2/3)^{(d - s) b_0} < 1$ satisfying
\begin{align}
E(B) &\le E(B_1) + E(B_2) + C_1 \rho_B^{b_0} \mu(B), \label{eq:cut-E} \\
P(B) &\le \theta \bigl(P(B_1) + P(B_2)\bigr) + C_1 \rho_B^{b_0} \mu(B). \label{eq:cut-P}
\end{align}
We may assume $\mu(B) > 0$. Choose a random cut point uniformly in the middle third of the base of $B$. The two smaller bases satisfy
\[
h_{B_1} + h_{B_2} = H, \qquad h_{B_1}, h_{B_2} \in [H/3, 2H/3].
\]
A subbox $S_{(x, h)} \subset B$ is not contained in $B_1$ or $B_2$ only when the cut point falls in its base $I_{(x, h)}$. Since $|I_{(x, h)}| = \kappa h$, the chance of this is at most $(\kappa h)/(\kappa H/3) = 3h/H$. Because $0 < b_0 < r - 1$ and $|v(x, h)| \le \mu(S_{(x, h)}) \le \min(h^d, \mu(B))$, we get
\[
e(x, h)
\le |v(x, h)| \left(\frac{|v(x, h)|}{h^d}\right)^{b_0} \left(\frac{|v(x, h)|}{h^d}\right)^{r - 1 - b_0}
\le \mu(S_{(x, h)}) \left(\frac{\mu(B)}{h^d}\right)^{b_0}
= \mu(S_{(x, h)}) \rho_B^{b_0} \left(\frac{H}{h}\right)^{d b_0}.
\]
Writing $X(\xi) = E(B) - E(B_1) - E(B_2) \ge 0$ and using $\int_{\{x : S_{(x, h)} \subset B\}} \mu(S_{(x, h)}) \, dx \le \kappa h \mu(B)$ with $d b_0 < 1$, we obtain
\begin{align*}
\mathbb{E}[X(\xi)]
&\le \int_{0}^{H} \frac{3 h}{H} \rho_B^{b_0} \left(\frac{H}{h}\right)^{d b_0} \left(\int_{\{x : S_{(x, h)} \subset B\}} \mu(S_{(x, h)}) \, dx\right) \frac{dh}{h^2} \\
&\le 3 \kappa \rho_B^{b_0} \mu(B) \int_{0}^{H} \left(\frac{h}{H}\right)^{1 - d b_0} \frac{dh}{h}
= \frac{3 \kappa}{1 - d b_0} \rho_B^{b_0} \mu(B).
\end{align*}

To estimate $P(B)$, rescale the base of $B$ to $[0,1)$, and let $y_0=y_0(z)$ and $\xi\in[1/3,2/3]$ be the rescaled angle of $z$ and the cut point. A subbox $K\subset B$ not contained in $B_1$ or $B_2$ has its base crossing $\xi$. If $z\in K$, then $h_K\ge|\xi-y_0|H$, and since $\mu(K)\le\mu(B)$,
\[
\left(\frac{\mu(K)}{h_K^s H^{d - s}}\right)^{b_0}
\le \left(\frac{\mu(B)}{|\xi - y_0|^s H^d}\right)^{b_0}
= \rho_B^{b_0} |\xi - y_0|^{-s b_0}.
\]
We bound the contribution of the lost boxes by
\[
L(\xi)=\rho_B^{b_0}\int_B|\xi-y_0(z)|^{-s b_0}\,d\mu(z),
\]
with value $1$ if $s=0$ and $+\infty$ at $\xi=y_0(z)$ if $s>0$. Since $sb_0<db_0<1$, averaging over $\xi$ gives
\[
3 \int_{1/3}^{2/3} \rho_B^{b_0} |\xi - y_0|^{-s b_0} \, d\xi
\le 6 \rho_B^{b_0} \int_{0}^{1} u^{-s b_0} \, du
= \frac{6}{1 - s b_0} \rho_B^{b_0},
\]
and integrating over $z \in B$ yields $\mathbb{E}[L(\xi)] \le \frac{6}{1 - s b_0} \rho_B^{b_0} \mu(B)$. On the other hand, for any retained box $K \subset B_i$ ($i = 1, 2$), since $h_{B_i} \le 2 H / 3$, we have
\[
\left(\frac{\mu(K)}{h_K^s H^{d - s}}\right)^{b_0}
= \left(\frac{h_{B_i}}{H}\right)^{(d - s) b_0} \left(\frac{\mu(K)}{h_K^s h_{B_i}^{d - s}}\right)^{b_0}
\le \theta \left(\frac{\mu(K)}{h_K^s h_{B_i}^{d - s}}\right)^{b_0}.
\]
For each $z \in B$, split the supremum into lost boxes and retained boxes. Because $\max(a, b)^{b_0} \le a^{b_0} + b^{b_0}$, we get
\[
P(B) \le \theta \bigl(P(B_1) + P(B_2)\bigr) + L(\xi).
\]
Here $X(\xi) \ge 0$ and $L(\xi) \ge 0$. Pick $\xi \in [1/3, 2/3]$ with
\[
X(\xi) + L(\xi) \le 2 \mathbb{E}[X + L] \le C_1 \rho_B^{b_0} \mu(B)
\]
for a fixed constant $C_1 \ge 1$. Then both $X(\xi)$ and $L(\xi)$ are at most $C_1 \rho_B^{b_0} \mu(B)$, so \eqref{eq:cut-E} and \eqref{eq:cut-P} hold.

Now fix $L_0 > 1$. Assume $\mu(B) > 0$ and
\begin{equation}\label{eq:small-P}
P(B) \le L_0 \rho_B^{b_0} \mu(B).
\end{equation}
Take $M > 1$. Call a narrow subbox $K \subset B$ high if $\mu(K) / h_K^s > M D_B$, and low if $\mu(K) / h_K^s \le M D_B$. Notice $B$ is low because $\mu(B) / H^s = D_B < M D_B$. Denote by $W_{\mathrm{high}}$ the union of all high subboxes of $B$. For every $z \in W_{\mathrm{high}}$, there is a high subbox $K \subset B$ containing $z$, so
\[
\frac{\mu(K)}{h_K^s H^{d - s}} > \frac{M D_B}{H^{d - s}} = M \rho_B.
\]
By Chebyshev's inequality and \eqref{eq:small-P},
\[
\mu(W_{\mathrm{high}})
\le \frac{1}{(M \rho_B)^{b_0}} \int_{W_{\mathrm{high}}} \left( \sup_{\substack{K \subset B \\ z \in K}} \frac{\mu(K)}{h_K^s H^{d - s}} \right)^{b_0} d\mu(z)
\le \frac{P(B)}{(M \rho_B)^{b_0}}
\le L_0 M^{-b_0} \mu(B).
\]

Set
\[
\Gamma_{\mathrm{high}} = \bigl\{(x, h) : S_{(x, h)} \subset B, \, h \ge \eta, \text{ and } S_{(x, h)} \subset K \text{ for some high } K \subset B\bigr\}.
\]
For each high subbox $K \subset B$ with $h_K \ge \eta$, put
\[
s(K) = \sup\bigl\{h_{K'} : K \subset K' \subset B,\ K' \text{ is high}\bigr\} \in [\eta, H],
\]
and choose a high subbox $\widetilde{K} \subset B$ with $K \subset \widetilde{K}$ and $h_{\widetilde{K}} > s(K)/2$. Let $\mathcal{F}$ be the family of all such boxes $\widetilde{K}$, and write $I_K$ for the base arc of a narrow box $K$.

We start with $\mathcal{F}_1 = \mathcal{F}$. As long as $\mathcal{F}_j$ is not empty, write $s_j = \sup\{h_K : K \in \mathcal{F}_j\}$, choose a box $K_j \in \mathcal{F}_j$ with $h_{K_j} > s_j / 2$, and let
\[
\mathcal{A}_j = \{K \in \mathcal{F}_j : I_K \cap I_{K_j} \neq \emptyset\}, \qquad
\mathcal{F}_{j+1} = \mathcal{F}_j \setminus \mathcal{A}_j.
\]
The arcs $I_{K_j} \subset I_B$ do not meet each other, and each has length at least $\kappa \eta$ inside $I_B$ of length $\kappa H$. So we only pick finitely many boxes $K_j$. For every $\widetilde{K} \in \mathcal{A}_j$, we have $h_{\widetilde{K}} \le s_j < 2 h_{K_j}$ and $I_{\widetilde{K}} \cap I_{K_j} \neq \emptyset$, so
\[
\operatorname{diam}\!\biggl(\bigcup_{\widetilde{K} \in \mathcal{A}_j} I_{\widetilde{K}}\biggr)
\le \kappa h_{K_j} + 2\kappa(2 h_{K_j})
= 5\kappa h_{K_j}.
\]
Hence there is a narrow subbox $K_j^* \subset B$ with depth $h_{K_j^*} = \min(5 h_{K_j}, H)$ and $I_{K_j^*} \subset I_B$ containing $\bigcup_{\widetilde{K} \in \mathcal{A}_j} I_{\widetilde{K}}$. Since $h_{\widetilde{K}} < 2 h_{K_j} < 5 h_{K_j}$ and $h_{\widetilde{K}} \le H$, we get $\widetilde{K} \subset K_j^*$ for all $\widetilde{K} \in \mathcal{A}_j$.

We verify that $K_j^*$ is low. If $K_j^* = B$, then $K_j^*$ is low. Otherwise $h_{K_j^*} = 5 h_{K_j}$, and $K_j \in \mathcal{F}$ contains a high box $K$ with
\[
K \subset K_j \subset K_j^* \subset B, \qquad
h_{K_j^*} = 5 h_{K_j} > 2 h_{K_j} > s(K),
\]
so $K_j^*$ is low by the definition of $s(K)$. Because $K_j^*$ is low and $K_j$ is high,
\[
\mu(K_j^*)
\le M D_B h_{K_j^*}^s
\le M D_B (5 h_{K_j})^s
= 5^s M D_B h_{K_j}^s
< 5^s \mu(K_j).
\]
Since the boxes $K_j \subset W_{\mathrm{high}}$ are disjoint , $\sum_j \mu(K_j) \le \mu(W_{\mathrm{high}})$, and thus
\begin{equation}\label{eq:high-bound}
\int_{\Gamma_{\mathrm{high}}} e(x, h) \, \frac{dx \, dh}{h^2}
\le \sum_{j} E(K_j^*)
\le G \sum_{j} \mu(K_j^*)
\le 5^s G \sum_{j} \mu(K_j)
\le 5^s G \mu(W_{\mathrm{high}})
\le 5^s G L_0 M^{-b_0} \mu(B).
\end{equation}

Next put $U = \{(x, h) : S_{(x, h)} \subset B, \, h \ge \eta\} \setminus \Gamma_{\mathrm{high}}$. Fix an arc $J \subset \T$ of length $R \in (0, 1]$ with $U_J := U \cap (J \times (0, R]) \neq \emptyset$. For every $(x, h) \in U_J$, we have $I_{(x, h)} \subset I_B$, $x \in J$, and $|I_{(x, h)}| = \kappa h \le \kappa R$, so
\[
\operatorname{diam}\!\biggl(\bigcup_{(x, h) \in U_J} I_{(x, h)}\biggr) \le \min\bigl((1 + \kappa) R, \, \kappa H\bigr).
\]
Thus all boxes $S_{(x, h)}$ with $(x, h) \in U_J$ lie in a single narrow subbox $K \subset B$ of depth
\[
h_K = \min\!\left(\frac{1 + \kappa}{\kappa} R, \, H\right) \lesssim R.
\]
Since $K$ contains $S_{(x_0, h_0)}$ for some $(x_0, h_0) \in U_J \subset U$, the box $K$ is low, and hence
\[
\int_{U \cap (J \times (0, R])} e(x, h) \, \frac{dx \, dh}{h^2}
\le E(K)
\le G \mu(K)
\le G M D_B h_K^s
\lesssim G M D_B R^s.
\]
Define $w(x, h) = \one_{U}(x, h) (|v(x, h)| / h^d)^{r - 1}$. Since $|v(x, h)| \le h^d$, we have $0 \le w \le 1$, and $w$ is supported on $\{(x, h) : S_{(x, h)} \subset B, \, h \ge \eta\}$. Because $k (r - 1) = r$, we have
\[
w(x, h) |v(x, h)| = \one_{U}(x, h) e(x, h), \quad
w(x, h)^k h^{d - 2} = \one_{U}(x, h) e(x, h) h^{-2}.
\]
The previous display therefore gives $\|w\|_{k, d, s} \lesssim (G M D_B)^{1/k}$. Since $D_B = \mu(B) / h_B^s$ and $1/k + 1/r = 1$, we have
\[
h_B^{s/k} D_B^{1/k} \mu(B)^{1/r}
= h_B^{s/k} \left(\frac{\mu(B)}{h_B^s}\right)^{1/k} \mu(B)^{1/r}
= \mu(B).
\]
Applying \eqref{eq:local-hyp} to $w$ yields
\[
\int_{U} e(x, h) \, \frac{dx \, dh}{h^2}
= \int_{S_{(x, h)} \subset B} w(x, h) |v(x, h)| \, \frac{dx \, dh}{h^2}
\le C_0 h_B^{s/k} \mu(B)^{1/r} \|w\|_{k, d, s}
\le C C_0 (M G)^{1/k} \mu(B).
\]
Combining this with \eqref{eq:high-bound} shows that whenever \eqref{eq:small-P} holds,
\begin{equation}\label{eq:E-good}
E(B) \le \bigl(C C_0 (M G)^{1/k} + C G L_0 M^{-b_0}\bigr) \mu(B).
\end{equation}

Finally, set
\[
\Lambda = \frac{2 C_1}{1 - \theta}, \qquad
L_0 = \frac{4 C_1 (1 + \Lambda)}{\Lambda (1 - \theta)} + 2 C_1 > 1.
\]
Whenever a narrow box $B$ fails \eqref{eq:small-P}, we have $C_1 \rho_B^{b_0} \mu(B) < \frac{1}{2} P(B)$. Substituting this into \eqref{eq:cut-P} gives $\theta (P(B_1) + P(B_2)) \ge \frac{1}{2} P(B)$, and since $0 < \theta < 1$,
\[
\Lambda (1 - \theta) \bigl(P(B_1) + P(B_2)\bigr)
\ge \frac{\Lambda (1 - \theta)}{2 \theta} P(B)
> \frac{\Lambda (1 - \theta)}{2} L_0 \rho_B^{b_0} \mu(B)
> C_1 (1 + \Lambda) \rho_B^{b_0} \mu(B).
\]
Adding \eqref{eq:cut-E} to $\Lambda$ times \eqref{eq:cut-P} then yields
\begin{align*}
E(B) + \Lambda P(B)
&\le E(B_1) + E(B_2) + \Lambda \theta \bigl(P(B_1) + P(B_2)\bigr) + C_1 (1 + \Lambda) \rho_B^{b_0} \mu(B) \\
&\le \bigl(E(B_1) + \Lambda P(B_1)\bigr) + \bigl(E(B_2) + \Lambda P(B_2)\bigr).
\end{align*}
Put
\[
G_\Lambda = \sup_{\mu(B) > 0} \frac{E(B) + \Lambda P(B)}{\mu(B)}.
\]
Since $0 \le P(B) \le \mu(B)$, we have $G \le G_\Lambda \le G + \Lambda < \infty$. For any $\varepsilon > 0$, pick a narrow box $B$ with $\mu(B) > 0$ such that
\[
\frac{E(B) + \Lambda P(B)}{\mu(B)} > G_\Lambda - \varepsilon.
\]
Whenever the current box fails \eqref{eq:small-P}, we split it into $B_1$ and $B_2$. If $\mu(B_i) = 0$ for some $i \in \{1, 2\}$, then $|v(x, h)| \le \mu(S_{(x, h)}) \le \mu(B_i) = 0$ for all $S_{(x, h)} \subset B_i$, so $E(B_i) = P(B_i) = 0$. Since \eqref{eq:cut-P} and the failure of \eqref{eq:small-P} give $\theta(P(B_1)+P(B_2))>P(B)/2>0$, at least one child has $\mu(B_i) > 0$. Because $B_1$ and $B_2$ are disjoint in $B$, we have $\mu(B_1) + \mu(B_2) \le \mu(B)$, and hence
\[
\frac{E(B) + \Lambda P(B)}{\mu(B)}
\le \frac{\sum_{\mu(B_i) > 0} \bigl(E(B_i) + \Lambda P(B_i)\bigr)}{\sum_{\mu(B_i) > 0} \mu(B_i)}
\le \max_{\mu(B_i) > 0} \frac{E(B_i) + \Lambda P(B_i)}{\mu(B_i)}.
\]
Now we pass from $B$ to the subbox $B_i$ with $\mu(B_i) > 0$ that gives this maximum. The quotient cannot drop. Also $h_{B_i} \le 2 h_B / 3$, and $E(B_i) = 0$ once $h_{B_i} < \eta$, so we must stop after finitely many times. When we stop, either $h < \eta$, in which case $E = 0$ and $(E + \Lambda P)/\mu \le \Lambda$, or \eqref{eq:small-P} holds, so \eqref{eq:E-good} holds together with $P \le \mu$. Let $\varepsilon \to 0$ and use $G \le G_\Lambda$. This gives
\[
G \le \Lambda + C C_0 (M G)^{1/k} + C G L_0 M^{-b_0}.
\]
Choose $M > 1$ large enough so that $C L_0 M^{-b_0} \le 1/4$. Since $1/r + 1/k = 1$, Young's inequality gives a constant $C' > 0$ such that $C C_0 (M G)^{1/k} \le \frac{1}{4} G + C' C_0^r$. Therefore
\[
G \le \Lambda + \frac{1}{2} G + C' C_0^r.
\]
Since $G < \infty$, we can subtract $\frac{1}{2} G$ and get $G \le 2 \Lambda + 2 C' C_0^r \lesssim 1 + C_0^r$, which does not depend on $\eta$. Letting $\eta \to 0$ and using monotone convergence finishes the proof.
\end{proof}

\section{Estimates for the Poisson Potential and the Critical Case}

In this section we prove the comparison estimates between narrow-box conditions and $\mathcal{P}\mu$, a covering lemma for arbitrary measures, and the estimates needed on the critical line $d = 1$ for $p > 2$.

For a finite positive Borel measure $\mu$ on $\D$ and $z\in\D$, write
\[
m_2(z) = (1 - |z|^2) (\mathcal{P}\mu)(z)
= \int_{\D} \left(\frac{1 - |z|^2}{|1 - \bar{z} w|}\right)^2 d\mu(w).
\]
In the next two lemmas and their applications, put
\[
 \widehat S_{(x,h)}=
 \begin{cases}
 S_{(x,h)},&0<h\le1/4,\\
 \D,&h>1/4.
 \end{cases}
\]
For $z=e^{-t}e^{2\pi i x}$ set $S_z=\widehat S_{(x,t)}$ and set $S_0=\D$. This convention leaves $S_{(x,h)}$ unchanged for all $0<h\le1$. Note that $1-|z|^2\asymp t$ for $0<t\le1/4$.

\begin{lemma}\label{lem:m2-compare}
Let $r > 1$ and $0 \le \beta \le r - 1$. Choose $L$ with $2 < L < 2r - \beta$ and put $\varepsilon = 2 - (L + \beta) / r > 0$. Then uniformly for all $a \in \D$ and $0 < u \le 1$,
\begin{equation}\label{eq:m2-comp}
\begin{split}
&\left( \int_{\{1 - |z| \le u\}} \frac{m_2(z)^r}{|1 - \bar{a} z|^2} \frac{dA(z)}{(1 - |z|^2)^{2 + \beta}} \right)^{1/r} \\
 \lesssim& \int_{1}^{\infty} v^{-\varepsilon} \left( \int_{\{1 - |z| \le \min(8 v u, 1)\}} \frac{\mu(S_z)^r}{|1 - \bar{a} z|^2} \frac{dA(z)}{(1 - |z|^2)^{2 + \beta}} \right)^{1/r} \frac{dv}{v}.
\end{split}
\end{equation}
\end{lemma}

\begin{proof}
Since $r > 1$ and $0 \le \beta \le r - 1$, we have $2r - \beta \ge r + 1 > 2$, so we may choose $L \in (2, 2r - \beta)$, which gives $\varepsilon = 2 - (L + \beta) / r > 0$.

Fix $z = e^{-t} e^{2\pi i x}$ with $0 < t \le 1/4$ and $w = e^{-\tau} e^{2\pi i y} \in \D\setminus\{0\}$. By \eqref{eq:dist-equiv}, there is a constant $C_0 \ge 1$ such that whenever $v \ge \max(1, C_0 |1 - \bar{z} w| / t)$, either $v t > 1/4$ or $\tau \le v t$ and $|x - y| < \kappa v t / 2$. In both cases, $w \in \widehat S_{(x, v t)}$. For $w=0$ the first alternative holds. Since $1 - |z|^2 \asymp t$ and $|1 - \bar{z} w| \gtrsim t$, we have
\[
\left(\frac{1 - |z|^2}{|1 - \bar{z} w|}\right)^2
\asymp \left(\max\!\left(1, \, \frac{C_0 |1 - \bar{z} w|}{t}\right)\right)^{-2}
= 2 \int_{\max(1, \, C_0 |1 - \bar{z} w| / t)}^{\infty} v^{-2} \, \frac{dv}{v}
\le 2 \int_{1}^{\infty} v^{-2} \one_{\widehat S_{(x, v t)}}(w) \, \frac{dv}{v}.
\]
Integrating both sides against $d\mu(w)$ and applying Fubini's theorem gives
\begin{equation}\label{eq:m2-avg}
m_2(z) \lesssim \int_{1}^{\infty} v^{-2} \mu(\widehat S_{(x, v t)}) \, \frac{dv}{v}.
\end{equation}
When $t > 1/4$, we have $1 - |z|^2 \asymp 1$ and $|1 - \bar{z} w| \asymp 1$ on $\D$, so $m_2(z) \asymp \mu(\D)$. Also $v t > 1/4$, so $\widehat S_{(x, v t)} = \D$ for all $v \ge 1$. Thus \eqref{eq:m2-avg} holds on all of $\D$.

Fix $v \ge 1$ and write $z=e^{-t}e^{2\pi i x}$ off the origin. We claim that
\begin{equation}\label{eq:v-shift}
\begin{split}
&\int_{\{1 - |z| \le u\}} \frac{\mu(\widehat S_{(x,vt)})^r}{|1 - \bar{a} z|^2} \frac{dA(z)}{(1 - |z|^2)^{2 + \beta}} \\
&\qquad \lesssim v^{L + \beta} \int_{\{1 - |z| \le \min(8 v u, 1)\}} \frac{\mu(S_z)^r}{|1 - \bar{a} z|^2} \frac{dA(z)}{(1 - |z|^2)^{2 + \beta}}.
\end{split}
\end{equation}
We split the left-hand side of \eqref{eq:v-shift} into the region $\{1 - e^{-t} \le u, \, v t \le 1/8\}$ and the remaining region $\{1 - e^{-t} \le u, \, v t > 1/8\}$, where $t = -\log |z|$.

Consider first the collar region, and put $s = v t \le 1/8$. Whenever $|x - y| \le \kappa s / 4$, we have $S_{(x, s)} \subset S_{(y, 2s)}$, because any $e^{-\tau} e^{2\pi i \theta} \in S_{(x, s)}$ satisfies $\tau \le s < 2s$ and $|\theta - y| \le |\theta - x| + |x - y| \le \kappa s / 2 + \kappa s / 4 < \kappa (2s) / 2$. Averaging $\mu(S_{(x, s)})^r \le \mu(S_{(y, 2s)})^r$ over $\{y \in \T : |x - y| \le \kappa s / 4\}$ gives
\[
\mu(S_{(x, s)})^r
\le \frac{2}{\kappa s} \int_{|x - y| \le \kappa s / 4} \mu(S_{(y, 2s)})^r \, dy.
\]
We next prove that for all $y \in \T$ and $0 < s \le 1/8$,
\begin{equation}\label{eq:angle-avg}
\frac{1}{s} \int_{|x - y| \le \kappa s / 4} \frac{dx}{|1 - \bar{a} e^{-s/v} e^{2\pi i x}|^2}
\lesssim v^{L - 1} |1 - \bar{a} e^{-2s} e^{2\pi i y}|^{-2}.
\end{equation}
Write $a=|a|e^{2\pi i x_a}$, taking $x_0=0$. If $(1 - |a|) + |x_a - y| \ge 4s$, then for every $x$ with $|x - y| \le \kappa s / 4$, \eqref{eq:dist-equiv} gives
\[
|1 - \bar{a} e^{-s/v} e^{2\pi i x}|
\asymp (1 - |a|) + |x_a - y|
\asymp |1 - \bar{a} e^{-2s} e^{2\pi i y}|,
\]
so \eqref{eq:angle-avg} holds with factor $1 \le v^{L - 1}$. If instead $(1 - |a|) + |x_a - y| < 4s$, then $|1 - \bar{a} e^{-2s} e^{2\pi i y}| \asymp s$. Moreover, for every $x$ with $|x - y| \le \kappa s / 4$, we have $|x_a - x| < 5s$ and $|1 - \bar{a} e^{-s/v} e^{2\pi i x}| \gtrsim s / v + |x_a - x|$. Setting $\xi = |x_a - x| / s$ gives
\begin{align*}
\frac{1}{s} \int_{|x - y| \le \kappa s / 4} \frac{dx}{|1 - \bar{a} e^{-s/v} e^{2\pi i x}|^2}
&\lesssim \frac{1}{s} \int_{0}^{5} \frac{s \, d\xi}{(s / v + s \xi)^2} \\
&= \frac{1}{s^2} \int_{0}^{5} \frac{d\xi}{(v^{-1} + \xi)^2}
\le \frac{v}{s^2}
\le \frac{v^{L - 1}}{s^2}
\asymp v^{L - 1} |1 - \bar{a} e^{-2s} e^{2\pi i y}|^{-2},
\end{align*}
since $L > 2$. This proves \eqref{eq:angle-avg}.

On the region we have $t \le s \le 1/8$, so $dA(z) \asymp dx \, dt$, $1 - |z|^2 \asymp t$, and $1 - e^{-t} \le u$ implies $t \le 2u$, hence $s = v t \le 2 v u$. Substituting the angle average of $\mu(S_{(x, s)})^r$, changing variables $s = v t$, applying Fubini's theorem with \eqref{eq:angle-avg}, and then setting $\tau = 2s \le \min(4 v u, 1/4)$, we obtain
\begin{align*}
&\int_{\{1 - e^{-t} \le u, \, v t \le 1/8\}} \int_{\T} \frac{\mu(\widehat S_{(x, v t)})^r}{|1 - \bar{a} e^{-t} e^{2\pi i x}|^2} \frac{dx \, dt}{t^{2 + \beta}} \\
&\qquad \lesssim v^{1 + \beta} \int_{\{s \le \min(2 v u, 1/8)\}} \int_{\T} \mu(S_{(y, 2s)})^r \left( \frac{1}{s} \int_{|x - y| \le \kappa s / 4} \frac{dx}{|1 - \bar{a} e^{-s/v} e^{2\pi i x}|^2} \right) \frac{dy \, ds}{s^{2 + \beta}} \\
&\qquad \lesssim v^{L + \beta} \int_{\{\tau \le \min(4 v u, 1/4)\}} \int_{\T} \frac{\mu(S_{(y, \tau)})^r}{|1 - \bar{a} e^{-\tau} e^{2\pi i y}|^2} \frac{dy \, d\tau}{\tau^{2 + \beta}}.
\end{align*}
For $z = e^{-\tau} e^{2\pi i y}$ with $\tau \le \min(4 v u, 1/4)$, we have $1 - |z| = 1 - e^{-\tau} \le \min(4 v u, 1/4) \le \min(8 v u, 1)$, $dA(z) \asymp dy \, d\tau$, and $1 - |z|^2 \asymp \tau$. Thus the collar integral satisfies the bound in \eqref{eq:v-shift}.

Consider the remaining region $\{1 - e^{-t} \le u, \, v t > 1/8\}$. Here $\mu(\widehat S_{(x, v t)}) \le \mu(\D)$, $dA(z) = 2 e^{-2t} \, dx \, dt$, and $(1 - e^{-2t})^{-2 - \beta} \asymp \min(t, 1)^{-2 - \beta}$. By Parseval's identity and $L > 2$,
\[
\int_{\T} \frac{dx}{|1 - \bar{a} e^{-t} e^{2\pi i x}|^2}
= \frac{1}{1 - |a|^2 e^{-2t}}
\le \frac{1}{1 - e^{-2t}}
\asymp \min(t, 1)^{-1}
\le \min(t, 1)^{1 - L}.
\]
Integrating over $t > 1 / (8 v)$ gives
\begin{align*}
\int_{\{v t > 1/8\}} \int_{\T} \frac{\mu(\widehat S_{(x, v t)})^r}{|1 - \bar{a} e^{-t} e^{2\pi i x}|^2} \frac{e^{-2t} \, dx \, dt}{(1 - e^{-2t})^{2 + \beta}}
&\lesssim \mu(\D)^r \int_{1/(8v)}^{\infty} e^{-2t} \min(t, 1)^{-1 - L - \beta} \, dt \\
&\lesssim \mu(\D)^r \left( \int_{1/(8v)}^{1} t^{-1 - L - \beta} \, dt + \int_{1}^{\infty} e^{-2t} \, dt \right)
\lesssim v^{L + \beta} \mu(\D)^r.
\end{align*}
Whenever this region is nonempty, there exists $t > 1 / (8 v)$ with $1 - e^{-t} \le u$. Since $v \ge 1$, we have
\[
u > 1 - e^{-1/(8v)} \ge \frac{1}{16 v},
\]
and therefore $\min(8 v u, 1) > 1/2$. Consequently,  $A_0 = \{z \in \D : 1/4 \le 1 - |z| \le 1/2\}$ is contained in $\{1 - |z| \le \min(8 v u, 1)\}$. On $A_0$, we have $|z| \le 3/4 < e^{-1/4}$ , $1 - |z|^2 \asymp 1$, and $|1 - \bar{a} z| \asymp 1$. Thus
\[
\int_{\{1 - |z| \le \min(8 v u, 1)\}} \frac{\mu(S_z)^r}{|1 - \bar{a} z|^2} \frac{dA(z)}{(1 - |z|^2)^{2 + \beta}}
\ge \int_{A_0} \frac{\mu(\D)^r}{|1 - \bar{a} z|^2} \frac{dA(z)}{(1 - |z|^2)^{2 + \beta}}
\asymp \mu(\D)^r.
\]
Combining the two regions proves \eqref{eq:v-shift}.

Finally, applying Minkowski's  inequality for $L^r$ to \eqref{eq:m2-avg} and substituting \eqref{eq:v-shift} yields
\begin{align*}
&\left( \int_{\{1 - |z| \le u\}} \frac{m_2(z)^r}{|1 - \bar{a} z|^2} \frac{dA(z)}{(1 - |z|^2)^{2 + \beta}} \right)^{1/r} \\
&\qquad \lesssim \int_{1}^{\infty} v^{-2} \left( \int_{\{1 - |z| \le u\}} \frac{\mu(\widehat S_{(x,vt)})^r}{|1 - \bar{a} z|^2} \frac{dA(z)}{(1 - |z|^2)^{2 + \beta}} \right)^{1/r} \frac{dv}{v} \\
&\qquad \lesssim \int_{1}^{\infty} v^{-2 + (L + \beta)/r} \left( \int_{\{1 - |z| \le \min(8 v u, 1)\}} \frac{\mu(S_z)^r}{|1 - \bar{a} z|^2} \frac{dA(z)}{(1 - |z|^2)^{2 + \beta}} \right)^{1/r} \frac{dv}{v},
\end{align*}
which is \eqref{eq:m2-comp} since $\varepsilon = 2 - (L + \beta) / r$.
\end{proof}

\begin{lemma}\label{lem:box-to-balayage}
Let $r > 1$ and $0 \le \beta \le r - 1$, and let $\mu$ be a finite positive Borel measure on $\D$ with $\mu(\D) > 0$.
\begin{enumerate}
\item[(i)] Suppose that
\begin{equation}\label{eq:box-M1}
M := \sup_{\substack{B = S_{(x, h)} \text{ or } B = \D \\ 0 < h \le 1/4, \, \mu(B) > 0}} \frac{1}{\mu(B)} \int_{\{z \in \D : S_z \subset B\}} \frac{\mu(S_z)^r}{(1 - |z|^2)^{2 + \beta}} \, dA(z) < \infty.
\end{equation}
Then
\begin{equation}\label{eq:balayage-bound}
\sup_{a \in \D} \frac{1}{(\mathcal{P}\mu)(a)} \int_{\D} \frac{1 - |a|^2}{|1 - \bar{a} z|^2} \bigl(\mathcal{P}\mu(z)\bigr)^r (1 - |z|^2)^{r - 2 - \beta} \, dA(z) \lesssim M.
\end{equation}
\item[(ii)] If \eqref{eq:box-M1} holds and moreover
\[
\lim_{u \to 0} \sup_{\substack{B = S_{(x, h)} \\ 0 < h \le u, \, \mu(B) > 0}} \frac{1}{\mu(B)} \int_{\{z \in \D : S_z \subset B\}} \frac{\mu(S_z)^r}{(1 - |z|^2)^{2 + \beta}} \, dA(z) = 0,
\]
then
\begin{equation}\label{eq:balayage-comp}
\lim_{u \to 0} \sup_{a \in \D} \frac{1}{(\mathcal{P}\mu)(a)} \int_{\{1 - |z| \le u\}} \frac{1 - |a|^2}{|1 - \bar{a} z|^2} \bigl(\mathcal{P}\mu(z)\bigr)^r (1 - |z|^2)^{r - 2 - \beta} \, dA(z) = 0.
\end{equation}
\end{enumerate}
\end{lemma}

\begin{proof}
Fix $a \in \D$ and write $a=|a|e^{2\pi i x_a}$ with $x_0=0$. For $t > 0$, set $B_t = S_{(x_a, C_0 t)}$ when $C_0 t \le 1/4$ and $B_t = \D$ when $C_0 t > 1/4$, where $C_0 \ge 1$ is a large constant. By \eqref{eq:dist-equiv}, if $|1 - \bar{a} z| < t$ and $C_0 t \le 1/4$, then $1 - |z| \lesssim t$ and $|\arg(z)/(2\pi) - x_a| \lesssim t$. Choosing $C_0$ large enough gives $S_z \subset B_t$ whenever $|1 - \bar{a} z| < t$.

Since $|1 - \bar{a} z| \ge 1 - |a|$ for all $z \in \D$, writing
\[
\frac{1}{|1 - \bar{a} z|^2} = 2 \int_{|1 - \bar{a} z|}^{\infty} t^{-2} \, \frac{dt}{t}
\]
and applying Fubini's theorem gives, for every $0 < u \le 1$,
\begin{equation}\label{eq:layer-z}
\begin{split}
&\int_{\{1 - |z| \le u\}} \frac{\mu(S_z)^r}{|1 - \bar{a} z|^2} \frac{dA(z)}{(1 - |z|^2)^{2 + \beta}} \\
&\qquad = 2 \int_{1 - |a|}^{\infty} t^{-2} \left( \int_{\{1 - |z| \le u, \, |1 - \bar{a} z| < t\}} \frac{\mu(S_z)^r}{(1 - |z|^2)^{2 + \beta}} \, dA(z) \right) \frac{dt}{t}.
\end{split}
\end{equation}
On the other hand, whenever $t \ge 1 - |a|$ and $w \in B_t$, there is constant $c > 0$ such that $t \ge c |1 - \bar{a} w|$. Indeed, this is immediate if $C_0 t > 1/4$, and follows from \eqref{eq:dist-equiv} if $C_0 t \le 1/4$. Applying Fubini's theorem 
\begin{equation}\label{eq:Bt-sum}
\int_{1 - |a|}^{\infty} t^{-2} \mu(B_t) \, \frac{dt}{t}
\le \int_{\D} \left( \int_{c |1 - \bar{a} w|}^{\infty} t^{-2} \, \frac{dt}{t} \right) d\mu(w)
= \frac{1}{2 c^2} \int_{\D} \frac{d\mu(w)}{|1 - \bar{a} w|^2}.
\end{equation}

To prove (i), take $u = 1$ in \eqref{eq:layer-z}. For each $t > 1 - |a|$, every $z$ with $|1 - \bar{a} z| < t$ satisfies $S_z \subset B_t$, so the inner integral in \eqref{eq:layer-z} is bounded by $M \mu(B_t)$ by \eqref{eq:box-M1}. Combining \eqref{eq:layer-z} and \eqref{eq:Bt-sum} yields
\begin{equation}\label{eq:Sz-balayage}
\int_{\D} \frac{\mu(S_z)^r}{|1 - \bar{a} z|^2} \frac{dA(z)}{(1 - |z|^2)^{2 + \beta}}
\lesssim M \int_{\D} \frac{d\mu(w)}{|1 - \bar{a} w|^2}.
\end{equation}
Putting $u = 1$ in Lemma~\ref{lem:m2-compare} and inserting \eqref{eq:Sz-balayage} into \eqref{eq:m2-comp} gives
\[
\left( \int_{\D} \frac{m_2(z)^r}{|1 - \bar{a} z|^2} \frac{dA(z)}{(1 - |z|^2)^{2 + \beta}} \right)^{1/r}
\lesssim \frac{1}{\varepsilon} \left( M \int_{\D} \frac{d\mu(w)}{|1 - \bar{a} w|^2} \right)^{1/r},
\]
since $\int_{1}^{\infty} v^{-\varepsilon - 1} \, dv = 1 / \varepsilon$. Raising both sides to the $r$-th power, multiplying by $(1 - |a|^2) / (\mathcal{P}\mu)(a)$, and using
\[
(\mathcal{P}\mu)(a) = (1 - |a|^2) \int_{\D} \frac{d\mu(w)}{|1 - \bar{a} w|^2},
\qquad
\frac{m_2(z)^r}{(1 - |z|^2)^{2 + \beta}} = \bigl(\mathcal{P}\mu(z)\bigr)^r (1 - |z|^2)^{r - 2 - \beta},
\]
we obtain \eqref{eq:balayage-bound}.

For (ii), fix $\eta > 0$ and choose $v \in (0, 1 / (4 C_0))$ such that the integral in \eqref{eq:box-M1} is at most $\eta \mu(B)$ whenever $B = S_{(x, h)}$ has $0 < h \le C_0 v$. We split the $t$-integral in \eqref{eq:layer-z} at $t = v$.
When $1 - |a| < t \le v$, we have $h_{B_t} = C_0 t \le C_0 v$, so the inner integral is at most $\eta \mu(B_t)$. By \eqref{eq:Bt-sum}, this part is bounded by $C \eta \int_{\D} |1 - \bar{a} w|^{-2} \, d\mu(w)$.
When $t > \max(1 - |a|, v)$, drop the condition $|1 - \bar{a} z| < t$ and use $\int_v^\infty 2 t^{-3} \, dt = v^{-2}$. This gives
\begin{align*}
\int_{\{1 - |z| \le u\}} \frac{\mu(S_z)^r}{|1 - \bar{a} z|^2} \frac{dA(z)}{(1 - |z|^2)^{2 + \beta}}
&\lesssim \eta \int_{\D} \frac{d\mu(w)}{|1 - \bar{a} w|^2} \\
&\quad + v^{-2} \int_{\{1 - |z| \le u\}} \frac{\mu(S_z)^r}{(1 - |z|^2)^{2 + \beta}} \, dA(z).
\end{align*}

Set
\[
F(u) = \sup_{a \in \D} \frac{1 - |a|^2}{(\mathcal{P}\mu)(a)} \int_{\{1 - |z| \le u\}} \frac{\mu(S_z)^r}{|1 - \bar{a} z|^2} \frac{dA(z)}{(1 - |z|^2)^{2 + \beta}}.
\]
Since $|1 - \bar{a} w| \le 2$ on $\D$, we have $\int_{\D} |1 - \bar{a} w|^{-2} \, d\mu(w) \ge \frac{1}{4} \mu(\D) > 0$ for all $a \in \D$. Divide the above inequality by $\int_{\D} |1 - \bar{a} w|^{-2} \, d\mu(w)$ and take the supremum over $a \in \D$ to get
\[
F(u) \lesssim \eta + \frac{1}{\mu(\D) v^2} \int_{\{1 - |z| \le u\}} \frac{\mu(S_z)^r}{(1 - |z|^2)^{2 + \beta}} \, dA(z).
\]
By \eqref{eq:box-M1} with $B = \D$, the integral on the right is finite at $u = 1$, so it tends to $0$ as $u \to 0$ by dominated convergence. Letting $u \to 0$ and then $\eta \to 0$ gives $\lim_{u \to 0} F(u) = 0$.

Dividing \eqref{eq:m2-comp} by $\bigl((\mathcal{P}\mu)(a) / (1 - |a|^2)\bigr)^{1/r}$ and taking the supremum over $a \in \D$ gives
\[
\left( \sup_{a \in \D} \frac{1}{(\mathcal{P}\mu)(a)} \int_{\{1 - |z| \le u\}} \frac{1 - |a|^2}{|1 - \bar{a} z|^2} \bigl(\mathcal{P}\mu(z)\bigr)^r (1 - |z|^2)^{r - 2 - \beta} \, dA(z) \right)^{1/r}
\lesssim \int_{1}^{\infty} v^{-\varepsilon} F\bigl(\min(8 v u, 1)\bigr)^{1/r} \, \frac{dv}{v}.
\]
By \eqref{eq:Sz-balayage}, we have $F(\min(8 v u, 1))^{1/r} \lesssim M^{1/r}$ for all $v \ge 1$ and $u \in (0, 1]$. For each fixed $v \ge 1$, $F(\min(8 v u, 1)) \to 0$ as $u \to 0$, so \eqref{eq:balayage-comp} follows from the dominated convergence theorem.
\end{proof}

We next prove a covering lemma that turns an integral bound for $\mathcal{P}\mu$ into a weighted $L^q(\mu)$ estimate.

\begin{lemma}\label{lem:cover}
Let $\mu$ be a positive Borel measure on $\D$ with $0 < \mu(\D) < \infty$. Let $r > 1$, $0 \le \beta \le r - 1$, and $1 < q \le r$. For each $z \in \D$, let $U_z \subset \D$ be Borel such that
$\{(z,w)\in\D\times\D:w\in U_z\}$ is Borel and
\[
  |1 - \bar{z} w| \le C_0 (1 - |z|^2) \qquad (w \in U_z),
\]
for some constant $C_0 \ge 1$ not depending on $z$. Put
\[
  m_2(z) = (1 - |z|^2)^2 \int_{\D} \frac{d\mu(w)}{|1 - \bar{z} w|^2}
  = (1 - |z|^2) (\mathcal{P}\mu)(z),
\]
and define the positive Borel measure $\lambda$ on $\D$ by
\[
  d\lambda(z)
  = \frac{m_2(z)^r}{(1 - |z|^2)^{2 + \beta}} \, dA(z)
  = \bigl(\mathcal{P}\mu(z)\bigr)^r (1 - |z|^2)^{r - 2 - \beta} \, dA(z).
\]
Suppose that for some $0 < u \le 1$,
\begin{equation}\label{eq:cover-hyp}
  M(u) := \sup_{a \in \D} \frac{1}{(\mathcal{P}\mu)(a)}
  \int_{\{1 - |z| \le u\}} \frac{1 - |a|^2}{|1 - \bar{a} z|^2} \, d\lambda(z) < \infty.
\end{equation}
Then for every nonnegative measurable function $g$ on $\D$, putting $G(z) = \int_{U_z} g \, d\mu$, we have
\begin{equation}\label{eq:cover-conc}
  \int_{\{1 - |z| \le u\}} \left(\frac{G(z)}{m_2(z)}\right)^q d\lambda(z)
  \lesssim M(u) \int_{\D} g(w)^q \, d\mu(w).
\end{equation}
\end{lemma}

\begin{proof}
First note that since $0 < \mu(\D) < \infty$, we have $0 < (\mathcal{P}\mu)(a) < \infty$ for every $a \in \D$, and hence $0 < m_2(z) < \infty$ for every $z \in \D$. 

For any $z \in \D$, we have $1 - |z| \le |1 - \bar{z} w| \le 2$ and $1 - |z| \le 1 - |z|^2 \le 2(1 - |z|)$. Hence
\[
  \frac{(1 - |z|^2)^2}{4} \mu(\D) \le m_2(z) \le 4 \mu(\D).
\]
Write $\lambda_u = \one_{\{1 - |z| \le u\}} \lambda$. Setting $a = 0$ in \eqref{eq:cover-hyp} gives $(\mathcal{P}\mu)(0) = \mu(\D)$, and thus
\begin{equation}\label{eq:lam-total}
  \lambda_u(\D) \le M(u) \mu(\D) < \infty.
\end{equation}
Thus $\lambda_u$ is a finite Borel measure on $\D$.

Replacing $g \ge 0$ by a Borel function equal to it $\mu$-almost everywhere does not change $\int_{U_z} g \, d\mu$. Since the set $\{(z, w) : w \in U_z\}$ is Borel, Fubini's theorem shows that $z \mapsto \int_{U_z} g \, d\mu$ is Borel measurable, hence its level sets are Borel. Put $g_n = \min(g, n)$. Then $g_n \in L^q(\mu) \cap L^1(\mu)$ and $\int_{U_z} g_n \, d\mu \to G(z)$ monotonically as $n \to \infty$. By monotone convergence, it suffices to consider bounded $g$.

We need two elementary inequalities. On $U_z$, the assumption $|1 - \bar{z} w| \le C_0 (1 - |z|^2)$ gives
\[
  \frac{1 - |z|^2}{|1 - \bar{z} w|} \ge \frac{1}{C_0},
\]
and therefore
\[
  \mu(U_z)
  = \int_{U_z} d\mu(w)
  \le C_0^2 \int_{U_z} \left(\frac{1 - |z|^2}{|1 - \bar{z} w|}\right)^2 d\mu(w)
  \le C_0^2 m_2(z).
\]
It follows that for every nonnegative bounded measurable function $h$ on $\D$ and every $z \in \D$,
\begin{equation}\label{eq:Linf-G}
  \frac{1}{m_2(z)} \int_{U_z} h \, d\mu
  \le \frac{\mu(U_z)}{m_2(z)} \|h\|_{L^\infty(\mu)}
  \le C_0^2 \|h\|_{L^\infty(\mu)}.
\end{equation}

Second, let $d_1(x, y)$ denote the circular distance between $x, y \in \R / \Z$. For any $x \in \R / \Z$ and any $0 < \rho \le 1/4$, consider the box
\[
  B = \{w \in \D : 1 - |w| \le \rho, \; d_1(\arg(w)/(2\pi), x) \le \rho\},
\]
and let $a_B = (1 - \rho) e^{2\pi i x} \in \D$. Then $1 - |a_B| = \rho$ and $\rho \le 1 - |a_B|^2 \le 2\rho$. For every $z \in B$, we have $1 - |z| \le \rho$ and $d_1(\arg(z)/(2\pi), x) \le \rho$, so by \eqref{eq:dist-equiv},
\[
  |1 - \bar{a}_B z|
  \asymp (1 - |a_B|) + (1 - |z|) + 2\pi d_1(\arg(z)/(2\pi), x)
  \lesssim \rho \asymp 1 - |a_B|^2.
\]
Hence $(1 - |a_B|^2)^2 / |1 - \bar{a}_B z|^2 \gtrsim 1$ for all $z \in B$. Integrating over $B$ and using \eqref{eq:cover-hyp} at $a = a_B$ gives
\begin{align}\label{eq:lam-box}
  \lambda_u(B)
  &\lesssim (1 - |a_B|^2)^2 \int_{B} \frac{d\lambda_u(z)}{|1 - \bar{a}_B z|^2} \nonumber \\
  &\le (1 - |a_B|^2) \int_{\{1 - |z| \le u\}} \frac{1 - |a_B|^2}{|1 - \bar{a}_B z|^2} \, d\lambda(z) \nonumber \\
  &\le M(u) (1 - |a_B|^2) (\mathcal{P}\mu)(a_B)
   = M(u) m_2(a_B).
\end{align}

Next, we prove the weak-type $(1, 1)$ inequality: for every nonnegative $h \in L^1(\mu)$ and every $t > 0$, setting $H(z) = \int_{U_z} h \, d\mu$ and
\[
  \Omega_t = \left\{z \in \D : \frac{H(z)}{m_2(z)} > t\right\},
\]
we have
\begin{equation}\label{eq:weak-11}
  \lambda_u(\Omega_t) \lesssim \frac{M(u)}{t} \int_{\D} h \, d\mu.
\end{equation}
If $\int_{\D} h \, d\mu = 0$, then $H(z) = 0$ for all $z \in \D$, so $\Omega_t = \emptyset$ and \eqref{eq:weak-11} is trivial. Assume $\int_{\D} h \, d\mu > 0$. For any $z \in \D$, write $r_z = 1 - |z|$ and $x_z = \arg(z)/(2\pi) \in \R / \Z$. Since $|1 - \bar{z} w| \le C_0 (1 - |z|^2) \le 2 C_0 r_z$ for all $w \in U_z$, it follows from \eqref{eq:dist-equiv} that there is a constant $C_1 \ge 1$  such that every $w \in U_z$ satisfies
\[
  1 - |w| \le C_1 r_z
  \qquad \text{and} \qquad
  d_1(\arg(w)/(2\pi), x_z) \le C_1 r_z.
\]
Hence, defining the box
\[
  B_z = \{w \in \D : 1 - |w| \le C_1 r_z, \; d_1(\arg(w)/(2\pi), x_z) \le C_1 r_z\},
\]
we have $U_z \subset B_z$ for every $z \in \D$.

Set $r_0 = \min\bigl(1/16, \, 1/(80 C_1)\bigr)$. We consider two cases.

First suppose $\Omega_t$ intersects $\{1 - |z| > r_0\}$. Choose a point $z_0 \in \Omega_t$ with $1 - |z_0| > r_0$. Then
\[
  m_2(z_0) \ge \frac{(1 - |z_0|^2)^2}{4} \mu(\D) \ge \frac{r_0^2}{4} \mu(\D).
\]
Since $z_0 \in \Omega_t$ and $U_{z_0} \subset \D$, we obtain
\[
  t < \frac{H(z_0)}{m_2(z_0)}
  \le \frac{4}{r_0^2 \mu(\D)} \int_{U_{z_0}} h \, d\mu
  \le \frac{4}{r_0^2 \mu(\D)} \int_{\D} h \, d\mu.
\]
Therefore $\mu(\D) \le \frac{4}{r_0^2 t} \int_{\D} h \, d\mu$. Combining this with \eqref{eq:lam-total} gives
\[
  \lambda_u(\Omega_t) \le \lambda_u(\D) \le M(u) \mu(\D)
  \le \frac{4}{r_0^2} \frac{M(u)}{t} \int_{\D} h \, d\mu,
\]
which proves \eqref{eq:weak-11} in Case 1.

Next suppose $\Omega_t \subset \{1 - |z| \le r_0\}$. Let $K \subset \Omega_t$ be a compact set. The case $K = \emptyset$ is trivial, so suppose $K \neq \emptyset$. Because $K \subset \D$ is compact, we have $\delta := \inf_{z \in K} r_z > 0$. For $z \in K$, set
\[
  I_z = \{y \in \R / \Z : d_1(y, x_z) \le C_1 r_z\}.
\]
Since $\delta \le r_z \le r_0 \le 1/(80 C_1)$, each closed arc $I_z$ has length $2 C_1 r_z$ with $2 C_1 \delta \le 2 C_1 r_z \le 1/40 < 1$.

Now we choose points $z_1, z_2, \dots \in K$ inductively. Set $K_1 = K$. For $j \ge 1$, if $K_j \neq \emptyset$, pick $z_j \in K_j$ with
\[
  r_{z_j} > \frac{1}{2} \sup_{z \in K_j} r_z,
\]
and put
\[
  K_{j+1} = \{z \in K_j : I_z \cap I_{z_j} = \emptyset\}.
\]
The arcs $I_{z_1}, I_{z_2}, \dots$ do not overlap on $\R / \Z$, and every arc has length at least $2 C_1 \delta > 0$. So this stops in finitely many times, and we get points $\{z_j\}_{j = 1}^{N} \subset K$ with $K_{N+1} = \emptyset$.

Because the arcs $I_{z_j}$ are disjoint and $\arg(w)/(2\pi) \in I_{z_j}$ for all $w \in B_{z_j}$, the sets $B_{z_j}$ are disjoint in $\D$. Every $z \in K$ is dropped at some index $j$. Thus there exists $y \in I_z \cap I_{z_j}$, and we also have $r_z < 2 r_{z_j}$. Thus
\[
  1 - |z| = r_z \le 2 r_{z_j} \le 5 C_1 r_{z_j}.
\]
Using the triangle inequality
\[
  d_1(x_z, x_{z_j})
  \le d_1(x_z, y) + d_1(y, x_{z_j})
  \le C_1 r_z + C_1 r_{z_j}
  \le 3 C_1 r_{z_j}
  \le 5 C_1 r_{z_j}.
\]
So $z$ lies in the larger box
\[
  \widetilde{B}_j
  = \{w \in \D : 1 - |w| \le 5 C_1 r_{z_j}, \; d_1(\arg(w)/(2\pi), x_{z_j}) \le 5 C_1 r_{z_j}\},
\]
which gives $K \subset \bigcup_{j = 1}^{N} \widetilde{B}_j$.

Let $\rho_j = 5 C_1 r_{z_j}$ for $j = 1, \dots, N$. Because $r_{z_j} \le r_0 \le 1/(80 C_1)$, we have $0 < \rho_j \le 1/16 < 1/4$, so we may apply \eqref{eq:lam-box} to $\widetilde{B}_j$ with $a_j = (1 - \rho_j) e^{2\pi i x_{z_j}}$ to get
\[
  \lambda_u(\widetilde{B}_j) \lesssim M(u) m_2(a_j).
\]
Here $a_j$ and $z_j$ share the angle $x_{z_j}$ and satisfy $1 - |a_j| = 5 C_1 (1 - |z_j|)$. By \eqref{eq:dist-equiv}, we have $|1 - \bar{a}_j w| \asymp |1 - \bar{z}_j w|$ uniformly in $w \in \D$, and $1 - |a_j|^2 \asymp 1 - |z_j|^2$, so
\[
  m_2(a_j)
  = (1 - |a_j|^2)^2 \int_{\D} \frac{d\mu(w)}{|1 - \bar{a}_j w|^2}
  \asymp (1 - |z_j|^2)^2 \int_{\D} \frac{d\mu(w)}{|1 - \bar{z}_j w|^2}
  = m_2(z_j).
\]
Moreover, since $z_j \in K \subset \Omega_t$ and $U_{z_j} \subset B_{z_j}$, we have
\[
  m_2(z_j) < \frac{H(z_j)}{t}
  = \frac{1}{t} \int_{U_{z_j}} h \, d\mu
  \le \frac{1}{t} \int_{B_{z_j}} h \, d\mu.
\]
Using the disjointness of $\{B_{z_j}\}_{j = 1}^{N}$, we conclude that
\begin{align*}
  \lambda_u(K)
  &\le \sum_{j = 1}^{N} \lambda_u(\widetilde{B}_j)
   \lesssim M(u) \sum_{j = 1}^{N} m_2(a_j)
   \asymp M(u) \sum_{j = 1}^{N} m_2(z_j) \\
  &\le \frac{M(u)}{t} \sum_{j = 1}^{N} \int_{B_{z_j}} h \, d\mu
   \le \frac{M(u)}{t} \int_{\D} h \, d\mu.
\end{align*}
Since $\lambda_u$ is a finite positive Borel measure on $\D$, it is inner regular, so taking the supremum over all compact subsets $K \subset \Omega_t$ yields \eqref{eq:weak-11} in Case 2 as well.

Finally, the sublinear operator $g \mapsto G / m_2$ maps $L^\infty(\mu)$ to $L^\infty(\lambda_u)$ by \eqref{eq:Linf-G} and is of weak type $(1, 1)$ from $L^1(\mu)$ to $L^{1,\infty}(\lambda_u)$ with constant $O(M(u))$ by \eqref{eq:weak-11}. By the Marcinkiewicz interpolation theorem, \eqref{eq:cover-conc} holds for every $q > 1$.
\end{proof}

Next we prove two lemmas for the critical line $d = 1$ with $p > 2$. For $q > 1$ and $u, v \ge 0$, set
\[
D_q(u, v) = |u - v|^2 (u + v)^{q - 2}, \qquad (u, v) \neq (0, 0),
\]
and $D_q(0, 0) = 0$. We claim that
\begin{equation}\label{eq:bregman}
u^q - v^q - q v^{q - 1} (u - v) \asymp D_q(u, v), \qquad u, v \ge 0.
\end{equation}
If $u = v$, both sides are $0$. For $u + v > 0$, both sides are homogeneous of degree $q$, so dividing by $(u + v)^q$ reduces \eqref{eq:bregman} to $u = t$ and $v = 1 - t$ with $t \in [0, 1]$. Put
\[
\Phi(t) = \frac{t^q - (1 - t)^q - q(1 - t)^{q - 1}(2t - 1)}{(2t - 1)^2}, \qquad t \in [0, 1] \setminus \{1/2\}.
\]
Because $s \mapsto s^q$ is strictly convex for $q > 1$, we have $t^q > (1 - t)^q + q(1 - t)^{q - 1}(2t - 1)$ whenever $t \neq 1/2$, so $\Phi(t) > 0$ on $[0, 1] \setminus \{1/2\}$. At the endpoints,
\[
\Phi(1) = 1 > 0, \qquad \Phi(0) = q - 1 > 0.
\]
Expanding $t^q$ around $1 - t$ by Taylor's formula gives
\[
t^q = (1 - t)^q + q(1 - t)^{q - 1}(2t - 1) + \frac{1}{2} q(q - 1)(1 - t)^{q - 2}(2t - 1)^2 + o\bigl((2t - 1)^2\bigr),
\]
so
\[
\lim_{t \to 1/2} \Phi(t) = \frac{1}{2} q(q - 1) 2^{2 - q} > 0.
\]
 Continuity on $[0, 1]$ gives \eqref{eq:bregman}.

For $g \ge 0$ and $0 < h \le 1/2$, recall the  boxes $Q_{(x, h)}$ and  $Q_{(x, h)}^\pm$ from Section~2, and put
\[
g_{(x, h)} = \frac{1}{\mu(Q_{(x, h)})} \int_{Q_{(x, h)}} g \, d\mu, \qquad
g_{(x, h)}^\pm = \frac{1}{\mu(Q_{(x, h)}^\pm)} \int_{Q_{(x, h)}^\pm} g \, d\mu.
\]
 Note that for every $z = e^{-t} e^{2\pi i y} \in Q_{(x, h)}$, we have $1 - |z| = 1 - e^{-t} \le t \le h$, so $Q_{(x, h)} \subset Q(I)$ where $I = [x - h/2, x + h/2)$ has length $h$.

\begin{lemma}\label{lem:convex-gap}
Assume that $\sup_{I \subset \T} |I|^{-1} \mu(Q(I)) \le 1$ and $q > 1$. For every nonnegative $g \in L^q(\mu)$ and each sign $\pm$,
\begin{align}
&\int_{0}^{1/2} \int_{\T} \mu(Q_{(x, h)}^\pm) D_q\bigl(g_{(x, h)}^\pm, g_{(x, h)}\bigr) \frac{dx \, dh}{h^2} \nonumber \\
&\qquad + \int_{0}^{1/38} \int_{\T} \mu(Q_{(x, h)}) D_q\bigl(g_{(x, h)}, g_{(x, 19 h)}\bigr) \frac{dx \, dh}{h^2}
\lesssim \int_{\D} g^q \, d\mu, \label{eq:gap-mass} \\
&\int_{0}^{1/38} \int_{\T} h \, D_q\left(\frac{1}{h} \int_{Q_{(x, h)}} g \, d\mu, \, \frac{1}{19 h} \int_{Q_{(x, 19 h)}} g \, d\mu\right) \frac{dx \, dh}{h^2}
\lesssim \int_{\D} g^q \, d\mu. \label{eq:gap-len}
\end{align}
Moreover, if a nonnegative measurable function $e(x, h)$ on $\T \times (0, 1/2]$ satisfies
\[
\sup_{I \subset \T} \frac{1}{\mu(Q(I))} \int_{\{(x, h) : Q_{(x, h)} \subset Q(I)\}} e(x, h) \, \frac{dx \, dh}{h^2} \le K,
\]
then for every $D_0 \ge 1$,
\begin{equation}\label{eq:greedy-e}
\int_{\{h \in (0, 1/38], \, \int_{Q_{(x, 19 h)}} g \, d\mu \le D_0 \int_{Q_{(x, h)}} g \, d\mu\}} g_{(x, 19 h)}^q e(x, h) \, \frac{dx \, dh}{h^2}
\lesssim_{q, D_0} K \int_{\D} g^q \, d\mu.
\end{equation}
For narrow boxes, use $S_{(x,h)}$ and their $\mu$-averages in \eqref{eq:gap-mass}--\eqref{eq:greedy-e}, replacing $19$, $1/2$ and $1/38$ by $9$, $1$ and $1/9$, respectively. For \eqref{eq:greedy-e} assume in this case that
\[
\sup_{\mu(B) > 0} \frac{1}{\mu(B)} \int_{\{(x, h) : S_{(x, h)} \subset B\}} e(x, h) \, \frac{dx \, dh}{h^2} \le K.
\]
\end{lemma}

\begin{proof}
Fix an integer $j \in \{2, 19\}$. For each $(x, h) \in \T \times (0, 1/2]$, divide the base arc $[x - h/2, x + h/2)$ of $Q_{(x, h)}$ into $j$ equal half-open subarcs of length $h / j$. This partitions $Q_{(x, h)}$ into $j$ disjoint parts $U_1, \dots, U_j$. Each  $U_i$ splits as the disjoint union $U_i = S_i \cup R_i$, where $S_i$ is the child box of depth $h / j$  and
\[
R_i = \{e^{-t} e^{2\pi i y} \in U_i : h/j < t \le h\}
\]
is the top strip of $U_i$. For any measurable set $U \subset \D$, write
\[
G(U) = \int_{U} g \, d\mu, \qquad
g_U = \frac{G(U)}{\mu(U)}, \qquad
F(U) = \mu(U) g_U^q.
\]
By definition, $\mu(U) g_U = G(U)$ holds even when $\mu(U) = 0$. Therefore,
\[
\sum_{i = 1}^{j} \mu(U_i) \bigl(g_{U_i} - g_{(x, h)}\bigr)
= \sum_{i = 1}^{j} G(U_i) - g_{(x, h)} \sum_{i = 1}^{j} \mu(U_i)
= G(Q_{(x, h)}) - g_{(x, h)} \mu(Q_{(x, h)})
= 0.
\]
Multiplying \eqref{eq:bregman} for $(u, v) = (g_{U_i}, g_{(x, h)})$ by $\mu(U_i)$ and summing over $1 \le i \le j$, the linear term vanishes and we obtain
\begin{align*}
\sum_{i = 1}^{j} \mu(U_i) D_q(g_{U_i}, g_{(x, h)})
&\asymp \sum_{i = 1}^{j} \mu(U_i) \bigl(g_{U_i}^q - g_{(x, h)}^q - q g_{(x, h)}^{q - 1} (g_{U_i} - g_{(x, h)})\bigr) \\
&= \sum_{i = 1}^{j} F(U_i) - F(Q_{(x, h)}).
\end{align*}
Applying the same calculation to the finer partition $\{S_i, R_i\}_{i = 1}^{j}$ of $Q_{(x, h)}$ gives
\[
\sum_{i = 1}^{j} \mu(S_i) D_q(g_{S_i}, g_{(x, h)}) + \sum_{i = 1}^{j} \mu(R_i) D_q(g_{R_i}, g_{(x, h)})
\asymp \sum_{i = 1}^{j} F(S_i) + \sum_{i = 1}^{j} F(R_i) - F(Q_{(x, h)}).
\]
By Jensen's inequality on $U_i = S_i \cup R_i$, we have $F(U_i) \le F(S_i) + F(R_i)$. Moreover, Jensen's inequality on $R_i$ gives
\[
F(R_i) = \mu(R_i) \left(\frac{1}{\mu(R_i)} \int_{R_i} g \, d\mu\right)^q \le \int_{R_i} g^q \, d\mu.
\]
Hence, for each $1 \le i \le j$, both $\mu(U_i) D_q(g_{U_i}, g_{(x, h)})$ and $\mu(S_i) D_q(g_{S_i}, g_{(x, h)})$ are bounded by a constant multiple of
\[
\sum_{l = 1}^{j} F(S_l) - F(Q_{(x, h)}) + \int_{\{z \in Q_{(x, h)} : h/j < t \le h\}} g^q \, d\mu.
\]

Fix $\eta \in (0, 1/2)$ and integrate this upper bound over $\T \times (\eta, 1/2]$ against $dx \, dh / h^2$. By translation invariance in $x$, each child box $S_l$ satisfies
\[
\int_{\T} F(S_l) \, dx = \int_{\T} F(Q_{(x, h/j)}) \, dx.
\]
Summing over $1 \le l \le j$ and making the change of variables $h' = h / j$, the integral telescopes:
\begin{align*}
\int_{\eta}^{1/2} \int_{\T} \left(\sum_{l = 1}^{j} F(S_l) - F(Q_{(x, h)})\right) \frac{dx \, dh}{h^2}
&= \int_{\eta}^{1/2} \int_{\T} j \, F(Q_{(x, h/j)}) \, \frac{dx \, dh}{h^2}
- \int_{\eta}^{1/2} \int_{\T} F(Q_{(x, h)}) \, \frac{dx \, dh}{h^2} \\
&= \int_{\eta/j}^{1/(2j)} \int_{\T} F(Q_{(x, h')}) \, \frac{dx \, dh'}{(h')^2}
- \int_{\eta}^{1/2} \int_{\T} F(Q_{(x, h)}) \, \frac{dx \, dh}{h^2} \\
&\le \int_{\eta/j}^{\eta} \int_{\T} F(Q_{(x, h)}) \, \frac{dx \, dh}{h^2},
\end{align*}
since $F \ge 0$ and $1/(2j) < 1/2$. By Jensen's inequality, $F(Q_{(x, h)}) \le \int_{Q_{(x, h)}} g^q \, d\mu$. For each fixed $z \in \D$ and $h \in (\eta/j, \eta)$, the set of $x \in \T$ such that $z \in Q_{(x, h)}$ has length at most $h$. Fubini's theorem therefore gives
\begin{align*}
\int_{\eta/j}^{\eta} \int_{\T} F(Q_{(x, h)}) \, \frac{dx \, dh}{h^2}
&\le \int_{\eta/j}^{\eta} \int_{\T} \left(\int_{Q_{(x, h)}} g(z)^q \, d\mu(z)\right) \frac{dx \, dh}{h^2} \\
&\le \int_{\D} g(z)^q \left(\int_{\eta/j}^{\eta} \frac{h \, dh}{h^2}\right) d\mu(z)
= (\log j) \int_{\D} g^q \, d\mu.
\end{align*}
For the top strip integral, a point $z = e^{-t} e^{2\pi i y}$ lies in $\{Q_{(x, h)} : h/j < t \le h\}$ only when $t \le h < j t$ and $|x - y| \le h/2$, so Fubini's theorem gives
\begin{align*}
\int_{0}^{1/2} \int_{\T} \left(\int_{\{z \in Q_{(x, h)} : h/j < t \le h\}} g(z)^q \, d\mu(z)\right) \frac{dx \, dh}{h^2}
&\le \int_{\D\setminus\{0\}} g(z)^q \left(\int_{t}^{j t} \frac{h \, dh}{h^2}\right) d\mu(z) \\
&\le (\log j) \int_{\D} g^q \, d\mu.
\end{align*}
Letting $\eta \to 0$ by monotone convergence with $j = 2$ yields the first term of \eqref{eq:gap-mass}. Letting $\eta \to 0$ with $j = 19$  and substituting $h = 19 h'$ (so $h' \in (0, 1/38]$ and $dh / h^2 = \frac{1}{19} dh' / (h')^2$) yields the second term of \eqref{eq:gap-mass}.

For \eqref{eq:gap-len}, take $j = 19$ and define
\[
\widetilde{F}(Q_{(x, h)}) = h \left(\frac{G(Q_{(x, h)})}{h}\right)^q, \qquad
\widetilde{F}(S_i) = \frac{h}{j} \left(\frac{j G(S_i)}{h}\right)^q.
\]
Put $u_i = j G(S_i) / h$ and $v = G(Q_{(x, h)}) / h$. Then
\[
\sum_{i = 1}^{j} \frac{h}{j} (u_i - v)
= \sum_{i = 1}^{j} G(S_i) - G(Q_{(x, h)})
= -\int_{\{z \in Q_{(x, h)} : h/j < t \le h\}} g \, d\mu.
\]
Multiplying \eqref{eq:bregman} for $(u_i, v)$ by $h / j$ and summing over $1 \le i \le j$ gives
\begin{align*}
\sum_{i = 1}^{j} \frac{h}{j} D_q\left(\frac{j G(S_i)}{h}, \, \frac{G(Q_{(x, h)})}{h}\right)
&\lesssim \sum_{i = 1}^{j} \widetilde{F}(S_i) - \widetilde{F}(Q_{(x, h)}) \\
&\quad + q \left(\frac{G(Q_{(x, h)})}{h}\right)^{q - 1} \int_{\{z \in Q_{(x, h)} : h/j < t \le h\}} g \, d\mu.
\end{align*}
Since $Q_{(x, h)} \subset Q([x - h/2, x + h/2))$, our Carleson assumption gives $\mu(Q_{(x, h)}) \le h$. By H\"older's inequality,
\[
G(Q_{(x, h)})^q
\le \mu(Q_{(x, h)})^{q - 1} \int_{Q_{(x, h)}} g^q \, d\mu
\le h^{q - 1} \int_{Q_{(x, h)}} g^q \, d\mu,
\]
so $\widetilde{F}(Q_{(x, h)}) \le \int_{Q_{(x, h)}} g^q \, d\mu$. Integrating over $\T \times (\eta, 1/2]$ and using the same calculation as in \eqref{eq:gap-mass}, we get
\begin{align*}
\int_{\eta}^{1/2} \int_{\T} \left(\sum_{i = 1}^{j} \widetilde{F}(S_i) - \widetilde{F}(Q_{(x, h)})\right) \frac{dx \, dh}{h^2}
&\le \int_{\eta/j}^{\eta} \int_{\T} \widetilde{F}(Q_{(x, h)}) \, \frac{dx \, dh}{h^2} \\
&\le \int_{\eta/j}^{\eta} \int_{\T} \left(\int_{Q_{(x, h)}} g^q \, d\mu\right) \frac{dx \, dh}{h^2} \\
&\le (\log j) \int_{\D} g^q \, d\mu.
\end{align*}

For the remaining term, define
\[
\mathcal{M} g(z) = \sup_{\{(x, h) \in \T \times (0, 1/2] : z \in Q_{(x, h)}\}} \frac{1}{h} \int_{Q_{(x, h)}} g \, d\mu, \qquad z \in \D,
\]
and set $\mathcal{M} g(z) = 0$ if no such box contains $z$. Since $\mu(Q_{(x, h)}) \le h$, we have
\[
\frac{1}{h} \int_{Q_{(x, h)}} g \, d\mu
\le \frac{\mu(Q_{(x, h)})}{h} \|g\|_{L^\infty(\mu)}
\le \|g\|_{L^\infty(\mu)},
\]
so $\|\mathcal{M} g\|_{L^\infty(\mu)} \le \|g\|_{L^\infty(\mu)}$. Fix $y > 0$ and $\eta \in (0, 1/2)$, and put
\[
E_{y, \eta} = \bigcup \bigl\{ Q_{(x, h)} : \eta \le h \le 1/2 \text{ and } G(Q_{(x, h)}) > y h \bigr\}.
\]
For any box $Q_{(x, h)}$ in this union with $h < 1/2$, we can enclose it in boxes $Q_{(x_n, h_n)}$ with rational base endpoints and $h_n \to h$ from above. If $h = 1/2$, we keep $h_n = 1/2$ and choose rational left endpoints approaching the left endpoint from below. By dominated convergence, $G(Q_{(x_n, h_n)}) > y h_n$ still holds for large $n$, so $E_{y, \eta}$ is a countable union of Borel sets.

Now choose finitely many boxes $\{Q_{(x_m, h_m)}\}$ from this family with disjoint bases as follows.
 Pick $h_m$ bigger than half the supremum of the depths left, then remove all remaining boxes whose base meets the base of $Q_{(x_m, h_m)}$. For any dropped box $Q_{(x, h)}$, we have
\[
h \le 2 h_m, \qquad |x - x_m| \le \frac{3}{2} h_m, \qquad Q_{(x, h)} \subset E_m,
\]
where we put $E_m = Q_{(x_m, 9 h_m)}$ when $9 h_m \le 1/2$, and $E_m = \D$ when $9 h_m > 1/2$. In either case, $\mu(E_m) \le 18 h_m$. By disjointness of the selected boxes,
\[
\mu(E_{y, \eta})
\le \sum_m\mu(E_m)
\lesssim \sum_{m} h_m
\le \frac{1}{y} \sum_{m} \int_{Q_{(x_m, h_m)}} g \, d\mu
\le \frac{1}{y} \int_{\D} g \, d\mu.
\]
Letting $\eta \to 0$ gives $\mu(\{\mathcal{M} g > y\}) \lesssim y^{-1} \|g\|_{L^1(\mu)}$. By Marcinkiewicz interpolation, $\|\mathcal{M} g\|_{L^q(\mu)} \lesssim \|g\|_{L^q(\mu)}$ for $q > 1$. Since $G(Q_{(x, h)}) / h \le \mathcal{M} g(z)$ for every $z$ in the strip $\{z \in Q_{(x, h)} : h/j < t \le h\}$, Fubini's theorem and H\"older's inequality yield
\begin{align*}
&\int_{0}^{1/2} \int_{\T} \left(\frac{G(Q_{(x, h)})}{h}\right)^{q - 1} \left(\int_{\{z \in Q_{(x, h)} : h/j < t \le h\}} g(z) \, d\mu(z)\right) \frac{dx \, dh}{h^2} \\
&\qquad \le \int_{\D\setminus\{0\}} g(z) (\mathcal{M} g(z))^{q - 1} \left(\int_{t}^{j t} \frac{h \, dh}{h^2}\right) d\mu(z) \\
&\qquad = (\log j) \int_{\D} g(z) (\mathcal{M} g(z))^{q - 1} \, d\mu(z) \\
&\qquad \le (\log j) \|g\|_{L^q(\mu)} \|\mathcal{M} g\|_{L^q(\mu)}^{q - 1}
\lesssim \int_{\D} g^q \, d\mu.
\end{align*}
Retaining the central child $S_{10} = Q_{(x, h/19)}$, letting $\eta \to 0$, and substituting $h = 19 h'$ proves \eqref{eq:gap-len}.

For \eqref{eq:greedy-e}, fix $\eta \in (0, 1/38)$ and for $y > 0$ define
\[
\Omega_y = \left\{ (x, h) \in \T \times [\eta, 1/38] : \int_{Q_{(x, 19 h)}} g \, d\mu \le D_0 \int_{Q_{(x, h)}} g \, d\mu \text{ and } g_{(x, 19 h)} > y \right\}.
\]
For every $(x, h) \in \Omega_y$, splitting $Q_{(x, h)}$ into $\{g \le y / (2 D_0)\}$ and $\{g > y / (2 D_0)\}$ gives
\begin{align*}
y \, \mu(Q_{(x, 19 h)})
&< \int_{Q_{(x, 19 h)}} g \, d\mu
\le D_0 \int_{Q_{(x, h)}} g \, d\mu \\
&= D_0 \int_{Q_{(x, h)} \cap \{g \le y / (2 D_0)\}} g \, d\mu + D_0 \int_{Q_{(x, h)} \cap \{g > y / (2 D_0)\}} g \, d\mu \\
&\le \frac{y}{2} \mu(Q_{(x, h)}) + D_0 \int_{Q_{(x, h)} \cap \{g > y / (2 D_0)\}} g \, d\mu.
\end{align*}
Because $Q_{(x, h)} \subset Q_{(x, 19 h)}$, we have $\mu(Q_{(x, h)}) \le \mu(Q_{(x, 19 h)})$, and hence
\[
\frac{y}{2} \mu(Q_{(x, 19 h)})
< D_0 \int_{Q_{(x, h)} \cap \{g > y / (2 D_0)\}} g \, d\mu,
\]
which gives
\[
\mu(Q_{(x, 19 h)}) < \frac{2 D_0}{y} \int_{Q_{(x, h)} \cap \{g > y / (2 D_0)\}} g \, d\mu.
\]
As $h \ge \eta$ for all $(x, h) \in \Omega_y$, we select finitely many pairs $\{(x_m, h_m)\} \subset \Omega_y$ whose boxes $Q_{(x_m, h_m)}$ have disjoint bases as follows.
 Each time, choose $h_m$ larger than half the supremum of $h$ over the remaining pairs, and drop all $(x, h)$ whose base meets the base of $Q_{(x_m, h_m)}$. Each dropped pair $(x, h)$ assigned to $(x_m, h_m)$ satisfies
\[
h \le 2 h_m, \qquad
|x - x_m| \le \frac{h + h_m}{2} \le \frac{3}{2} h_m.
\]
Hence the base of $Q_{(x, h)}$ lies in $[x_m - \frac{5}{2} h_m, x_m + \frac{5}{2} h_m) \subset [x_m - \frac{9}{2} h_m, x_m + \frac{9}{2} h_m) =: I_m$, and $h \le 2 h_m < 9 h_m$, so $Q_{(x, h)} \subset Q_{(x_m, 9 h_m)}$. Notice that $|I_m| = 9 h_m \le 9/38 < 1/4$. Since $9h_m<-\log(1-9h_m)\le 9h_m/(1-9h_m)<19h_m$, we have
\[
Q_{(x_m, 9 h_m)} \subset Q(I_m) \subset Q_{(x_m, 19 h_m)}.
\]
Using the hypothesis on $e$ together with the disjointness of $\{Q_{(x_m, h_m)}\}$, we obtain
\begin{align*}
\int_{\Omega_y} e(x, h) \, \frac{dx \, dh}{h^2}
&\le \sum_{m} \int_{\{(x, h) : Q_{(x, h)} \subset Q(I_m)\}} e(x, h) \, \frac{dx \, dh}{h^2}
\le K \sum_{m} \mu(Q(I_m)) \\
&\le K \sum_{m} \mu(Q_{(x_m, 19 h_m)})
\le \frac{2 D_0 K}{y} \sum_{m} \int_{Q_{(x_m, h_m)} \cap \{g > y / (2 D_0)\}} g \, d\mu \\
&\le \frac{2 D_0 K}{y} \int_{\{g > y / (2 D_0)\}} g \, d\mu.
\end{align*}
Multiplying by $q y^{q - 1}$, integrating over $y \in (0, \infty)$, and applying Fubini's theorem gives
\begin{align*}
\int_{\{\eta \le h \le 1/38, \, \int_{Q_{(x, 19 h)}} g \, d\mu \le D_0 \int_{Q_{(x, h)}} g \, d\mu\}} g_{(x, 19 h)}^q e(x, h) \, \frac{dx \, dh}{h^2}
&= \int_{0}^{\infty} q y^{q - 1} \left(\int_{\Omega_y} e(x, h) \, \frac{dx \, dh}{h^2}\right) dy \\
&\le 2 D_0 K \int_{\D} g(z) \left(\int_{0}^{2 D_0 g(z)} q y^{q - 2} \, dy\right) d\mu(z) \\
&= \frac{2 q D_0 (2 D_0)^{q - 1}}{q - 1} K \int_{\D} g(z)^q \, d\mu(z).
\end{align*}
Letting $\eta \to 0$ gives \eqref{eq:greedy-e}. For narrow boxes, the same proof applies with $j = 2$ for the two columns, $j = 9$ for the central child, angular width $\kappa h$, and $\mu(S_{(x, h)}) \le h$. We set $E_m = \D$ when $9 h_m > 1$ in the maximal bound, while in \eqref{eq:greedy-e} we have $h_m \le 1/9$ so $S_{(x_m, 9 h_m)}$ covers every box assigned to $m$.
\end{proof}

When $p > 2$, we also need Bergman duality on $\Dp_{p - 1}$. Let $\nu$ be a finite positive Borel measure on $\D$ and $u \in L^1(\D, dA)$. Write
\[
(P \nu)(w) = \int_{\D} \frac{d\nu(z)}{(1 - w \bar{z})^2}, \qquad
(P u)(z) = \int_{\D} \frac{u(w)}{(1 - z \bar{w})^2} \, dA(w).
\]

\begin{lemma}\label{lem:bergman-dual}
Let $p > 2$ and $p' = p / (p - 1)$. For any finite positive Borel measure $\nu$ on $\D$,
\begin{equation}\label{eq:bergman-dual}
\sup_{\|f\|_{\Dp_{p - 1}} \le 1} \left| \int_{\D} f \, d\nu \right|
\asymp \left( \int_{\D} |(P \nu)(w)|^{p'} (1 - |w|^2)^{p' - 1} \, dA(w) \right)^{1/p'}.
\end{equation}
The supremum is taken over all functions $f$ analytic on a neighborhood of $\overline{\D}$.

\end{lemma}

\begin{proof}
Set $X = L^p((1 - |w|^2)^{-1} dA)$. To prove $P \colon X \to \Dp_{p - 1}$ is bounded, take a bounded function $u$ with compact support in $\D$. Differentiating under the integral sign gives
\[
(P u)'(z) = 2 \int_{\D} \frac{\bar{w} \, u(w)}{(1 - z \bar{w})^3} \, dA(w).
\]
Let $z = e^{-t} e^{2\pi i y}$ with $0 < t \le 1$, and split the integral into $|w| < e^{-1}$ and $e^{-1} \le |w| < 1$. On $|w| < e^{-1}$, we have $|1 - z \bar{w}| \ge 1 - e^{-1}$, so H\"older's inequality gives
\begin{align*}
\int_{|w| < e^{-1}} \frac{|u(w)|}{|1 - z \bar{w}|^3} \, dA(w)
&\lesssim \int_{|w| < e^{-1}} |u(w)| \, dA(w) \\
&\le \left(\int_{|w| < e^{-1}} |u(w)|^p (1 - |w|^2)^{-1} \, dA(w)\right)^{1/p}
\left(\int_{|w| < e^{-1}} (1 - |w|^2)^{p' - 1} \, dA(w)\right)^{1/p'} \\
&\lesssim \|u\|_X.
\end{align*}
On $e^{-1} \le |w| < 1$, put $w = e^{-h} e^{2\pi i x}$ with $0 < h \le 1$, so $dA(w) \asymp dx \, dh$ and $|1 - z \bar{w}| \asymp t + h + |x - y|$ by \eqref{eq:dist-equiv}. Multiplying by $t$ gives
\[
t |(P u)'(e^{-t} e^{2\pi i y})|
\lesssim t \|u\|_X + \int_{0}^{1} \int_{\T} \frac{t h}{(t + h + |x - y|)^3} |u(e^{-h} e^{2\pi i x})| \, dx \, \frac{dh}{h}.
\]
For the first term,
\[
\int_{0}^{1} \int_{\T} \bigl(t \|u\|_X\bigr)^p \, \frac{dy \, dt}{t}
= \frac{1}{p} \|u\|_X^p.
\]
For the second term,
\[
\int_{\T} \frac{t h}{(t + h + |x - y|)^3} \, dx
\le 2 \int_{0}^{\infty} \frac{t h}{(t + h + r)^3} \, dr
= \frac{t h}{(t + h)^2},
\]
and substituting $u = t / h$ gives
\[
\int_{0}^{\infty} \frac{t h}{(t + h)^2} \, \frac{dh}{h}
= \int_{0}^{\infty} \frac{t h}{(t + h)^2} \, \frac{dt}{t}
= \int_{0}^{\infty} \frac{u}{(1 + u)^2} \, \frac{du}{u}
= 1.
\]
 Use Young's inequality in $x$ and in $\log h$. Together with $|(Pu)(0)| \lesssim \|u\|_X$ and \eqref{eq:Fs-equiv} for $s = 0$, this gives
\[
\|P u\|_{\Dp_{p - 1}}^p \lesssim \int_{\D} |u(w)|^p (1 - |w|^2)^{-1} \, dA(w).
\]
 By Fubini's theorem,
\[
\int_{\D} u(w) \overline{(P \nu)(w)} \, dA(w) = \int_{\D} (P u)(z) \, d\nu(z).
\]
Taking the supremum over bounded $u$ supported on $\{|w| \le R\}$ with $\|u\|_X \le 1$ gives the weighted $L^p$--$L^{p'}$ bound on $\{|w| \le R\}$. Letting $R \to 1$ by monotone convergence yields the lower bound in \eqref{eq:bergman-dual}.

To get the upper bound, take $f$ analytic in a neighborhood of $\overline{\D}$ and set $u_f(w) = (1 - |w|^2)\bigl(2 f(w) + w f'(w)\bigr)$. If $f(z) = z^n$ for an integer $n \ge 0$, then $2 f(w) + w f'(w) = (n + 2) w^n$. Using $(1 - z \bar{w})^{-2} = \sum_{m = 0}^{\infty} (m + 1) z^m \bar{w}^m$ and integrating in the angle first, we find
\begin{align*}
(P u_f)(z)
&= 2 (n + 1)(n + 2) z^n \int_{0}^{1} r^{2n + 1} (1 - r^2) \, dr \\
&= (n + 1)(n + 2) z^n \left(\frac{1}{n + 1} - \frac{1}{n + 2}\right)
= z^n.
\end{align*}
By uniform convergence of the Taylor series of $f$ and $f'$ on $\overline{\D}$, we get $f = P(u_f)$. For $1/2<r<1$, by H\"older's inequality 
\[
 |f(re^{i\theta})-f(\tfrac12 e^{i\theta})|^p
 \lesssim \left(\log\frac{e}{1-r}\right)^{p-1}
 \int_{1/2}^r|f'(\rho e^{i\theta})|^p(1-\rho^2)^{p-1}\rho\,d\rho.
\]
Since the logarithmic factor is integrable against $(1-r^2)^{p-1}\,dr$, integrating in $r$ and $\theta$ and using \eqref{eq:growth} on $|w|\le1/2$ yields
\[
\int_{\D} |f(w)|^p (1 - |w|^2)^{p - 1} \, dA(w) \lesssim \|f\|_{\Dp_{p - 1}}^p.
\]
It follows that
\begin{align*}
\int_{\D} |u_f(w)|^p (1 - |w|^2)^{-1} \, dA(w)
&\lesssim \int_{\D} |f(w)|^p (1 - |w|^2)^{p - 1} \, dA(w) \\
&\quad + \int_{\D} |f'(w)|^p (1 - |w|^2)^{p - 1} \, dA(w)
\lesssim \|f\|_{\Dp_{p - 1}}^p.
\end{align*}
Since $|u_f(w)|\lesssim_f 1-|w|^2$ and
\[
 \int_\D\frac{1-|w|^2}{|1-z\bar w|^2}\,dA(w)
 =\int_0^1\frac{1-v}{1-|z|^2v}\,dv\le1,
\]
we may apply Fubini's theorem. H\"older's inequality now yields
\begin{align*}
\left| \int_{\D} f(z) \, d\nu(z) \right|
&= \left| \int_{\D} u_f(w) \overline{(P \nu)(w)} \, dA(w) \right| \\
&\le \left( \int_{\D} |u_f(w)|^p (1 - |w|^2)^{-1} \, dA(w) \right)^{1/p} \\
&\quad \times \left( \int_{\D} |(P \nu)(w)|^{p'} (1 - |w|^2)^{p' - 1} \, dA(w) \right)^{1/p'} \\
&\lesssim \|f\|_{\Dp_{p - 1}} \left( \int_{\D} |(P \nu)(w)|^{p'} (1 - |w|^2)^{p' - 1} \, dA(w) \right)^{1/p'},
\end{align*}
which gives the upper bound in \eqref{eq:bergman-dual}.

\end{proof}

\section{Proofs of the Embedding Theorems}

We now prove Theorems~\ref{thm:main} and \ref{thm:range}. Let $(X, Y(\mu))$ stand for $(F(p, p\alpha - 2, s), T^\infty_{p, s}(\mu))$ or $(\Dp_{p - 2 + d}, L^p(\mu))$. From \eqref{eq:growth}, Montel's theorem, and Fatou's lemma, a bounded embedding $X \hookrightarrow Y(\mu)$ is compact if and only if $\|f_n\|_{Y(\mu)} \to 0$ whenever $\{f_n\}$ is bounded in $X$ and $f_n \to 0$ locally uniformly on $\D$.

For $0 < u \le 1$, recall $\mu_u = \one_{\{1 - |z| \le u\}} \mu$ and set $\nu_u = \one_{\{1 - |z| > u\}} \mu$. For any $H \in H(\D)$,
\[
\|H\|_{T^\infty_{p,s}(\nu_u)}^p \le u^{-s}\mu(\D)\sup_{|z|\le1-u}|H(z)|^p,
\qquad
\|H\|_{L^p(\nu_u)}^p \le \mu(\D)\sup_{|z|\le1-u}|H(z)|^p.
\]
Suppose $X \hookrightarrow Y(\mu)$ is compact. We claim that for any $\varepsilon > 0$ there is $u_0 \in (0, 1]$ such that $\|f\|_{Y(\mu_u)} \le \varepsilon \|f\|_X$ for all $f \in X$ and all $0 < u \le u_0$. If not, we can pick $\varepsilon_0 > 0$, $u_n \to 0$, and $f_n \in X$ with $\|f_n\|_X \le 1$ and $\|f_n\|_{Y(\mu_{u_n})} \ge \varepsilon_0$. By \eqref{eq:growth}, Montel's theorem, and Fatou's lemma, some subsequence satisfies $f_n \to f$ locally uniformly on $\D$ with $f \in X$. Set $g_n = f_n - f$. Then $\{g_n\}$ is bounded in $X$ and $g_n \to 0$ locally uniformly on $\D$. Since $X \hookrightarrow Y(\mu)$ is compact, we get $\|g_n\|_{Y(\mu)} \to 0$. For $0 < r < 1$, set $f_r(z) = f(r z)$. As $r \to 1$, the functions $f_r$ stay bounded in $X$ and $f_r \to f$ locally uniformly on $\D$, so compactness gives $\|f - f_r\|_{Y(\mu)} \to 0$. Pick $r < 1$ close enough to $1$ so that $\|f - f_r\|_{Y(\mu)} < \varepsilon_0 / 3$. For this fixed $r$, $f_r$ is bounded on $\D$, $\mu_u(\D) \to 0$, and $p(\alpha - 1) > 0$, which gives $\|f_r\|_{Y(\mu_u)} \to 0$ as $u \to 0$. Since $\mu_{u_n} \le \mu$, we have
\[
\|f_n\|_{Y(\mu_{u_n})}
\le \|g_n\|_{Y(\mu)} + \|f - f_r\|_{Y(\mu)} + \|f_r\|_{Y(\mu_{u_n})}.
\]
Letting $n \to \infty$ gives $\limsup_{n \to \infty} \|f_n\|_{Y(\mu_{u_n})} \le \varepsilon_0 / 3 < \varepsilon_0$, a contradiction.

\begin{proof}[Proof of Theorem~\ref{thm:main}]
If $\mu = 0$, both embeddings are zero, so they are compact and all conditions hold. Assume $\mu(\D) > 0$; the case $\mu_u = 0$ below is handled in the same way. Put
\[
M_0(\mu) = \sup_{I \subset \T} \frac{\mu(Q(I))}{|I|^d}.
\]
By \eqref{eq:berezin-box}, $M_0(\mu)$ is comparable to the supremum in \eqref{eq:super-cond}. Recall that $d = s + p(\alpha - 1)$.

Suppose (i) holds, so $\|f\|_{T^\infty_{p, s}(\mu)} \le N \|f\|_{F(p, p\alpha - 2, s)}$ for some $N > 0$ and all $f \in F(p, p\alpha - 2, s)$. Take any arc $I \subset \T$ and write $H = |I|$. By Lemma~\ref{lem:test-fn}, there is $f_I$ with $\|f_I\|_{F(p, p\alpha - 2, s)} \lesssim 1$ and $|f_I(z)| \gtrsim H^{-(\alpha - 1)}$ on $Q(I)$. Then
\begin{align*}
\frac{\mu(Q(I))}{H^d}
&= \frac{H^{-p(\alpha - 1)} \mu(Q(I))}{H^s} \\
&\lesssim \frac{1}{H^s} \int_{Q(I)} |f_I(z)|^p \, d\mu(z)
\le N^p \|f_I\|_{F(p, p\alpha - 2, s)}^p
\lesssim N^p.
\end{align*}
Taking the supremum over all arcs $I \subset \T$ gives $M_0(\mu) \lesssim N^p$.
 In the same way, if (ii) holds with constant $N > 0$, meaning $\|g\|_{L^p(\mu)} \le N \|g\|_{\Dp_{p - 2 + d}}$ for all $g \in \Dp_{p - 2 + d}$, we use Lemma~\ref{lem:test-fn} with $s = 0$ and $\alpha_0 = 1 + d / p$ to get $g_I$ with $\|g_I\|_{\Dp_{p - 2 + d}} \lesssim 1$ and $|g_I(z)| \gtrsim H^{-d / p}$ on $Q(I)$. Then
\[
\frac{\mu(Q(I))}{H^d}
\lesssim \int_{Q(I)} |g_I(z)|^p \, d\mu(z)
\le N^p \|g_I\|_{\Dp_{p - 2 + d}}^p
\lesssim N^p,
\]
so $M_0(\mu) \lesssim N^p$. Also, when $p > 1$, Lemma~\ref{lem:localization} tells us that (ii) implies (i). If (ii) is compact, then for any $\varepsilon > 0$ there is $u > 0$ such that $\int_{\D} |g|^p \, d\mu_u \le \varepsilon^p \|g\|_{\Dp_{p - 2 + d}}^p$ for all $g \in \Dp_{p - 2 + d}$, so Lemma~\ref{lem:localization} gives $\|f\|_{T^\infty_{p, s}(\mu_u)} \lesssim \varepsilon \|f\|_{F(p, p\alpha - 2, s)}$. Splitting $\mu = \nu_u + \mu_u$ on any bounded sequence $\{f_n\}$ in $F(p, p\alpha - 2, s)$ converging locally uniformly to $0$ shows that $\|f_n\|_{T^\infty_{p, s}(\mu)} \to 0$, so (i) is compact as well.

In the first range, where $0 < p \le 1$, or $d > 1$, or $d = 1$ with $1 < p \le 2$, the equivalence of (i), (ii), and the $d$-Carleson condition $M_0(\mu) < \infty$, together with the corresponding vanishing condition for compactness, is already known from \cite[Theorems~4.3 and~4.4]{PZ2014} and the classical Carleson measure theorems for weighted Bergman and Hardy spaces \cite{Zhu2007}. By \eqref{eq:berezin-box}, $M_0(\mu) < \infty$ is equivalent to \eqref{eq:super-cond}, and $M_0(\mu_u) \to 0$ as $u \to 0$ is equivalent to $\lim_{|a| \to 1} \int_{\D} (1 - |a|^2)^d |1 - \bar{a} w|^{-2d} \, d\mu(w) = 0$. So we only need to prove the two remaining ranges.

Consider the subcritical Besov case $p > 1$ and $0 < d < 1$. Suppose (i) holds with constant $N > 0$, that is, $\|f\|_{T^\infty_{p, s}(\mu)} \le N \|f\|_{F(p, p\alpha - 2, s)}$ for all $f \in F(p, p\alpha - 2, s)$. Then $M_0(\mu) \lesssim N^p$, so $\mu(\D) < \infty$. Choose a small fixed constant $c > 0$ and set
\[
\tilde{\mu} = c N^{-p} \mu,
\]
so that $\|f\|_{T^\infty_{p, s}(\tilde{\mu})} \le \|f\|_{F(p, p\alpha - 2, s)}$ for all $f \in F(p, p\alpha - 2, s)$ and $\tilde{\mu}(S_{(x, h)}) \le h^d$ for all $(x, h) \in \T \times (0, 1]$.

Let $B = S_{(x_B, h_B)}$ be any narrow box, and let $w$ be a bounded nonnegative function supported on $\{(x, h) : S_{(x, h)} \subset B, \, h \ge \eta_w\}$. By Lemma~\ref{lem:Tplus}, we have
\[
T_+ w \lesssim \RePart C w, \qquad
\|C w\|_{F(p, p\alpha - 2, s)} \lesssim \|w\|_{p, d, s}.
\]
Applying Fubini's theorem and H\"older's inequality gives
\begin{align*}
\int_{S_{(x, h)} \subset B} w(x, h) \tilde{\mu}(S_{(x, h)}) \, \frac{dx \, dh}{h^2}
&= \int_{B} (T_+ w)(z) \, d\tilde{\mu}(z) \\
&\lesssim \tilde{\mu}(B)^{1/p'} \left( \int_{B} |C w(z)|^p \, d\tilde{\mu}(z) \right)^{1/p} \\
&\lesssim h_B^{s/p} \tilde{\mu}(B)^{1/p'} \|C w\|_{F(p, p\alpha - 2, s)} \\
&\lesssim h_B^{s/p} \tilde{\mu}(B)^{1/p'} \|w\|_{p, d, s}.
\end{align*}
Since $\alpha > 1$, we have $s < d < 1$. Applying Lemma~\ref{lem:local-to-box} with $r = p'$, $k = p$, and $v(x, h) = \tilde{\mu}(S_{(x, h)})$ gives
\[
\sup_{\tilde{\mu}(B) > 0} \frac{1}{\tilde{\mu}(B)} \int_{S_{(x, h)} \subset B} \left(\frac{\tilde{\mu}(S_{(x, h)})}{h^d}\right)^{p'} h^{d - 2} \, dx \, dh \lesssim 1.
\]
Here $d p' - (d - 2) = 2 + d/(p - 1)$, and substituting $\tilde{\mu} = c N^{-p} \mu$ multiplies the quotient by $(c N^{-p})^{p' - 1} = c^{1/(p - 1)} N^{-p'}$. Thus
\begin{equation}\label{eq:M1-bound}
M_1(\mu) := \sup_{\mu(B) > 0} \frac{1}{\mu(B)} \int_{S_{(x, h)} \subset B} \frac{\mu(S_{(x, h)})^{p'}}{h^{2 + d/(p - 1)}} \, dx \, dh \lesssim N^{p'}.
\end{equation}
To verify \eqref{eq:box-M1} for $B = \D$, fix a finite family of narrow boxes $B_1, \dots, B_m$ of depth $1/4$ whose centers have spacing at most $\kappa / 16$, so that every narrow box of depth $h \le 1/16$ lies in some $B_j$. When $0 < t \le 1/4$, we have $S_z = S_{(x, t)}$, $dA(z) \asymp dx \, dt$, and $1 - |z|^2 \asymp t$. Summing \eqref{eq:M1-bound} over $j = 1, \dots, m$ gives
\[
\int_{\{0 < -\log|z| \le 1/16\}} \frac{\mu(S_z)^{p'}}{(1 - |z|^2)^{2 + d/(p - 1)}} \, dA(z)
\lesssim \sum_{j = 1}^{m} \int_{S_{(x, h)} \subset B_j} \frac{\mu(S_{(x, h)})^{p'}}{h^{2 + d/(p - 1)}} \, dx \, dh
\lesssim N^{p'} \mu(\D).
\]
For $-\log|z| > 1/16$, we have $1 - |z|^2 \asymp 1$ and $\mu(S_z) \le \mu(\D) \lesssim N^p$. Thus
\[
\int_{\{-\log|z| > 1/16\}} \frac{\mu(S_z)^{p'}}{(1 - |z|^2)^{2 + d/(p - 1)}} \, dA(z)
\lesssim \mu(\D)^{p'}
= \mu(\D)^{1/(p - 1)} \mu(\D)
\lesssim N^{p'} \mu(\D).
\]
Adding these two bounds gives \eqref{eq:box-M1} for $B = \D$ with $M \lesssim N^{p'}$. Set $r = p'$ and $\beta = d / (p - 1)$. Since $r - 1 = p' - 1 = 1 / (p - 1)$ and $0 < d < 1$, we have $0 < \beta < r - 1$ and
\[
r - 2 - \beta = \frac{2 - p}{p - 1} - \frac{d}{p - 1} = \frac{2 - p - d}{p - 1}.
\]
Thus Lemma~\ref{lem:box-to-balayage}(i) gives \eqref{eq:sub-cond} with supremum at most $C N^{p'}$.

For the converse, assume $\mu(\D) < \infty$ and \eqref{eq:sub-cond} holds with supremum $M < \infty$. Take $f \in \Dp_{p - 2 + d}$ and a nonnegative function $g \in L^{p'}(\mu)$. By \eqref{eq:Tplus-rec} in Lemma~\ref{lem:Tplus} with $s = 0$, we have $|f(z)| \lesssim \|f\|_{\Dp_{p - 2 + d}} + (T_+ U_f^*)(z)$. Multiplying by $g$ and integrating, then using H\"older's inequality on the first term, we get
\begin{align*}
\int_{\D} |f(z)| g(z) \, d\mu(z)
&\lesssim \|f\|_{\Dp_{p - 2 + d}} \int_{\D} g(z) \, d\mu(z) + \int_{\D} (T_+ U_f^*)(z) g(z) \, d\mu(z) \\
&\le \mu(\D)^{1/p} \|f\|_{\Dp_{p - 2 + d}} \|g\|_{L^{p'}(\mu)} + \int_{\D} (T_+ U_f^*)(z) g(z) \, d\mu(z).
\end{align*}

For the second term, Fubini's theorem and H\"older's inequality yield
\begin{align*}
\int_{\D} (T_+ U_f^*)(z) g(z) \, d\mu(z)
&= \int_{0}^{1} \int_{\T} U_f^*(x, h) \left( \int_{S_{(x, h)}} g \, d\mu \right) \frac{dx \, dh}{h^2} \\
&\le \|U_f^*\|_{p, d, 0} \left( \int_{0}^{1} \int_{\T} \left( \int_{S_{(x, h)}} g \, d\mu \right)^{p'} \frac{dx \, dh}{h^{2 + d/(p - 1)}} \right)^{1/p'}.
\end{align*}
Split the $h$-integral at $h = 1/4$. For $1/4 < h \le 1$, H\"older's inequality gives
\[
\int_{S_{(x, h)}} g \, d\mu \le \mu(\D)^{1/p} \|g\|_{L^{p'}(\mu)},
\]
so the region $1/4 < h \le 1$ contributes
\[
\int_{1/4}^{1} \int_{\T} \left( \int_{S_{(x, h)}} g \, d\mu \right)^{p'} \frac{dx \, dh}{h^{2 + d/(p - 1)}}
\lesssim \mu(\D)^{1/(p - 1)} \int_{\D} g^{p'} \, d\mu.
\]
For $0 < h \le 1/4$, set $z = e^{-h} e^{2\pi i x}$. Then $S_{(x, h)} = S_z$ and $|1 - \bar{z} w| \lesssim 1 - |z|^2$ on $S_z$. Applying Lemma~\ref{lem:cover} with $r = q = p'$, $\beta = d / (p - 1)$, $U_z = S_z$, and $u = 1$ yields
\[
\int_{0}^{1/4} \int_{\T} \left( \int_{S_{(x, h)}} g \, d\mu \right)^{p'} \frac{dx \, dh}{h^{2 + d/(p - 1)}}
\lesssim M \int_{\D} g^{p'} \, d\mu.
\]
Adding the two estimates, taking the supremum over $\|g\|_{L^{p'}(\mu)} \le 1$, and using \eqref{eq:Ustar}, we get
\[
\int_{\D} |f(z)|^p \, d\mu(z)
\lesssim \bigl(\mu(\D) + M^{p - 1}\bigr) \|f\|_{\Dp_{p - 2 + d}}^p.
\]
This proves (ii), and (i) follows from Lemma~\ref{lem:localization}.

Now we prove the compactness part for $p > 1$ and $0 < d < 1$. Assume (i) is compact. By the remark at the start of Section~4, for every $\varepsilon > 0$ there is $u_0 \in (0, 1]$ such that $\|f\|_{T^\infty_{p, s}(\mu_u)} \le \varepsilon \|f\|_{F(p, p\alpha - 2, s)}$ for all $f \in F(p, p\alpha - 2, s)$ and all $0 < u \le u_0$. Applying \eqref{eq:M1-bound} to $\mu_u$ gives $M_1(\mu_u) \lesssim \varepsilon^{p'}$ for $0 < u \le u_0$, so
\[
M_1(\mu_u) \to 0, \qquad u \to 0.
\]
If $B = S_{(x, h)}$ has $0 < h \le u / 2$, then $B \subset \{1 - |z| \le u\}$, so $\mu = \mu_u$ on $B$. Hence
\[
\sup_{\substack{B = S_{(x, h)} \\ 0 < h \le u / 2, \, \mu(B) > 0}} \frac{1}{\mu(B)} \int_{\{z \in \D : S_z \subset B\}} \frac{\mu(S_z)^{p'}}{(1 - |z|^2)^{2 + d/(p - 1)}} \, dA(z)
\lesssim M_1(\mu_u) \to 0 \qquad (u \to 0).
\]
Then Lemma~\ref{lem:box-to-balayage}(ii) gives \eqref{eq:sub-comp}.

Conversely, assume \eqref{eq:sub-cond} and \eqref{eq:sub-comp} hold. For $u_0 \in (0, 1/4]$, let $M(u_0)$ be the supremum in \eqref{eq:sub-comp} at level $u_0$, so $M(u_0) \to 0$ as $u_0 \to 0$. Fix $0 < u \le u_0$ and take $0 \le g \in L^{p'}(\mu_u)$. Extend $g$ by setting $g = 0$ on $\{1 - |z| > u\}$. Then
\[
\int_S g \, d\mu_u = \int_S g \, d\mu, \qquad \int_{\D} g^{p'} \, d\mu_u = \int_{\D} g^{p'} \, d\mu
\]
for every measurable set $S \subset \D$. We now apply Lemma~\ref{lem:cover} below to $\mu$ and this extended $g$.

Split the $h$-integral above at $h = u_0$. On $0 < h \le u_0$, Lemma~\ref{lem:cover} at level $u_0$ gives
\[
\int_{0}^{u_0} \int_{\T} \left( \int_{S_{(x, h)}} g \, d\mu_u \right)^{p'} \frac{dx \, dh}{h^{2 + d/(p - 1)}}
\lesssim M(u_0) \int_{\D} g^{p'} \, d\mu_u.
\]
On $u_0 < h \le 1$, H\"older's inequality gives
\begin{align*}
\int_{u_0}^{1} \int_{\T} \left( \int_{S_{(x, h)}} g \, d\mu_u \right)^{p'} \frac{dx \, dh}{h^{2 + d/(p - 1)}}
&\le \mu_u(\D)^{1/(p - 1)} \left(\int_{\D} g^{p'} \, d\mu_u\right) \int_{u_0}^{1} \frac{dh}{h^{2 + d/(p - 1)}} \\
&\lesssim u_0^{-1 - d/(p - 1)} \mu_u(\D)^{1/(p - 1)} \int_{\D} g^{p'} \, d\mu_u.
\end{align*}
Take the supremum over all $g$ with $\|g\|_{L^{p'}(\mu_u)} \le 1$ and raise both sides to the power $p$. For every $f \in \Dp_{p - 2 + d}$,
\[
\int_{\D} |f(z)|^p \, d\mu_u(z)
\lesssim \bigl(\mu_u(\D) + M(u_0)^{p - 1} + u_0^{-p - d + 1} \mu_u(\D)\bigr) \|f\|_{\Dp_{p - 2 + d}}^p.
\]
Now take a bounded sequence $\{f_n\}$ in $\Dp_{p - 2 + d}$ with $f_n \to 0$ locally uniformly on $\D$. Writing $\mu = \nu_u + \mu_u$, we have
\[
\int_{\D} |f_n(z)|^p \, d\mu(z)
\le \mu(\D) \sup_{|z| \le 1 - u} |f_n(z)|^p + C \bigl(\mu_u(\D) + M(u_0)^{p - 1} + u_0^{-p - d + 1} \mu_u(\D)\bigr).
\]
Send $n \to \infty$, then $u \to 0$ using $\mu_u(\D) \to 0$, and then $u_0 \to 0$. This gives $\|f_n\|_{L^p(\mu)} \to 0$, so (ii) is compact, and therefore (i) is compact.

Now we turn to the last case $p > 2$ and $d = 1$. Set
\[
r = \frac{p}{p - 2} > 1, \qquad
\beta = r - 1 = \frac{2}{p - 2}, \qquad
k = \frac{r}{r - 1} = \frac{p}{2}.
\]
Note that $r - 2 - \beta = -1$. Suppose (i) holds, so $\|f\|_{T^\infty_{p, s}(\mu)} \le N \|f\|_{F(p, p\alpha - 2, s)}$ for some $N > 0$ and all $f \in F(p, p\alpha - 2, s)$. From \eqref{eq:berezin-box}, $M_0(\mu) \lesssim N^p$ and $\sup_{a \in \D} (\mathcal{P}\mu)(a) \lesssim N^p$. Pick a small $c > 0$ and set $\tilde{\mu} = c N^{-p} \mu$. Then $\|f\|_{T^\infty_{p, s}(\tilde{\mu})} \le \|f\|_{F(p, p\alpha - 2, s)}$ for all $f \in F(p, p\alpha - 2, s)$, $M_0(\tilde{\mu}) \le 1$, and $\tilde{\mu}(S_{(x, h)}) \le h$ for all $(x, h) \in \T \times (0, 1]$.

Fix a narrow box $B = S_{(x_B, h_B)}$ and a bounded function $w \ge 0$ supported on $\{S_{(x, h)} \subset B, \, h \ge \eta_w\}$. Applying Lemma~\ref{lem:square} to $v = w^{1/2}$, together with Fubini's theorem and H\"older's inequality, we obtain
\begin{align*}
\int_{S_{(x, h)} \subset B} w(x, h) \tilde{\mu}(S_{(x, h)}) \, \frac{dx \, dh}{h^2}
&= \int_{B} \left( \int_{z \in S_{(x, h)}} w(x, h) \, \frac{dx \, dh}{h^2} \right) d\tilde{\mu}(z) \\
&\le \tilde{\mu}(B)^{1/r} \left( \int_{B} \left( \int_{z \in S_{(x, h)}} w(x, h) \, \frac{dx \, dh}{h^2} \right)^{p/2} d\tilde{\mu}(z) \right)^{2/p} \\
&\lesssim h_B^{2s/p} \tilde{\mu}(B)^{1/r} \|w\|_{p/2, 1, s}.
\end{align*}
Since $s < d = 1$, Lemma~\ref{lem:local-to-box} with $r = p / (p - 2)$, $k = p / 2$, $d = 1$, and $v(x, h) = \tilde{\mu}(S_{(x, h)})$ yields
\begin{equation}\label{eq:M2-bound}
\sup_{\tilde{\mu}(B) > 0} \frac{1}{\tilde{\mu}(B)} \int_{S_{(x, h)} \subset B} \left(\frac{\tilde{\mu}(S_{(x, h)})}{h}\right)^r \frac{dx \, dh}{h} \lesssim 1.
\end{equation}
Take the same finite family $B_1, \dots, B_m$ of depth $1/4$ as before. By \eqref{eq:M2-bound}, the integral over $\{0 < -\log|z| \le 1/16\}$ is at most $C \tilde{\mu}(\D)$. On $\{-\log|z| > 1/16\}$, the integral is at most $C \tilde{\mu}(\D)^r \lesssim \tilde{\mu}(\D)$ because $\tilde{\mu}(\D) \lesssim 1$. Thus \eqref{eq:box-M1} holds for $\tilde{\mu}$ when $B = \D$, with $M \lesssim 1$. By Lemma~\ref{lem:box-to-balayage}(i) with $r = p / (p - 2)$ and $\beta = r - 1$, we get
\[
\sup_{a \in \D} \frac{1}{(\mathcal{P}\tilde{\mu})(a)} \int_{\D} \frac{1 - |a|^2}{|1 - \bar{a} z|^2} \bigl(\mathcal{P}\tilde{\mu}(z)\bigr)^r \frac{dA(z)}{1 - |z|^2} \lesssim 1.
\]
Since this expression is homogeneous of degree $r - 1$ in the measure and $p(r - 1) = 2p/(p - 2) = 2r$, substituting $\tilde{\mu} = c N^{-p} \mu$ yields \eqref{eq:crit-2} with supremum $O(N^{2r})$.

Now put
\[
\delta(x, h) = \tilde{\mu}(S_{(x, h)}^+) - \tilde{\mu}(S_{(x, h)}^-).
\]
Given a narrow box $B = S_{(x_B, h_B)}$ and a bounded nonnegative $w$ supported on $\{S_{(x, h)} \subset B, \, h \ge \eta_w\}$, define $w_1(x, h) = \sgn(\delta(x, h)) w(x, h)$. Lemma~\ref{lem:Tminus} produces a bounded analytic function $G$ such that
\[
\|G\|_{F(p, p\alpha - 2, s)} \lesssim \|w\|_{p, 1, s}, \qquad
\|T_- w_1 - \RePart G\|_{L^p(\D, \tilde{\mu})} \lesssim \|w\|_{p, 1, 0}.
\]
Because $w$ is supported on $\{S_{(x, h)} \subset B\}$, we have $\|w\|_{p, 1, 0}^p \le h_B^s \|w\|_{p, 1, s}^p$. Hence Fubini's theorem and H\"older's inequality give  
\begin{align*}
\int_{S_{(x, h)} \subset B} w(x, h) |\delta(x, h)| \, \frac{dx \, dh}{h^2}
&= \int_{B} (T_- w_1)(z) \, d\tilde{\mu}(z) \\
&\le \tilde{\mu}(B)^{1/p'} \left( \|G\|_{L^p(B, \tilde{\mu})} + \|T_- w_1 - \RePart G\|_{L^p(\D, \tilde{\mu})} \right) \\
&\lesssim h_B^{s/p} \tilde{\mu}(B)^{1/p'} \|w\|_{p, 1, s}.
\end{align*}
Applying Lemma~\ref{lem:local-to-box} with $r = p'$, $k = p$, $d = 1$, and $v(x, h) = \delta(x, h)$ gives
\begin{equation}\label{eq:M3-narrow}
\sup_{\tilde{\mu}(B) > 0} \frac{1}{\tilde{\mu}(B)} \int_{S_{(x, h)} \subset B} \left(\frac{|\tilde{\mu}(S_{(x, h)}^+) - \tilde{\mu}(S_{(x, h)}^-)|}{h}\right)^{p'} \frac{dx \, dh}{h} \lesssim 1.
\end{equation}

We prove a single sufficiency estimate for $\Dp_{p - 1} \hookrightarrow L^p(\mu)$ that simultaneously yields the necessity of \eqref{eq:crit-3} and the sufficiency of \eqref{eq:crit-2} and \eqref{eq:crit-3}. Suppose $\sup_{I \subset \T} |I|^{-1} \mu(Q(I)) \le 1$, \eqref{eq:crit-2} holds with supremum $M_2 < \infty$, and a half-box Carleson bound holds with constant $K < \infty$. More precisely, assume either
\begin{equation}\label{eq:half-narrow}
\sup_{\mu(B) > 0} \frac{1}{\mu(B)} \int_{S_{(x, h)} \subset B} \left(\frac{|\mu(S_{(x, h)}^+) - \mu(S_{(x, h)}^-)|}{h}\right)^{p'} \frac{dx \, dh}{h} \le K
\end{equation}
 or
\begin{equation}\label{eq:half-carleson}
\sup_{I \subset \T} \frac{1}{\mu(Q(I))} \int_{\{(x, h) : Q_{(x, h)} \subset Q(I)\}} \left(\frac{|\mu(Q_{(x, h)}^+) - \mu(Q_{(x, h)}^-)|}{h}\right)^{p'} \frac{dx \, dh}{h} \le K.
\end{equation}
We claim that
\begin{equation}\label{eq:crit-suff}
\int_{\D} |f(z)|^p \, d\mu(z)
\lesssim \bigl(1 + M_2^{(p - 2)/2} + K^{p - 1}\bigr) \|f\|_{\Dp_{p - 1}}^p \qquad (f \in \Dp_{p - 1}).
\end{equation}
In \eqref{eq:half-narrow} put $B_x=B_{(x,h)}=S_{(x,h)}$, $R=T_-$, $b=1$ and $j=9$. In \eqref{eq:half-carleson}, we take $B_x=B_{(x,h)}=Q_{(x,h)}$, $R=T_-^{(1)}$, $b=1/2$, and $j=19$. In both cases, $B_x^\pm$ are the corresponding half-boxes, and we put $h_0=b/j$ and $B_x^*=B_{(x,jh)}$ for $0<h\le h_0$.

Given $f\in\Dp_{p-1}$, let $v(x,h)=-h\partial_h f_h(x)$, so $\|v\|_{p,1,0}\lesssim\|f\|_{\Dp_{p-1}}$ by \eqref{eq:Fs-equiv}. For $0 < \varepsilon < h_0$, put
\[
R_\varepsilon v(z) = \int_\varepsilon^b \int_\T
\bigl(\one_{B_x^+}(z) - \one_{B_x^-}(z)\bigr) v(x, h) \, \frac{dx \, dh}{h^2}.
\]
Take $0 \le g \in L^{p'}(\mu)$. Since $g \in L^1(\mu)$ and $h \ge \varepsilon$, the integral is absolutely integrable against $g \, d\mu$. By Fubini's theorem and H\"older's inequality,
\[
 \left|\int_\D R_\varepsilon v\, g\,d\mu\right|
 \le\|v\|_{p,1,0}
 \left(\int_\varepsilon^b\int_\T
 \left|\frac{\int_{B_x^+}g\,d\mu-\int_{B_x^-}g\,d\mu}{h}\right|^{p'}
 \frac{dx\,dh}{h}\right)^{1/p'}.
\]
The part of the last integral over $h_0<h\le b$ is bounded by $C\int_\D g^{p'}\,d\mu$, since $\mu(\D)\le1$ and $h_0$ is fixed. It remains to prove
\begin{equation}\label{eq:dual-red}
\int_{0}^{h_0} \int_{\T} \left| \frac{1}{h} \int_{B_x^+} g \, d\mu - \frac{1}{h} \int_{B_x^-} g \, d\mu \right|^{p'} \frac{dx \, dh}{h}
\lesssim \bigl(1 + M_2^{(2 - p')/2} + K\bigr) \int_{\D} g^{p'} \, d\mu.
\end{equation}
Indeed, decomposing the real and imaginary parts of a complex test function into positive and negative parts gives the same bound up to a constant. By duality and $(2-p')p/(2p')=(p-2)/2$, we obtain
\[
 \|R_\varepsilon v\|_{L^p(\mu)}^p
 \lesssim (1+M_2^{(p-2)/2}+K^{p-1})\|v\|_{p,1,0}^p .
\]
For $z = e^{-t} e^{2\pi i y}$, the value $R_\varepsilon v(z)$ does not change once $\varepsilon < t$, and $R_\varepsilon v(0) = 0$. Using Fatou's lemma and \eqref{eq:rec-L1} for the chosen width gives \eqref{eq:crit-suff}.

We now prove \eqref{eq:dual-red}. Put $g_U = \mu(U)^{-1} \int_U g \, d\mu$ if $\mu(U) > 0$, and $g_U = 0$ if $\mu(U) = 0$. Write
\begin{align*}
\int_{B_x^+} g \, d\mu - \int_{B_x^-} g \, d\mu
&= \mu(B_x^+) (g_{B_x^+} - g_{B_x}) - \mu(B_x^-) (g_{B_x^-} - g_{B_x}) \\
&\quad + \bigl(\mu(B_x^+) - \mu(B_x^-)\bigr) (g_{B_x} - g_{B_x^*}) \\
&\quad + \bigl(\mu(B_x^+) - \mu(B_x^-)\bigr) g_{B_x^*}.
\end{align*}

For the first piece, recall $D_{p'}(a, b) = |a - b|^2 (a + b)^{p' - 2}$, so that
\[
|g_{B_x^\pm} - g_{B_x}|^{p'}
= D_{p'}(g_{B_x^\pm}, g_{B_x})^{p'/2} (g_{B_x^\pm} + g_{B_x})^{p' (2 - p') / 2}.
\]
Notice that $p' / 2 + (2 - p') / 2 = 1$, and
\[
\frac{p'}{2 - p'} = \frac{p / (p - 1)}{(p - 2) / (p - 1)} = \frac{p}{p - 2} = r, \qquad
\frac{2}{2 - p'} = \frac{2(p - 1)}{p - 2} = r + 1.
\]
Hence we can factor
\begin{align*}
\left(\frac{\mu(B_x^\pm)}{h} |g_{B_x^\pm} - g_{B_x}|\right)^{p'} \frac{1}{h}
&= \left(\mu(B_x^\pm) D_{p'}(g_{B_x^\pm}, g_{B_x}) \frac{1}{h^2}\right)^{p'/2} \\
&\quad \times \left(\mu(B_x^\pm) \left(\frac{\mu(B_x^\pm)}{h}\right)^{r - 1} (g_{B_x^\pm} + g_{B_x})^{p'} \frac{1}{h^2}\right)^{(2 - p')/2}.
\end{align*}
Since $p > 2$, we have $1 < p' < 2$, so $2 / p' > 1$ and $2 / (2 - p') > 1$ are conjugate exponents. Applying H\"older's inequality over $\T \times (0, h_0]$ with exponents $2 / p'$ and $2 / (2 - p')$ bounds the integral of the left-hand side by
\begin{align*}
&\int_{0}^{h_0} \int_{\T} \left(\frac{\mu(B_x^\pm)}{h} |g_{B_x^\pm} - g_{B_x}|\right)^{p'} \frac{dx \, dh}{h} \\
&\qquad \le \left( \int_{0}^{h_0} \int_{\T} \mu(B_x^\pm) D_{p'}(g_{B_x^\pm}, g_{B_x}) \, \frac{dx \, dh}{h^2} \right)^{p'/2} \\
&\qquad\quad \times \left( \int_{0}^{h_0} \int_{\T} \mu(B_x^\pm) \left(\frac{\mu(B_x^\pm)}{h}\right)^{r - 1} (g_{B_x^\pm} + g_{B_x})^{p'} \, \frac{dx \, dh}{h^2} \right)^{(2 - p')/2}.
\end{align*}

By \eqref{eq:gap-mass} of Lemma~\ref{lem:convex-gap} (with $q = p'$), the first factor satisfies
\[
\left( \int_{0}^{h_0} \int_{\T} \mu(B_x^\pm) D_{p'}(g_{B_x^\pm}, g_{B_x}) \, \frac{dx \, dh}{h^2} \right)^{p'/2}
\lesssim \left(\int_{\D} g^{p'} \, d\mu\right)^{p'/2}.
\]

In the second factor, assuming $\mu(B_x^\pm) > 0$, we have $g_{B_x^\pm} + g_{B_x} \le 2 \mu(B_x^\pm)^{-1} \int_{B_x} g \, d\mu$. Since $r - p' = p / ((p - 2)(p - 1)) > 0$ and $\mu(B_x^\pm) \le \mu(B_x) \lesssim m_2(z)$ for $z = e^{-h} e^{2\pi i x}$, we obtain
\begin{align*}
\mu(B_x^\pm) \left(\frac{\mu(B_x^\pm)}{h}\right)^{r - 1} (g_{B_x^\pm} + g_{B_x})^{p'} \, \frac{dx \, dh}{h^2}
&\le 2^{p'} \mu(B_x^\pm)^{r - p'} \left(\int_{B_x} g \, d\mu\right)^{p'} \frac{dx \, dh}{h^{r + 1}} \\
&\lesssim \left(\frac{1}{m_2(z)} \int_{B_x} g \, d\mu\right)^{p'} \frac{m_2(z)^r}{(1 - |z|^2)^{r + 1}} \, dA(z).
\end{align*}
Applying Lemma~\ref{lem:cover} with $r = p / (p - 2)$, $\beta = r - 1$, $q = p'$, $U_z = B_x$, and $u = 1$ bounds the second factor by
\[
C \left(M_2 \int_{\D} g^{p'} \, d\mu\right)^{(2 - p')/2}.
\]
Multiplying the two factors gives
\[
\int_{0}^{h_0} \int_{\T} \left(\frac{\mu(B_x^\pm)}{h} |g_{B_x^\pm} - g_{B_x}|\right)^{p'} \frac{dx \, dh}{h}
\lesssim \bigl(1 + M_2^{(2 - p')/2}\bigr) \int_{\D} g^{p'} \, d\mu.
\]
For the second piece, since $|\mu(B_x^+) - \mu(B_x^-)| \le \mu(B_x)$, the same factorization and H\"older's inequality with exponents $2 / p'$ and $2 / (2 - p')$ give
\begin{align*}
&\int_{0}^{h_0} \int_{\T} \left(\frac{|\mu(B_x^+) - \mu(B_x^-)|}{h} |g_{B_x} - g_{B_x^*}|\right)^{p'} \frac{dx \, dh}{h} \\
&\qquad \le \left( \int_{0}^{h_0} \int_{\T} \mu(B_x) D_{p'}(g_{B_x}, g_{B_x^*}) \, \frac{dx \, dh}{h^2} \right)^{p'/2} \\
&\qquad\quad \times \left( \int_{0}^{h_0} \int_{\T} \mu(B_x) \left(\frac{\mu(B_x)}{h}\right)^{r - 1} (g_{B_x} + g_{B_x^*})^{p'} \, \frac{dx \, dh}{h^2} \right)^{(2 - p')/2}.
\end{align*}
The first factor is bounded by $C (\int_{\D} g^{p'} \, d\mu)^{p'/2}$ by the second term of \eqref{eq:gap-mass}. For the second factor, when $\mu(B_x) > 0$ we have $g_{B_x} + g_{B_x^*} \le 2 \mu(B_x)^{-1} \int_{B_x^*} g \, d\mu$ and $|1 - \bar{z} w| \lesssim j h \asymp 1 - |z|^2$ for $w \in B_x^*$, where $z = e^{-h} e^{2\pi i x}$. Since $\mu(B_x) \lesssim m_2(z)$,
\[
\mu(B_x) \left(\frac{\mu(B_x)}{h}\right)^{r - 1} (g_{B_x} + g_{B_x^*})^{p'} \, \frac{dx \, dh}{h^2}
\lesssim \left(\frac{1}{m_2(z)} \int_{B_x^*} g \, d\mu\right)^{p'} \frac{m_2(z)^r}{(1 - |z|^2)^{r + 1}} \, dA(z).
\]
Applying Lemma~\ref{lem:cover} with $U_z = B_x^*$ on $0 < h \le h_0$ and $U_z = \emptyset$ elsewhere bounds the second factor by $C (M_2 \int_{\D} g^{p'} \, d\mu)^{(2 - p')/2}$, and multiplying the two factors gives the same bound as for the first piece. In the first piece we also set $U_z = \emptyset$ outside $0 < h \le h_0$.

For the third piece, set $D_0 = 2 j$ and split $\T\times(0,h_0]$ into two sets. On the set $\{\int_{B_x^*} g \, d\mu \le D_0 \int_{B_x} g \, d\mu\}$, apply \eqref{eq:greedy-e} of Lemma~\ref{lem:convex-gap} with $q = p'$ and
\[
e(x, h) = \left(\frac{|\mu(B_x^+) - \mu(B_x^-)|}{h}\right)^{p'} h.
\]
This gives
\[
\int_{\{0<h\le h_0,\,\int_{B_x^*} g \, d\mu \le D_0 \int_{B_x} g \, d\mu\}} \left(\frac{|\mu(B_x^+) - \mu(B_x^-)|}{h} g_{B_x^*}\right)^{p'} \frac{dx \, dh}{h}
\lesssim K \int_{\D} g^{p'} \, d\mu.
\]
On the complementary set $\{\int_{B_x^*} g \, d\mu > 2 j \int_{B_x} g \, d\mu\}$, put
\[
u_1 = \frac{1}{h} \int_{B_x} g \, d\mu, \qquad
v_1 = \frac{1}{j h} \int_{B_x^*} g \, d\mu.
\]
Then $0 \le u_1 < v_1 / 2$, so $|u_1 - v_1| \ge v_1 / 2$ and $u_1 + v_1 \le \frac{3}{2} v_1$, which implies
\[
D_{p'}(u_1, v_1) = |u_1 - v_1|^2 (u_1 + v_1)^{p' - 2} \gtrsim v_1^{p'}.
\]
Because $|\mu(B_x^+) - \mu(B_x^-)| \le \mu(B_x^*)$, we have
\[
\left(\frac{|\mu(B_x^+) - \mu(B_x^-)|}{h}\right)^{p'} g_{B_x^*}^{p'}
\le \left(\frac{1}{h} \int_{B_x^*} g \, d\mu\right)^{p'}
= j^{p'} v_1^{p'}
\lesssim D_{p'}(u_1, v_1).
\]
Integrating against $dx \, dh / h = h \, dx \, dh / h^2$ and using \eqref{eq:gap-len} in Lemma~\ref{lem:convex-gap}, we get at most $C \int_{\D} g^{p'} \, d\mu$. Combining the three estimates yields \eqref{eq:dual-red} and hence \eqref{eq:crit-suff}.

We can now complete the case $d = 1$ and $p > 2$. Assume (i) holds and take $\tilde{\mu} = c N^{-p} \mu$ as above. Because $M_0(\tilde{\mu}) \le 1$ and \eqref{eq:crit-2}, \eqref{eq:M3-narrow} hold, \eqref{eq:crit-suff} yields $\|f\|_{L^p(\mu)} \lesssim N \|f\|_{\Dp_{p - 1}}$ for every $f \in \Dp_{p - 1}$. Thus (ii) holds. For any arc $I \subset \T$ and any $f \in \Dp_{p - 1}$, H\"older's inequality gives
\[
\left|\int_{Q(I)} f \, d\mu\right|
\le \mu(Q(I))^{1/p'} \|f\|_{L^p(\mu)}
\lesssim N \mu(Q(I))^{1/p'} \|f\|_{\Dp_{p - 1}}.
\]
Applying Lemma~\ref{lem:bergman-dual} to $\nu = \one_{Q(I)} \mu$ and raising both sides to the power $p'$, we get
\[
\int_{\D} |(P(\one_{Q(I)} \mu))(w)|^{p'} (1 - |w|^2)^{p' - 1} \, dA(w)
\lesssim N^{p'} \mu(Q(I)).
\]
Dividing by $\mu(Q(I))$ gives \eqref{eq:crit-3} with bound at most $C N^{p'}$.

Conversely, assume $\mu$ is finite and satisfies \eqref{eq:crit-2} and \eqref{eq:crit-3}. Let $B$ be the supremum in \eqref{eq:crit-2} and set $D_a = D(a, (1 - |a|^2)/8)$. For $z \in D_a$ and $w \in \D$, we have $1 - |z|^2 \asymp 1 - |a|^2$ and
\[
|z - a| < \frac{1 - |a|^2}{8} \le \frac{1 - |a|}{4} \le \frac{|1 - \bar{a} w|}{4},
\]
so the triangle inequality gives $|1 - \bar{z} w| \asymp |1 - \bar{a} w|$. It follows from the definition of $\mathcal{P}\mu$ that $(\mathcal{P}\mu)(z) \asymp (\mathcal{P}\mu)(a)$ on $D_a$.
 Integrating on $D_a$ yields
\[
B \ge \frac{1}{(\mathcal{P}\mu)(a)} \int_{D_a}
\frac{1 - |a|^2}{|1 - \bar{a} z|^2} \, (\mathcal{P}\mu(z))^r \, \frac{dA(z)}{1 - |z|^2}
\gtrsim (\mathcal{P}\mu(a))^{r - 1}.
\]
Then \eqref{eq:berezin-box} gives $M_0(\mu) \lesssim B^{1/(r - 1)}$. Rescale $\mu$ so that $M_0(\mu) \le 1$, and denote the rescaled suprema in \eqref{eq:crit-2} and \eqref{eq:crit-3} by $M_2$ and $M_3$. Let $I$ be any arc and $v$ a bounded real-valued function supported on $\{(x,h):Q_{(x,h)}\subset Q(I),\ \eta\le h\le1/2\}$ for some $\eta>0$. Lemma~\ref{lem:Tminus} for width $h$ gives a bounded analytic function $G$ satisfying
\[
\|G\|_{\Dp_{p - 1}} \lesssim \|v\|_{p, 1, 0}, \qquad
\|T_-^{(1)} v - \RePart G\|_{L^p(\mu)} \lesssim \|v\|_{p, 1, 0}.
\]
Applying the last assertion in the proof of Lemma~\ref{lem:bergman-dual} with $\nu = \one_{Q(I)} \mu$ together with \eqref{eq:crit-3} gives
\begin{align*}
&\left|\int_{\{Q_{(x, h)} \subset Q(I)\}} v(x, h) \bigl(\mu(Q_{(x, h)}^+) - \mu(Q_{(x, h)}^-)\bigr) \frac{dx \, dh}{h^2}\right| \\
&\qquad = \left|\int_{Q(I)} (T_-^{(1)} v)(z) \, d\mu(z)\right| \\
&\qquad \le \left|\int_{Q(I)} \RePart G \, d\mu\right| + \mu(Q(I))^{1/p'} \|T_-^{(1)} v - \RePart G\|_{L^p(\mu)} \\
&\qquad \lesssim (M_3^{1/p'} + 1) \mu(Q(I))^{1/p'} \|v\|_{p, 1, 0}.
\end{align*}
Using $L^p(dx \, dh / h)$--$L^{p'}(dx \, dh / h)$ duality first on $\eta\le h\le1/2$ and then letting $\eta\to0$ by monotone convergence, we get \eqref{eq:half-carleson} with $K \lesssim M_3 + 1$. Hence \eqref{eq:crit-suff} gives (ii), and Lemma~\ref{lem:localization} gives (i).

We now drop the assumption $M_0(\mu) \le 1$. Write
\[
A = \sup_{I \subset \T} |I|^{-1} \mu(Q(I)),
\]
and write $B, C$ for the suprema in \eqref{eq:crit-2} and \eqref{eq:crit-3}. When $A = 0$, we have $\mu = 0$ and there is nothing to prove. If $A > 0$, set $\nu = \mu / A$.
Note that \eqref{eq:crit-2} scales like $\mu^{r - 1}$ and \eqref{eq:crit-3} scales like $\mu^{p' - 1}$. So for $\nu$ the constants are $B / A^{r - 1}$ and $C / A^{p' - 1}$, and we get $K_\nu \lesssim 1 + C / A^{p' - 1}$.
Multiplying \eqref{eq:crit-suff} for $\nu$ by $A$ and using $(r - 1)(p - 2)/2 = 1$, $(p' - 1)(p - 1) = 1$, and $A \lesssim B^{1/(r - 1)}$, we obtain for every $f \in \Dp_{p - 1}$,
\begin{align*}
\int_{\D} |f(z)|^p \, d\mu(z)
&= A \int_{\D} |f(z)|^p \, d\nu(z) \\
&\lesssim A \left(1 + \left(\frac{B}{A^{r - 1}}\right)^{(p - 2)/2} + \left(1 + \frac{C}{A^{p' - 1}}\right)^{p - 1}\right) \|f\|_{\Dp_{p - 1}}^p \\
&\lesssim \bigl(B^{(p - 2)/2} + C^{p - 1}\bigr) \|f\|_{\Dp_{p - 1}}^p.
\end{align*}
Thus (ii) holds, and Lemma~\ref{lem:localization} gives (i).

Next, write $B(\mu_u)$ and $C(\mu_u)$ for the suprema in \eqref{eq:crit-2} and \eqref{eq:crit-3} with $\mu$ replaced by $\mu_u$.Assume (i) is compact. By the remark at the start of Section~4, for any $\varepsilon > 0$ there is $u_0 \in (0, 1]$ such that $\|f\|_{T^\infty_{p, s}(\mu_u)} \le \varepsilon \|f\|_{F(p, p\alpha - 2, s)}$ for all $f \in F(p, p\alpha - 2, s)$ and all $0 < u \le u_0$. Applying the necessity bounds above with $\mu_u$ and $\varepsilon$ in place of $\mu$ and $N$, we get $B(\mu_u) \lesssim \varepsilon^{2r}$ and $C(\mu_u) \lesssim \varepsilon^{p'}$. Thus $B(\mu_u) \to 0$ and $C(\mu_u) \to 0$ as $u \to 0$. Conversely, assume the embeddings are bounded and $B(\mu_u), C(\mu_u) \to 0$ as $u \to 0$.
 By the bound above for $\mu_u$,
\[
\int_{\D} |f(z)|^p \, d\mu_u(z)
\lesssim \bigl(B(\mu_u)^{(p - 2)/2} + C(\mu_u)^{p - 1}\bigr) \|f\|_{\Dp_{p - 1}}^p.
\]
Take a bounded sequence $\{f_n\}$ in $\Dp_{p - 1}$ with $f_n \to 0$ locally uniformly on $\D$. Writing $\mu = \nu_u + \mu_u$ gives
\[
\int_{\D} |f_n(z)|^p \, d\mu(z)
\le \mu(\D) \sup_{|z| \le 1 - u} |f_n(z)|^p + C_1 \bigl(B(\mu_u)^{(p - 2)/2} + C(\mu_u)^{p - 1}\bigr).
\]
Let $n \to \infty$ first and then $u \to 0$. We get $\|f_n\|_{L^p(\mu)} \to 0$, so (ii) and (i) are compact.
\end{proof}

\begin{proof}[Proof of Theorem~\ref{thm:range}]
Set $d = s + p(\alpha - 1)$ and $M_0(\mu) = \sup_{I \subset \T} |I|^{-d} \mu(Q(I))$. Take $\widetilde{s} > 0$ with $p \alpha + \widetilde{s} > 1$, which holds automatically when $p > 2$. Suppose $F(p, p\alpha - 2, \widetilde{s}) \hookrightarrow T^\infty_{p, s}(\mu)$ is bounded. For any arc $I \subset \T$ of length $H = |I|$, Lemma~\ref{lem:test-fn}(i) with parameter $\widetilde{s}$ and $k > \alpha + \widetilde{s} / p$ gives a function $f_I$ satisfying $\|f_I\|_{F(p, p\alpha - 2, \widetilde{s})} \lesssim 1$ and $|f_I(z)| \gtrsim H^{-(\alpha - 1)}$ on $Q(I)$. Applying the embedding to $f_I$ yields
\[
\frac{\mu(Q(I))}{H^d}
= \frac{H^{-p(\alpha - 1)} \mu(Q(I))}{H^s}
\lesssim \frac{1}{H^s} \int_{Q(I)} |f_I(z)|^p \, d\mu(z)
\lesssim 1,
\]
so $M_0(\mu) < \infty$.
For $\widetilde{s}=s$, the positive cases follow from Theorem~\ref{thm:main}.

When $0 < \widetilde{s} < s$, $p > 1$, and $\alpha > 1$, the sufficiency of $M_0(\mu) < \infty$ is proved in \cite[Theorem~1.6]{HZ2025}, so we refer to that result.

We construct counterexamples for the remaining ranges. Let $0 < \sigma \le 1$, and pick a probability measure $\nu_\sigma$ supported on a compact set $K \subset \T$ such that
\[
\nu_\sigma(\{y \in \T : |y - x| < h\}) \asymp h^\sigma, \qquad x \in K,\ 0 < h \le 1.
\]
For $\sigma = 1$, take $K = \T$ with normalized arc length. When $0 < \sigma < 1$, take a fixed arc of length less than $1/2$ and let $K$ be the symmetric Cantor set in it with ratio $\ell = 2^{-1/\sigma} < 1/2$. Let $\nu_\sigma$ give mass $2^{-n}$ to each interval of level $n$. Given small $h > 0$, pick $n \ge 0$ such that $\ell^{n + 1} \le h < \ell^n$. Since $\ell^\sigma = 1/2$, we get $2^{-n} = \ell^{n\sigma} \asymp h^\sigma$. Take $x \in K$ and an arc of radius $h$ centered at $x$. It covers the level-$(n+1)$ interval containing $x$, and because the gaps at level $n$ have length $\gtrsim \ell^n$, it meets only a bounded number of level-$n$ intervals. Hence
\[
\nu_\sigma(\{y \in \T : |y - x| < h\}) \asymp 2^{-n} \asymp h^\sigma.
\]
Set $K_h = \{x \in \T : \dist(x, K) < h\}$. We claim that
\begin{equation}\label{eq:cantor-nbhd}
|K_h| \asymp h^{1 - \sigma}, \qquad
|K_h \cap J| \lesssim |J|^\sigma h^{1 - \sigma}, \qquad 0 < h \le |J|.
\end{equation}
Take a maximal disjoint family $\{I_m\}_{m = 1}^{M}$ of arcs of radius $h / 3$ centered in $K \cap \{x : \dist(x, J) < h\}$. Then $\bigcup_{m = 1}^{M} I_m \subset 5J$ and $\nu_\sigma(I_m) \gtrsim h^\sigma$, so
\[
M h^\sigma \lesssim \sum_{m = 1}^{M} \nu_\sigma(I_m) \le \nu_\sigma(5J) \lesssim |J|^\sigma,
\qquad
M \lesssim \left(\frac{|J|}{h}\right)^\sigma.
\]
By maximality, the concentric arcs $6 I_m$ of radius $2h$ cover $K_h \cap J$, so
\[
|K_h \cap J| \le \sum_{m = 1}^{M} |6 I_m| \lesssim M h \lesssim |J|^\sigma h^{1 - \sigma}.
\]
Taking $J = \T$ gives $|K_h| \lesssim h^{1 - \sigma}$. Moreover, when $J = \T$, the arcs $6 I_m$ cover $K$, so $1 = \nu_\sigma(K) \le \sum_{m = 1}^{M} \nu_\sigma(6 I_m) \lesssim M h^\sigma$. Hence $M \gtrsim h^{-\sigma}$, and since the disjoint arcs $I_m$ lie in $K_h$,
\[
|K_h| \ge \sum_{m = 1}^{M} |I_m| \asymp M h \gtrsim h^{1 - \sigma}.
\]

Consider first the case $\widetilde{s} = s$ with $\alpha > 1$, where either $p > 1$ and $0 < d < 1$, or $p > 2$ and $d = 1$. Take $\sigma = d$ and let $\mu$ be the pushforward of $\nu_d \otimes \rho$ under $(y, t) \mapsto e^{-t} e^{2\pi i y}$, where $\rho$ is the radial measure on $(0, 1/4]$ defined by $\rho((0, h]) = (\log(e / h))^{-a_0}$ with $a_0 > 0$. For every arc $I \subset \T$ of length $H \le 1/4$, we have
\[
\mu(Q(I)) \lesssim \nu_d(I) \rho((0, c H]) \lesssim H^d (\log(e / H))^{-a_0} \le H^d,
\]
so $M_0(\mu) < \infty$. On the other hand, for every $z = e^{-h} e^{2\pi i x}$ with $0 < h \le 1/4$ and $x \in K_{\kappa h / 8}$, there is $y_0 \in K$ with $|x - y_0| < \kappa h / 8$, so the arc $\{y \in \T : |y - y_0| < \kappa h / 4\}$ lies inside $[x - \kappa h / 2, x + \kappa h / 2)$. Hence
\[
\mu(S_{(x, h)}) \gtrsim \nu_d(\{y : |y - y_0| < \kappa h / 4\}) \rho((0, h]) \gtrsim h^d \left(\log \frac{e}{h}\right)^{-a_0},
\]
and therefore $(\mathcal{P}\mu)(z) \gtrsim h^{-1} \mu(S_{(x, h)}) \gtrsim h^{d - 1} (\log(e / h))^{-a_0}$. Set $r = p'$ and $\beta = d / (p - 1)$ if $0 < d < 1$, and set $r = p / (p - 2)$ and $\beta = r - 1$ if $d = 1$ and $p > 2$. In both cases we have $\beta = d(r - 1)$, so
\[
(1 - d) + r(d - 1) + (r - 2 - \beta) = d(r - 1) - 1 - \beta = -1.
\]
Evaluating the integral in \eqref{eq:sub-cond} or \eqref{eq:crit-2} at $a = 0$ and using \eqref{eq:cantor-nbhd} yields
\begin{align*}
\int_{\D} \bigl(\mathcal{P}\mu(z)\bigr)^r (1 - |z|^2)^{r - 2 - \beta} \, dA(z)
&\gtrsim \int_{0}^{1/4} |K_{\kappa h / 8}| \left(h^{d - 1} \left(\log \frac{e}{h}\right)^{-a_0}\right)^r h^{r - 2 - \beta} \, dh \\
&\asymp \int_{0}^{1/4} \left(\log \frac{e}{h}\right)^{-a_0 r} \frac{dh}{h}
= \infty
\end{align*}
whenever $0<a_0\le1/r$. By Theorem~\ref{thm:main}, the embedding
$F(p,p\alpha-2,s)\hookrightarrow T^\infty_{p,s}(\mu)$ is not
bounded. In fact, the estimate for $\mu(Q(I))$ shows that
\[
 \lim_{|I|\to0}\frac{\mu(Q(I))}{|I|^d}=0.
\]
Thus even the vanishing $d$-Carleson condition does not suffice
in these ranges. This disproves the universal assertion in
\cite[Conjecture 5.2]{HZ2025}.

Second, suppose $\widetilde{s} > s$ with $p > 2$, $\alpha > 1$, and $0 < s < 1$. Put $\sigma = \min(d, 1)$, and let $\mu$ be the pushforward of $\nu_\sigma \otimes \rho$, where $\rho$ is the radial measure on $(0, 1/4]$ given by
\[
\rho((0, h]) = h^{d - \sigma} \left(\log \frac{e}{h}\right)^{-1}.
\]
Then for every arc $I \subset \T$ of length $H \le 1/4$, we have
\[
\mu(Q(I)) \lesssim H^\sigma \cdot H^{d - \sigma} (\log(e / H))^{-1} \le H^d,
\]
so $M_0(\mu) < \infty$. For $s<v<\widetilde{s}$, we have
\[
0<1-|\varphi_a(z)|^2\le1,
\]
and hence
\[
(1-|\varphi_a(z)|^2)^{\widetilde{s}}
\le (1-|\varphi_a(z)|^2)^v.
\]
It follows that
\[
\|f\|_{F(p,p\alpha-2,\widetilde{s})}
\le \|f\|_{F(p,p\alpha-2,v)}.
\] It therefore suffices to show that $F(p, p\alpha - 2, v) \hookrightarrow T^\infty_{p, s}(\mu)$ is unbounded for some $v \in (s, \widetilde{s})$.

If $d < 1$, then $\sigma = d$ and $\rho((0, h]) = (\log(e / h))^{-1}$. Pick $v \in (s, \min(\widetilde{s}, d))$ so close to $s$ that $D = v + p(\alpha - 1) < 1$ (which is possible since $s + p(\alpha - 1) = d < 1$). Notice that $D - d = v - s$. For small $h \in (0, 1/8)$, define
\[
w_h(x, r) = h^{(s - v)/p} \one_{\{h < r < 2h, \, x \in K_{2h}\}}.
\]
If $|J| < h$, then $w_h = 0$ on $J \times (0, |J|)$. If $|J| \ge h$, then $|K_{2h} \cap J| \lesssim |J|^d h^{1 - d}$ by \eqref{eq:cantor-nbhd} for $|J| \ge 2h$ and trivially for $h \le |J| < 2h$. Since $D - d = v - s$, $v < d$, and $|J| \le 1$,
\begin{align*}
\frac{1}{|J|^v} \int_{0}^{|J|} \int_{J} w_h(x, r)^p r^{D - 2} \, dx \, dr
&\lesssim |J|^{-v} h^{s - v} |K_{2h} \cap J| \int_{h}^{2h} r^{D - 2} \, dr \\
&\lesssim |J|^{d - v} h^{s - v + D - d}
= |J|^{d - v} \le 1.
\end{align*} Thus $\|w_h\|_{p, D, v} \lesssim 1$, and Lemma~\ref{lem:Tplus} gives
\[
\|C w_h\|_{F(p, p\alpha - 2, v)} \lesssim 1.
\]
On the other hand, take $z = e^{-t} e^{2\pi i y}$ with $0 < t \le h$ and $y \in K$. Whenever $h < r < 2h$ and $|x - y| < \kappa r / 2$, we have $\dist(x, K) \le |x - y| < \kappa h < 2h$, so $x \in K_{2h}$, and $t \le h < r$, so $z \in S_{(x, r)}$. Therefore
\begin{align*}
|C w_h(z)|
&\gtrsim \RePart C w_h(z)
\gtrsim (T_+ w_h)(z) \\
&\ge h^{(s - v)/p} \int_{h}^{2h} \int_{\{|x - y| < \kappa r / 2\}} \frac{dx \, dr}{r^2}
= \kappa h^{(s - v)/p} \int_{h}^{2h} \frac{dr}{r}
= (\kappa \log 2) h^{(s - v)/p}.
\end{align*}
Integrating over $\{0 < t \le h, \, y \in K\}$ gives
\[
\int_{\D} |C w_h(z)|^p \, d\mu(z)
\gtrsim h^{s - v} \nu_d(K) \rho((0, h])
= h^{s - v} \left(\log \frac{e}{h}\right)^{-1}
\to \infty \qquad (h \to 0),
\]
because $s - v < 0$.

If $d \ge 1$, then $\sigma = 1$ (so $\nu_1$ is normalized arc length on $\T$) and $\rho((0, h]) = h^{d - 1} (\log(e / h))^{-1}$. Pick $v \in (s, \min(\widetilde{s}, 1))$, put $D = v + p(\alpha - 1)$, and consider the monomials
\[
f_n(z) = n^{(D - 1)/p} z^n \qquad (n \ge 4).
\]
For any arc $I \subset \T$, since $0 < v < 1$ we have $|I|^{1 - v} \le 1$. Here $f_n'(z) = n^{(D - 1)/p + 1} z^{n - 1}$. By \eqref{eq:Fs-equiv} and the change of variable $u = r^2$, we have
\begin{align*}
\frac{1}{|I|^v} \int_{Q(I)} |f_n'(z)|^p (1 - |z|^2)^{p - 2 + D} \, dA(z)
&= |I|^{1 - v} n^{D - 1 + p} \int_{1 - |I|}^{1} r^{p(n - 1)} (1 - r^2)^{p - 2 + D} \, 2 r \, dr \\
&\le n^{D - 1 + p} \int_{0}^{1} u^{p(n - 1)/2} (1 - u)^{p - 2 + D} \, du \\
&\asymp n^{D - 1 + p} \cdot n^{-(p - 1 + D)} = 1.
\end{align*}
As $f_n(0) = 0$, it follows that $\|f_n\|_{F(p, p\alpha - 2, v)} \lesssim 1$. On the annulus $\{1 - |z| \le 1 / n\}$, we have $|z|^{pn} \ge (1 - 1 / n)^{pn} \asymp 1$ and $\nu_1(\T) = 1$, so
\begin{align*}
\int_{\{1 - |z| \le 1 / n\}} |f_n(z)|^p \, d\mu(z)
&\gtrsim n^{D - 1} \nu_1(\T) \rho((0, 1 / n]) \\
&= n^{D - 1} n^{1 - d} (\log(e n))^{-1}
= n^{v - s} (\log(e n))^{-1}
\to \infty
\end{align*}
as $n \to \infty$, because $D - d = v - s > 0$. Thus the embedding fails in both cases.
\end{proof}

\section{Integration Operators and Multipliers}

In this section we prove Theorem~\ref{cor:volterra}, which settles the operator problems in \cite[Section 7]{PZ2014}.

\begin{proof}[Proof of Theorem~\ref{cor:volterra}]
If $g$ is constant, all three parts are trivial. Assume $g$ is nonconstant and define
\[
d\mu_g(z) = |g'(z)|^p (1 - |z|^2)^{p\alpha + s - 2} \, dA(z).
\]
Notice that $p\alpha + s - 2 = p - 2 + d$, so
\[
\mu_g(\D) = \int_{\D} |g'(z)|^p (1 - |z|^2)^{p - 2 + d} \, dA(z).
\]
Thus $\mu_g$ is a finite measure if and only if $g \in \Dp_{p - 2 + d}$, which is $\Dp_{p - 1}$ when $d = 1$.

For (i), since $(J_g f)(0) = 0$ and $(J_g f)' = f g'$, the box formula \eqref{eq:Fs-equiv} gives
\begin{align}\label{eq:Jg-tent-equiv}
\|J_g f\|_{F(p, p\alpha - 2, s)}^p
&\asymp \sup_{I \subset \T} \frac{1}{|I|^s} \int_{Q(I)} |f(z)|^p |g'(z)|^p (1 - |z|^2)^{p\alpha + s - 2} \, dA(z) \nonumber \\
&= \sup_{I \subset \T} \frac{1}{|I|^s} \int_{Q(I)} |f(z)|^p \, d\mu_g(z)
= \|f\|_{T^\infty_{p, s}(\mu_g)}^p.
\end{align}
If $J_g$ is bounded on $F(p, p\alpha - 2, s)$, then $J_g 1 = g - g(0) \in F(p, p\alpha - 2, s)$. Taking $I = \T$ in \eqref{eq:Jg-tent-equiv} gives
\[
\mu_g(\D) \lesssim \|g - g(0)\|_{F(p, p\alpha - 2, s)}^p < \infty,
\]
so $g \in \Dp_{p - 2 + d}$ and $\mu_g$ is finite. For the other direction, we check $\mu_g(\D) < \infty$ in all three ranges of (i). In the first range, take $a = 0$ in the supremum:
\[
\mu_g(\D) = \int_{\D} d\mu_g(w) \le \sup_{a \in \D} \int_{\D} \frac{(1 - |a|^2)^d}{|1 - \bar{a} w|^{2d}} \, d\mu_g(w) < \infty.
\]
In the second range we assume $g \in \Dp_{p - 2 + d}$, and in the third range we assume $g \in \Dp_{p - 1} = \Dp_{p - 2 + d}$; in both cases $\mu_g(\D) \le \|g\|_{\Dp_{p - 2 + d}}^p < \infty$. So $\mu_g$ is a finite positive Borel measure in both directions. By \eqref{eq:Jg-tent-equiv}, $J_g$ is bounded on $F(p, p\alpha - 2, s)$ if and only if $F(p, p\alpha - 2, s) \hookrightarrow T^\infty_{p, s}(\mu_g)$ is bounded, and Theorem~\ref{thm:main} gives (i).

For (ii), let $X$ be either $F(p, p\alpha - 2, s)$ or $T^\infty_{p, s}(\mu_g)$, and let $T \colon F(p, p\alpha - 2, s) \to X$ be a bounded linear operator. By \eqref{eq:growth}, every bounded sequence $\{f_n\}$ in $F(p, p\alpha - 2, s)$ is uniformly bounded on compact subsets of $\D$, so Montel's theorem gives a subsequence $\{f_{n_k}\}$ converging locally uniformly on $\D$ to some $f \in H(\D)$. By Fatou's lemma, $f \in F(p, p\alpha - 2, s)$. Hence $T$ is compact if and only if $\|T f_n\|_X \to 0$ for every bounded sequence $\{f_n\}$ in $F(p, p\alpha - 2, s)$ that converges to $0$ locally uniformly on $\D$. From \eqref{eq:Jg-tent-equiv} we have
\[
\|J_g f_n\|_{F(p, p\alpha - 2, s)} \asymp \|f_n\|_{T^\infty_{p, s}(\mu_g)}.
\]
Thus $J_g$ is compact on $F(p, p\alpha - 2, s)$ if and only if the embedding $F(p, p\alpha - 2, s) \hookrightarrow T^\infty_{p, s}(\mu_g)$ is compact. When $J_g$ is compact, it is bounded, so $g \in \Dp_{p - 2 + d}$ and $\mu_g(\D) < \infty$ by part (i). For the converse, in the first range of (ii) the zero limit tells us that the integral is finite for some $a \in \D$. Therefore
\[
\mu_g(\D) \le \frac{2^{2d}}{(1 - |a|^2)^d} \int_{\D} \frac{(1 - |a|^2)^d}{|1 - \bar{a} w|^{2d}} \, d\mu_g(w) < \infty.
\]
In the other two ranges of (ii), $\mu_g(\D) < \infty$ already follows from the boundedness of $J_g$. Applying the compactness part of Theorem~\ref{thm:main} yields (ii).

For (iii), suppose $M_g$ is bounded on $F(p, p\alpha - 2, s)$, so $\|M_g f\|_{F(p, p\alpha - 2, s)} \le C_M \|f\|_{F(p, p\alpha - 2, s)}$ for some $C_M > 0$ and all $f \in F(p, p\alpha - 2, s)$. Fix $z \in \D$ and put $L_z = \sup \{|f(z)| : \|f\|_{F(p, p\alpha - 2, s)} \le 1\}$. Taking $f \equiv 1$ gives $L_z \ge 1$. Integrating \eqref{eq:growth} along the segment from $0$ to $z$ gives
\[
|f(z)|
\le |f(0)| + \int_{0}^{|z|} |f'(r e^{i \arg z})| \, dr
\lesssim \|f\|_{F(p, p\alpha - 2, s)} \left(1 + \int_{0}^{|z|} (1 - r)^{-\alpha} \, dr\right)
\lesssim (1 - |z|)^{-(\alpha - 1)} \|f\|_{F(p, p\alpha - 2, s)},
\]
so $1 \le L_z < \infty$. If $\|f\|_{F(p, p\alpha - 2, s)} \le 1$, then
\[
|g(z)| \, |f(z)| = |(M_g f)(z)| \le L_z \|M_g f\|_{F(p, p\alpha - 2, s)} \le C_M L_z.
\]
Taking the supremum over such $f$ gives $|g(z)| L_z \le C_M L_z$, so $|g(z)| \le C_M$. Since $z \in \D$ is arbitrary, $g \in H^\infty$.

Conversely, assume $g \in H^\infty$. Note that $(M_g f)(0) = g(0) f(0)$ and $(M_g f)' = g f' + g' f = g f' + (J_g f)'$. Plugging this into \eqref{eq:Fs-equiv} and using $(a + b)^p \le 2^p (a^p + b^p)$, we get
\begin{align*}
\|M_g f\|_{F(p, p\alpha - 2, s)}^p
&\asymp |g(0) f(0)|^p + \sup_{I \subset \T} \frac{1}{|I|^s} \int_{Q(I)} |g(z) f'(z) + (J_g f)'(z)|^p (1 - |z|^2)^{p\alpha + s - 2} \, dA(z) \\
&\lesssim \|g\|_\infty^p \|f\|_{F(p, p\alpha - 2, s)}^p + \|J_g f\|_{F(p, p\alpha - 2, s)}^p.
\end{align*}
Writing $(J_g f)' = (M_g f)' - g f'$ and using $(J_g f)(0) = 0$ gives the reverse inequality
\[
\|J_g f\|_{F(p, p\alpha - 2, s)}^p
\lesssim \|M_g f\|_{F(p, p\alpha - 2, s)}^p + \|g\|_\infty^p \|f\|_{F(p, p\alpha - 2, s)}^p.
\]
Therefore $M_g$ is bounded on $F(p, p\alpha - 2, s)$ if and only if $g \in H^\infty$ and $J_g$ is bounded on $F(p, p\alpha - 2, s)$. Applying (i) finishes the proof.
\end{proof}

\section*{Declarations}

\noindent\textbf{Funding.} This work was supported by the National
Natural Science Foundation of China (Grant No.~12371131).

\medskip

\noindent\textbf{Conflict of interest.} The authors declare no
competing interests.

\medskip

\noindent\textbf{Data availability.} Data sharing is not applicable
for this article as no datasets were generated or analyzed during the
current study.

\medskip

\noindent\textbf{Use of Generative-AI tools declaration.} During the
preparation of this work, the authors used an artificial-intelligence
tool for language editing, \LaTeX{} formatting and local mathematical
reasoning. All mathematical content was written, checked, and approved
by the authors, who take full responsibility for the content of the
paper.


\bigskip


\begin{thebibliography}{99}

\bibitem{ARS2002}
N. Arcozzi, R. Rochberg and E. Sawyer,
\emph{Carleson measures for analytic Besov spaces},
Rev. Mat. Iberoamericana \textbf{18} (2002), 443--510.

\bibitem{CLZ}
W. Cao, S. Li and M. Zhou,
\emph{Carleson measures for the Bloch space and BMOA},
arXiv:2612.29046 (2026).

\bibitem{Garnett1981}
J. B. Garnett,
\emph{Bounded Analytic Functions},
Academic Press, New York, 1981.

\bibitem{HXZ2026}
B. Hu, J. Xiao and X. Zhou,
\emph{Carleson embeddings of $\mathcal{Q}_p$ spaces into tent spaces},
arXiv:2608.04981v2 (2026).

\bibitem{HZ2025}
B. Hu and X. Zhou,
\emph{Near-endpoint Carleson embedding of $\mathcal{Q}_s$ and $F(p,q,s)$ into tent spaces, and its applications to compositions of analytic paraproducts},
J. Fourier Anal. Appl. \textbf{31} (2025), Paper No. 60, 33 pp.

\bibitem{HZ2026}
B. Hu and X. Zhou,
\emph{A full characterization of the Dirichlet Carleson embedding $\mathrm{id}\colon \mathcal{D}^p_{p-1} \to L^p(\mu)$ for $p > 2$},
arXiv:2608.31134 (2026).

\bibitem{NS}
M. Nowak and P. Sobolewski,
\emph{On balayage and B-balayage operators},
Comput. Methods Funct. Theory \textbf{19} (2019), 509--518.

\bibitem{PZ2014}
J. Pau and R. Zhao,
\emph{Carleson measures, Riemann--Stieltjes and multiplication operators on a general family of function spaces},
Integral Equations Operator Theory \textbf{78} (2014), 483--514.

\bibitem{PPR}
J. A. Pel\'aez, F. P\'erez-Gonz\'alez and J. R\"atty\"a,
\emph{Operator theoretic differences between Hardy and Dirichlet-type spaces},
J. Math. Anal. Appl. \textbf{418} (2014), 387--402.

\bibitem{PTW}
S. Petermichl, S. Treil and B. D. Wick,
\emph{Carleson potentials and the reproducing kernel thesis for embedding theorems},
Illinois J. Math. \textbf{51} (2007), 1249--1263.

\bibitem{Stegenga1980}
D. A. Stegenga,
\emph{Multipliers of the Dirichlet space},
Illinois J. Math. \textbf{24} (1980), 113--139.



\bibitem{Zhao1996}
R. Zhao,
\emph{On a general family of function spaces},
Ann. Acad. Sci. Fenn. Math. Diss. \textbf{105} (1996).

\bibitem{Zhu2007}
K. Zhu,
\emph{Operator Theory in Function Spaces}, 2nd ed.,
Mathematical Surveys and Monographs, vol. 138, American Mathematical Society, Providence, RI, 2007.

\end{thebibliography}
\end{document}